\documentclass[10pt,twoside,reqno]{amsart}
\usepackage[margin=1in]{geometry}
\usepackage{amsmath,amssymb,amsthm,mathtools,mathrsfs,booktabs,array,graphicx}
\usepackage[colorlinks=true,urlcolor=blue,linkcolor=blue,citecolor=blue]{hyperref}
\newtheorem{theorem}{Theorem}[section]
\newtheorem{lemma}[theorem]{Lemma}
\newtheorem{proposition}[theorem]{Proposition}
\newtheorem{corollary}[theorem]{Corollary}

\newtheorem{conjecture}[theorem]{Conjecture}
\theoremstyle{definition}
\newtheorem{definition}[theorem]{Definition}
\theoremstyle{plain}
\newcommand{\Hom}{\operatorname{Hom}}
\newcommand{\End}{\operatorname{End}}
\newcommand{\Aut}{\operatorname{Aut}}
\newcommand{\Ext}{\operatorname{Ext}}
\newcommand{\Hilb}{\operatorname{Hilb}}
\newcommand{\ch}{\operatorname{ch}}
\newcommand{\Vir}{\mathrm{Vir}}
\newcommand{\I}[1]{\mathbf 1_{\{#1\}}}
\numberwithin{equation}{section}
\newcommand{\kk}{\Bbbk}
\newcommand{\gr}{\operatorname{gr}}
\newcommand{\wt}{\operatorname{wt}}
\newcommand{\norm}[1]{\lVert#1\rVert}\newcommand{\CT}{\operatorname{CT}}
\newcommand{\one}{\mathbf1}

\newcommand{\A}{\mathcal A}
\newcommand{\G}{\mathcal G}
\newcommand{\eps}{\varepsilon}
\newcommand{\Z}{\mathbb Z}
\newcommand{\N}{\mathbb Z_{\ge0}}
\newcommand{\gb}[2]{\begin{bmatrix}#1\\#2\end{bmatrix}_q}

\newcommand{\Sop}{\mathcal S}

\newcommand{\C}{\mathcal C}
\newcommand{\K}{\mathcal K}
\newcommand{\J}{\mathcal J}

\hypersetup{bookmarksdepth=2,pdftitle={Nahm sums and principal subspaces}}
\makeatletter
\renewcommand{\paragraph}{\@startsection{paragraph}{4}%
  {\z@}{.7\baselineskip \@plus .2\baselineskip}%
  {.25\baselineskip}{\normalfont\normalsize\bfseries}}
\renewcommand{\l@section}{\@tocline{1}{2pt}{0pt}{}{\bfseries}}
\renewcommand{\l@subsection}{\@tocline{2}{0pt}{1.5em}{3em}{}}
\makeatother

\title{Nahm sums and principal subspaces}
\author{Antun Milas}
\address{Max Planck Institute for Mathematics, Vivatsgasse 7, 53111 Bonn, Germany}
\address{{\em Permanent address:} Department of Mathematics and Statistics, SUNY-Albany, Albany NY 12222, USA}

\begin{document}
\begin{abstract}
This is the first of two papers devoted to the modularity
and representation-theoretic interpretation of Nahm sums
arising from principal subspaces of affine Lie algebras at positive integral levels.

In Part~I we realize normalized level-one principal subspace series as
characters or supercharacters of modules for vertex algebras and
vertex superalgebras. We prove congruence modularity in types $C_n,D_n,E_6,E_8$ and $F_4$, and
conjecture character formulas in type $B_n$. In type $D_n$ a
quadratic monomial degeneration proves classical freeness.
A single $q$-difference recurrence for both parities reduces the
Nahm sums to finitely many shifted type $A$ sums. Hall--Littlewood
identities and theta decomposition evaluate these sums and their
branching functions. In type $C_n$ a Durfee expansion gives
$H_{C_n}=H_{A_{n-1}}H_{A_n}$. The exceptional realizations include
a Ramond module for $\mathcal W_{-3/2}(F_4,f_{\min})$ in type $E_6$
and parity components of $L_1(\mathfrak{osp}(1|8))$-modules in
type $E_8$. We also study tadpole sums and higher-level growth.
Part~II identifies the level-one $ADE$ series at $q^2$ with
Chevalley twining characters of level-three parafermion algebras
and proves modularity in type $E_7$.
In particular, this completes the proof of modularity
of all level-one Nahm sums of type $ADET$.
\end{abstract}
\maketitle

\section{Introduction}\label{sec:introduction and notation} 
Feigin--Stoyanovsky's principal subspaces connect the representation theory of affine
Lie algebras with multivariate $q$-series. Their character formulas
are often fermionic sums, whereas identities with characters of
rational vertex algebras or vertex superalgebras provide bosonic
expressions and modular transformations.

This is Part~I of a two-part study. Here we ask which vertex
algebras and which of their modules realize the principal subspace
characters. In Part~II \cite{Twining} we ask how the same series
arise from an involution on the parafermion algebra of the original
Lie algebra. The two questions meet in type $E_7$, where the
parafermion calculation gives the character identity needed to
complete the level-one $ADE$ modularity results. We explain the
relation between the two constructions and the deformation problem
they suggest in Subsection~\ref{intro:twining}.

We work over the complex numbers, except in the quiver counting argument.
For a simple Lie algebra, or a basic Lie superalgebra,
$\mathfrak g$, write $V^k(\mathfrak g)$ for its universal affine
vertex (super)algebra at level $k$ and $L_k(\mathfrak g)$ for the
simple quotient. We use the standard invariant form, with long
roots of an ordinary simple Lie algebra having squared length two.
At a noncritical level, the conformal grading is the Sugawara
grading. The notation $L_k(\mathfrak g;\lambda)$ denotes the simple
affine highest weight module of level $k$ with finite highest
weight $\lambda$, whenever it is a module for $L_k(\mathfrak g)$.
In particular, $L_k(\mathfrak g;0)=L_k(\mathfrak g)$.
We write $\omega_j$ for fundamental weights and put $\omega_0=0$;
the orthosymplectic labels and parity choices are specified where
they occur. 

Let $X_N$ be a finite irreducible root system, let
$\mathfrak g_{X_N}$ be its simple Lie algebra, and let
$\mathfrak n_+$ be the positive nilpotent subalgebra. The principal subspace and its unnormalized character are defined by 
\[
 W_{X_N}:=U(\mathfrak n_+\otimes t^{-1}\mathbb C[t^{-1}])\one
                \subset L_1(\mathfrak g_{X_N}),
 \qquad H_{X_N}(q)=\operatorname{Tr}_{W_{X_N}}q^{L_0}.
\]
The grading is inherited from the affine algebra; the principal
subspace does not contain its conformal vector. If $X_N$ is
simply laced, its charge-graded character is the Nahm sum
\begin{equation}\label{intro:Nahm}
 H_{X_N}(\mathbf x;q)=
 \sum_{\mathbf m\in\N^N}
 \frac{\mathbf x^{\mathbf m}
     q^{\frac12\mathbf m^{\mathsf T}C_{X_N}\mathbf m}}
      {\prod_i(q)_{m_i}},\qquad
 (q)_m=\prod_{a=1}^m(1-q^a),\quad(q)_0=1,
\end{equation}
where $C_{X_N}$ is the Cartan matrix and
$H_{X_N}(q)=H_{X_N}(\mathbf1;q)$. We use
$(a;q)_m=\prod_{j=0}^{m-1}(1-aq^j)$, with the analogous convention
for $m=\infty$, and write $(q)_\infty=(q;q)_\infty$.
Principal subspaces were introduced by Feigin--Stoyanovsky
\cite{FS}; character formulas and presentations were developed
in \cite{Georgiev,CLM}.

For non-simply laced types $B,C,F,G$, the same representation-theoretic definition
of $H_{X_N}$ gives the appropriate analogue of
\eqref{intro:Nahm}. The quasiparticle formulas of
\cite{ButoracBC,ButoracG2,ButoracKozic} involve several occupation
numbers at short root vertices, quadratic exponents, and finite
$q$-Pochhammer denominators. We call these principal subspace
characters \emph{Nahm-type series}. In the formulas used here,
successive differences of the ordered occupation numbers give
independent nonnegative summation variables and ordinary Nahm
sums, generally of rank larger than $N$. The root lengths enter
through the quasiparticle conditions, so the character is not
obtained merely by replacing $C_{X_N}$ in \eqref{intro:Nahm} by
a non-simply laced Cartan matrix. This choice of series retains
both the affine conformal grading and its representation-theoretic
meaning; for example, the coefficient of $q$ is
$\dim\mathfrak n_+=|\Delta_+(X_N)|$.

We study classical freeness, which identifies an associated
graded algebra with an arc algebra, and modularity after a
rational $q$-shift. A character identity may realize a normalized principal subspace
series as a module character or supercharacter without identifying
the principal subspace itself with the acting vertex algebra.

For a nilpotent element $f\in\mathfrak g$, let
$\mathcal W^k(\mathfrak g,f)$ be the universal affine
$\mathcal W$-algebra obtained by quantum Drinfeld--Sokolov reduction,
and let $\mathcal W_k(\mathfrak g,f)$ be its simple quotient, with
the conformal structure of the specified reduction. We abbreviate
$\mathcal W_k(\mathfrak g,f_{\mathrm{prin}})$ to
$\mathcal W_k(\mathfrak g)$; the notation $f_{\min}$ instead denotes
a minimal nilpotent element.  Labels for $\mathcal W$-modules are
specified with each realization. For a vertex subalgebra $U\subset V$,
$\operatorname{Com}(U,V)$ denotes the commutant, with the difference
conformal vector when the coset construction applies. We write
$V_L$ for a lattice vertex algebra and $\mathcal F(m)$ for the
vertex superalgebra of $m$ free fermions.

The parity reversal of a supermodule is denoted by $\Pi$.
Superscripts $\bar0,\bar1$, or $+,-$ when explicitly used for
parity, denote its even and odd components. A Ramond module means
a parity-twisted module, or the specified involution-twisted module
for a half-integrally graded algebra; the twisting automorphism
is stated in each case.
Throughout, $q=e^{2\pi i\tau}$, and affine, $\mathcal W$-algebra,
and Virasoro characters
include $q^{-c/24}$. Thus
\[
 \ch M=\operatorname{Tr}_M q^{L_0-c/24},\qquad
 \operatorname{sch}M=\operatorname{Tr}_M(-1)^Fq^{L_0-c/24},
\]
where $F$ is $0$ on even vectors and $1$ on odd vectors.
For coprime integers $p,q\ge2$, we use the uniform notation
\begin{equation}\label{intro:Vir-data}
 \Vir_{p,q}^{r,s}:=L(c_{p,q},h_{r,s}^{p,q}),\qquad
 c_{p,q}=1-\frac{6(p-q)^2}{pq},\qquad
 h_{r,s}^{p,q}=\frac{(qr-ps)^2-(p-q)^2}{4pq},
\end{equation}
where $L(c,h)$ is the irreducible Virasoro highest weight module
of central charge $c$ and highest weight $h$, and
$1\le r\le p-1$, $1\le s\le q-1$. The modules satisfy
$\Vir_{p,q}^{r,s}\cong\Vir_{p,q}^{p-r,q-s}$, and
$\Vir_{p,q}=\Vir_{p,q}^{1,1}$ denotes the (simple) vacuum algebra.
An ordinary character of a module with lowest conformal
weight $h$ has leading exponent $h-c/24$; the same holds for a
supercharacter when the lowest space has nonzero superdimension.
The normalizing exponent of a principal subspace series therefore
does not, by itself, determine the central charge of a realizing
algebra.

We write $\mathcal V_X$ for the realizing vertex algebra or vertex
superalgebra and $\mathcal M_X$ for the specified module. The
character identities we consider have the form
\[
 q^{-\delta_X}H_X(q)=\ch\mathcal M_X
 \quad\text{or}\quad
 q^{-\delta_X}H_X(q)=\operatorname{sch}\mathcal M_X.
\]
The acting algebra, the trace, and the status of the identity are
given in each case. The notation does not assert irreducibility
or a vertex algebra structure on $\mathcal M_X$. If the acting
algebra is ordinary, a difference of two module characters is
realized by placing the two modules in opposite parities.
In type $A$, $\mathcal M_{A_{2r}}=L_1(\mathfrak{sp}_{2r})$ and
$\mathcal M_{A_{2r-1}}=L_1(\mathfrak{osp}(1|2r))$ are vacuum
modules. Below, $\mathcal M_{D_{2r}}$ and $\mathcal M_{D_{2r+1}}$
are also denoted by $\mathcal M_r$ and $\mathcal N_r$, respectively.

\subsection{Type \texorpdfstring{$A_n$}{An}: the known identities}\label{intro:A}
For a graded vertex algebra $V$, Li's filtration gives a canonical
surjection
\begin{equation}\label{intro:arcmap}
 J_\infty(R_V)\twoheadrightarrow\gr^{\rm Li}V,
 \qquad R_V=V/C_2(V).
\end{equation}
The algebra is \emph{classically free} when this map is an
isomorphism \cite{LiAbelian,ArakawaC2,vEH}.

The rank-one case is already implicit in the principal subspace
presentation of Calinescu--Lepowsky and the author \cite{CalLM1} and the
Rogers--Ramanujan recursion of Capparelli--Lepowsky and the author
\cite{CapLM1}: the level-one $A_1$ principal subspace is the
commutative differential algebra $J_\infty(\mathbb C[x]/(x^2))$.
We spell out this identification in Section~\ref{sec:classical-freeness}.
Li and the author proved classical freeness for all level-one type $A$
principal subspaces by comparing positive root character formulas
with arc Hilbert series \cite{LiMilas}. The quantum dilogarithm
identities of \cite{LiMilas} and the quiver partition identities of \cite{RWY}
provide the starting point for the construction here.

The type $A$ modular character identities are
\begin{align}
 q^{-c^{\rm sp}_r/24}H_{A_{2r}}(q)
   &=\ch L_1(\mathfrak{sp}_{2r}),
 &c^{\rm sp}_r&=\frac{r(2r+1)}{r+2},\label{intro:Aeven}\\
 q^{-c^{\rm osp}_r/24}H_{A_{2r-1}}(q)
   &=\operatorname{sch}L_1(\mathfrak{osp}(1|2r)),
 &c^{\rm osp}_r&=\frac{2r(2r-1)}{2r+3}.\label{intro:Aodd}
\end{align}
The symplectic identity
comes from the deformation method of \cite{FS,Stoyanovsky}; its
bosonic form is recalled in \cite[Theorem~2.1]{WZ}. Warnaar--Zudilin
proved the odd-rank identity as a harmonic theta quotient
\cite[Theorem~1.2]{WZ}. Creutzig--Garner identified the
orthosymplectic supercharacters and proved the higher level
Warnaar--Zudilin conjecture \cite{CG}. These identities establish
level-one modularity in both parities.

The constructions of Stoyanovsky \cite{Stoyanovsky} and
Creutzig--Garner \cite{CG} also give algebraic explanations of
these character identities. We return to the deformation problem
for the other types in Subsection~\ref{intro:twining}.

\subsection{Type \texorpdfstring{$B_n$}{Bn}: character conjectures}\label{intro:B}
Conjecture~\ref{Bn:theta-conj} expresses the
normalized principal subspace character as the difference of two
lattice theta series divided by $\eta(\tau)^n$.
Conjecture~\ref{Bn:char-conj} gives its character interpretation:
the affine factor is $L_1(\mathfrak{sp}_{2r})$ for both
$n=2r$ and $n=2r+1$, and the multiplicity spaces come from the
diagonal $\mathfrak{sl}_2$ coset \eqref{Bn:coset}, formed from
levels $r$ and $-4/3$. In odd rank these multiplicity spaces are
paired with $\Vir_{3r+2,6r+7}^{b+1,2r+3}$ minimal models. The proposed formulas
specify the labels and multiplicities in every rank and recover
the known $B_2$ identity of \cite{LiMilas}.

\subsection{Type \texorpdfstring{$C_n$}{Cn}: factorization and modularity}\label{intro:C}
Theorem~\ref{Cn:factorization} proves the factorization
\[
 H_{C_n}(q)=H_{A_{n-1}}(q)H_{A_n}(q),\qquad n\geq1,
\]
with $H_{A_0}=1$. The proof applies $2n-3$ finite Durfee
expansions to each side for $n\geq2$, producing a common sum with
identical denominator and quadratic exponent. For $n=2$ this
recovers \cite[Section~6.3, equation~(34)]{LiMilas}.
The known type $A$ identities identify the normalization with
the vacuum supercharacter of
\[
 L_1(\mathfrak{sp}_{2\lfloor n/2\rfloor})\otimes
 L_1(\mathfrak{osp}(1|2\lceil n/2\rceil)),
\]
and prove modularity (Corollary~\ref{Cn:modularity}).
Section~\ref{Cn:classical} gives separate evidence for classical
freeness: the canonical arc map is injective in polynomial degrees
at most two in every rank, and in all conformal weights at most
eleven for $C_3$. Classical freeness in arbitrary rank is stated
as Conjecture~\ref{Cn:classical-conjecture}.

\subsection{Type \texorpdfstring{$D_n$}{Dn}: classical freeness and modularity}\label{intro:D}
For the orientation
$1\to\cdots\to n-2$, $n-2\to n-1,n$, we first give all Hom
dimensions between indecomposables. The Dynkin identity of
Reineke--Rim\'anyi \cite{Reineke,Rimanyi} then expresses
$H_{D_n}(\mathbf x;q)$ as a sum with exponent
$\dim\End_Q(U)$. A second positive root expansion, obtained by
explicit quantum pentagon substitutions, has exponent
$\widehat B_n(\mathbf m)=\frac12\mathbf m^{\mathsf T}G_n\mathbf m$,
where $G_n$ has diagonal two and off-diagonal entries zero or one.
The latter expansion is adapted to the quadratic relations.

\begin{theorem}\label{arc:thm:main}
For $W_n=W_{D_n}$ and every $n\ge4$,
\begin{equation}\label{arc:eq:main}
 \Hilb_{\mathbf x,q}J_\infty(R_{W_n})
 =\sum_{\mathbf m\in\N^{\Delta_+}}
  \frac{\mathbf x^{\sum_\beta m_\beta\beta}
           q^{\widehat B_n(\mathbf m)}}
       {\prod_\beta(q)_{m_\beta}}
 =H_{D_n}(\mathbf x;q).
\end{equation}
The canonical map $J_\infty(R_{W_n})\to\gr^{\rm Li}W_n$ is an
isomorphism. Moreover $R_{W_n}$ is defined by quadratic relations
and admits the quadratic monomial degeneration specified by $G_n$.
\end{theorem}

For even Dynkin rank, the modularity theorem has the following form.
\begin{theorem}\label{mod:main}
For $n\ge2$, set
\begin{equation}\label{mod:sn}
 s_n=\frac{n(2n-1)}{6(4n+1)}.
\end{equation}
Then $q^{-s_n}H_{D_{2n}}$ is a weight-zero congruence modular
function, holomorphic on $\mathbb H$ and meromorphic at the cusps.
More precisely,
\begin{equation}\label{mod:mainfactor}
 q^{-s_n}H_{D_{2n}}=\sum_{j=0}^n\Sigma_{n,j}\Phi_{n,j},
\end{equation}
where $\Sigma_{n,j}$ is the harmonic theta quotient
\eqref{mod:seed:normalized} and $\Phi_{n,j}$ is the theta quotient
sum \eqref{mod:jac:torsion}.
\end{theorem}
The odd-rank analogue is Theorem~\ref{odd:main}. Together the two
theorems give the uniform modular normalization
\[
 q^{-d(d-1)/(12(2d+1))}H_{D_d}(q),\qquad d\ge4.
\]

\subsubsection{Branching cosets}\label{intro:branching}
For even rank, put $\mathcal S_r=L_1(\mathfrak{osp}(1|2r))$ and
$S_{r,j}=L_1(\mathfrak{osp}(1|2r);\omega_j)$, with the parity
conventions of Section~\ref{sec:realizations}. Let $(\alpha,\alpha)=2$ and
normalize $H(z)H(w)\sim2r(z-w)^{-2}$. Define
\[
 \mathcal C_r=\operatorname{Com}\left(\mathcal H_{H+\alpha/2},
 L_r(\mathfrak{osp}(1|2))\otimes V_{\Z\alpha}\right),
 \qquad c_{\mathcal C_r}=\frac{2r}{2r+3}.
\]
Let $\mathcal B_{r,j}$ be the fixed-charge modules
\eqref{real:B}, with charge $-r-1/2$ and the indicated parity reversal.
\begin{theorem}\label{real:main}
The $\mathcal S_r\otimes\mathcal C_r$-module
\begin{equation}\label{real:M}
 \mathcal M_{D_{2r}}:=\mathcal M_r=\bigoplus_{j=0}^rS_{r,j}\otimes\mathcal B_{r,j}
\end{equation}
satisfies the following supercharacter and central charge formulas
\begin{equation}\label{real:main:identity}
 \operatorname{sch}\mathcal M_{D_{2r}}=q^{-s_r}H_{D_{2r}},
 \qquad c_{\mathcal S_r\otimes\mathcal C_r}=\frac{4r^2}{2r+3}.
\end{equation}
\end{theorem}

For odd rank, take $(\beta,\beta)=6$ and the same Cartan normalization.
Set
\begin{equation}\label{odd:coset:intro}
 J_r=H+\beta/2,\qquad
 \mathcal D_r=\operatorname{Com}\left(\mathcal H_{J_r},
 L_r(\mathfrak{sl}_2)\otimes V_{\Z\beta}\right),
 \qquad c_{\mathcal D_r}=\frac{3r}{r+2}.
\end{equation}
Define its multiplicity modules by
\begin{equation}\label{odd:coset:Fock:intro}
 L_r(\mathfrak{sl}_2;\ell\omega_1)\otimes
 V_{\Z\beta+\varepsilon\beta/3}
 \cong\bigoplus_{s\in\Z}\mathcal F_s^{J_r}
                     \otimes\mathcal M^\varepsilon_{r;\ell,s},
 \qquad\varepsilon\in\{+1,-1\}.
\end{equation}
Here $\mathcal F_s^{J_r}$ is the Fock module of charge $s$.
\begin{theorem}\label{odd:coset:main}
For $r\ge2$ and $0\le j\le r$, the normalized branches satisfy
\begin{equation}\label{odd:coset:branch}
 \Phi^{\mathrm o}_{r,j}=(-1)^{j+1}
 \left(\ch\mathcal M^+_{r;r-j,-r-1}
              -\ch\mathcal M^-_{r;r-j,-r-1}\right).
\end{equation}
Regard the multiplicity modules as purely even and set
\begin{align}
 \mathcal B^{\mathrm o}_{r,j}
 &=\Pi^{j+1}\left(\mathcal M^+_{r;r-j,-r-1}
                    \oplus\Pi\mathcal M^-_{r;r-j,-r-1}\right),
                    \label{odd:coset:B}\\
 \mathcal M_{D_{2r+1}}:=\mathcal N_r&=\bigoplus_{j=0}^r
 L_1(\mathfrak{sp}_{2r};\omega_j)\otimes\mathcal B^{\mathrm o}_{r,j}.
                    \label{odd:coset:N}
\end{align}
Then
\begin{equation}\label{odd:coset:total}
 \operatorname{sch}\mathcal N_r
 =q^{-r(2r+1)/(6(4r+3))}H_{D_{2r+1}},\qquad
 c_{L_1(\mathfrak{sp}_{2r})\otimes\mathcal D_r}=2r.
\end{equation}
\end{theorem}
The acting algebra in the odd-rank theorem is ordinary; the
$\Z_2$-grading is on its module. Both realizations use modules
with conformal weights bounded below and finite-dimensional
graded pieces. Neither asserts a vertex algebra extension
structure on the module realizing the Nahm sum.

\subsection{Type \texorpdfstring{$E_6$}{E6}: a character identity and modularity}\label{intro:E6-results}
Theorem~\ref{thm:exceptional-E6} proves
\begin{equation}\label{intro:E6}
\begin{aligned}
q^{-1/5}H_{E_6}(q)
={}&\ch L_1(\mathfrak{sp}_6)\,\ch\Vir_{3,5}^{1,2}+\ch L_1(\mathfrak{sp}_6;\omega_3)\,\ch\Vir_{3,5}^{1,3}.
\end{aligned}
\end{equation}
The proof in Subsection~\ref{E6:durfee-proof} applies three
finite Durfee expansions to the original six-variable sum and
two to an auxiliary seven-variable sum. The resulting
nine-variable sums have identical quadratic exponents and
denominators. A finite telescoping identity for alternating
shifts of the $A_6$ sum then separates the auxiliary index into
its even and odd parts. The known type $A_6$ and $(3,5)$ fermionic
character identities identify these parts with the two products
in \eqref{intro:E6}.

In particular, $q^{-1/5}H_{E_6}$ is a modular function on a
congruence subgroup. Its realizing module $\mathcal M_{E_6}$ is
a Ramond module for the minimal $\mathcal W$-algebra
$\mathcal W_{-3/2}(F_4,f_{\min})$, with central charge $18/5$
and lowest conformal weight $-1/20$; these give the leading
exponent $-1/5$. Its restriction to
$L_1(\mathfrak{sp}_6)\otimes\Vir_{3,5}$ has the two summands
whose characters occur in \eqref{intro:E6}.

\subsection{Type \texorpdfstring{$E_7$}{E7}: theta functions and lattice orbifolds}\label{intro:E7}
The character identity proved in Part~II \cite[Section~8]{Twining} is
\begin{equation}\label{intro:E7-identity}
 q^{-1/4}H_{E_7}(q)
 =\frac{\Theta_{E_6}(q)+\Theta_{A_6}(q)}{2\eta(\tau)^6}
 =\ch V_{E_6}^{+}+\ch V_{A_6}^{-}.
\end{equation}
Here $\Theta_L(q)=\sum_{\lambda\in L}q^{(\lambda,\lambda)/2}$,
and $V_L^\pm$ are the eigenspaces of the standard lift of lattice
negation. In the notation of this paper,
\[
 \mathcal V_{E_7}=V_{E_6}^+\oplus V_{A_6}^+,\qquad
 \mathcal M_{E_7}=V_{E_6}^+\oplus V_{A_6}^-.
\]
The two summands of the acting algebra are
$L_1(\mathfrak{sp}_8)$ and $L_2(\mathfrak{so}_7)$, both of central
charge six. The second summand of the module is
$L_2(\mathfrak{so}_7;2\omega_1)$. The direct sum algebra has a
two-dimensional weight-zero space.

For $E_6$ and $E_8$ we prove the principal subspace identities
directly in Section~\ref{sec:exceptional}. For $E_7$ the proof
of \eqref{intro:E7-identity} uses the equivariant degeneration
and the affine trace calculation in Part~II.

\subsection{Type \texorpdfstring{$E_8$}{E8}: parity sectors and principal \texorpdfstring{$\mathcal W$}{W} characters}\label{intro:E8}
Theorem~\ref{thm:exceptional-E8} proves
\begin{equation}\label{intro:E8-identity}
 q^{-10/33}H_{E_8}(q)=\ch\mathcal R^++\ch\mathcal U^-.
\end{equation}
Here $\mathcal U$ is an untwisted $L_1(\mathfrak{osp}(1|8))$-module
and $\mathcal R$ is its parity-twisted spectral flow. Their selected
parity components are modules for the even subalgebra. The branching
factors are modules for the principal algebra
$\mathcal W_{-49/11}(\mathfrak{sp}_8)$.
An explicit Durfee reduction gives shifted $A_8$ sums. A translation
identity with paired variables and a refined Hall--Littlewood insertion
then prove the two parity identities separately. See
\eqref{E8:even} and \eqref{E8:odd}.

\subsection{Type \texorpdfstring{$F_4$}{F4}: affine and Virasoro characters}\label{intro:F4}
Corollary~\ref{cor:characters} identifies the
normalized series with the ordinary character of the explicit
module $\mathcal M_{F_4}$ in \eqref{F4:module} over
$L_1(\mathfrak{sp}_4)\otimes L_1(\mathfrak{sl}_2)\otimes\Vir_{3,5}$.
It also admits a description using five free fermions and a
parity-twisted $L_1(\mathfrak{osp}(1|2))$-module.

\subsection{Type \texorpdfstring{$G_2$}{G2}: the known character identity}\label{intro:G2}
Theorem~\ref{G2:theorem} \cite{Milas}
identifies the normalized series with the character of a
two-summand module over
$L_1(\mathfrak{sl}_2)\otimes\Vir_{3,11}$.

\subsection{Twisted principal subspaces and tadpoles}\label{intro:tadpoles}
The same perspective includes the tadpole sums $H_{T_n}$.
They are characters of the principal subspaces of the basic
$A_{2n}^{(2)}$-modules, with the grading convention of
Calinescu--Penn and the author \cite{CMP}; in particular, they are series
in $q^{1/2}$. The tadpole matrix is symmetric, with adjacent
entries $-1$ and diagonal $(2,\ldots,2,1)$, so these are ordinary
Nahm sums. The Wronskian identity of Chern--Tran--Wakhare
\cite{CTW}, proving the conjecture of Wang and the author \cite{MW},
establishes their modularity in every rank; we recall it in
Theorem~\ref{T:Wronskian}.

The two parities lead to different representation-theoretic
interpretations. For $T_{2r+1}$, Conjecture~\ref{T:Ramond}
proposes the product of a free fermion vacuum character and an
ordinary Ramond module character of
$L_1(\mathfrak{osp}(1|2r))$. We verify the case $r=1$ in
Subsection~\ref{T:subsection:Ramond}. For $T_{2r}$, $r\ge3$, the affine
expression \eqref{eq:tadpole-affine-spinor} involves two
level-four spinorial $\mathfrak{so}_{2r}$-modules and a factor
$2^{-(r-1)}$. Proposition~\ref{prop:tadpole-spinor-divisibility}
explains the integrality of this division degree by degree.
Restriction to a finite subgroup of $\operatorname{Spin}(2r)$
removes the common spinor multiplicity and gives the signed
character interpretation \eqref{eq:tadpole-orbifold-multiplicities}
in terms of modules for a fixed-point algebra.

\subsection{Character realizations and the twining theorem of Part~II}
\label{intro:twining}

Suppose that $\mathfrak g$ is simply laced of type $X$. In the
realizations above, the acting algebra $\mathcal V_X$ depends on
the type and may involve a different Lie algebra. Part~II
\cite{Twining} keeps $\mathfrak g$ fixed and changes the affine
level. Write
\[
 K(\mathfrak g,\ell)=\operatorname{Com}
  \bigl(M_{\mathfrak h},L_\ell(\mathfrak g)\bigr)
\]
for the parafermion algebra, where $M_{\mathfrak h}$ is the Cartan
Heisenberg algebra. The Chevalley involution $\sigma$ sends
$h_i$ to $-h_i$ and interchanges $e_i$ and $-f_i$.
It preserves $K(\mathfrak g,\ell)$. Let $H_{\mathfrak g,k}$ be the
homogeneous character of the vacuum principal subspace in
$L_k(\mathfrak g)$, so that $H_{\mathfrak g,1}=H_X$.
The proposed identity at positive integral level $k$ is
\begin{equation}\label{intro:twining-identity}
 H_{\mathfrak g,k}(q^2)
 =\operatorname{Tr}_{K(\mathfrak g,2k+1)}\!
       \left(\sigma q^{L_0}\right).
\end{equation}
Part~II proves \eqref{intro:twining-identity} for type $A$ at every
positive integral level and for all types $A,D,E$ at $k=1$.
In types $D$ and $E$ at $k>1$ the equality remains conjectural.
Part~II evaluates the affine side and gives numerical evidence
in those cases.

The argument at $k=1$ explains the substitution $q\mapsto q^2$.
Let $C_X$ be the Cartan matrix. The charged parafermion space
$\mathcal P_X$ at affine level three contains $K(\mathfrak g,3)$
as its zero-charge component. Part~II \cite[Subsection~8.3]{Twining}
constructs a $\sigma$-invariant filtration $F$ with
\begin{equation}\label{intro:twining-degeneration}
 (\gr_F\mathcal P_X,\sigma)\cong(W_{B_X},\widehat\sigma),
 \qquad B_X=\frac13
 \begin{pmatrix}2C_X&C_X\\ C_X&2C_X\end{pmatrix}.
\end{equation}
Here $W_{B_X}$ is a generalized principal subspace with two
generators for each simple root. The involution exchanges the two
sets of generators. The trace on $\mathcal P_X$ equals the trace
on $K(\mathfrak g,3)$, since negation pairs the nonzero charge
classes in $2Q/6Q$, where $Q$ is the root lattice. In the associated
graded space only equal occupations $(m,m)$ contribute. Their
lowest vector has sign $+1$ and degree $m^{\mathsf T}C_Xm$.
On the graded dual of the multiplicity space, the involution
exchanges two copies of the symmetric polynomial ring in $m_i$
variables for each color $i$. In a homogeneous tensor basis only
vectors $v\otimes v$ contribute to the trace, each with twice the
degree of $v$. Thus
\[
 \operatorname{Tr}_{W_{B_X}}\!\left(\widehat\sigma q^{L_0}\right)
 =\sum_{m\in\N^{\operatorname{rank}X}}
   \frac{q^{m^{\mathsf T}C_Xm}}{\prod_i(q^2;q^2)_{m_i}}
 =H_X(q^2).
\]
The Rees family $\bigoplus_{p\ge0}t^p F_p\mathcal P_X$ is flat
in each conformal degree \cite[Corollary~8.4]{Twining}. Indeed, if $v_i$ form a basis adapted to the filtration
in that degree and $p_i$ are their filtration degrees, then
$t^{p_i}v_i$ form a basis over $\mathbb C[t]$. The nonzero fibers
are isomorphic to $\mathcal P_X$ and the fiber at zero is $W_{B_X}$.
The involution trace on this last fiber recovers the principal
subspace character.

For example, Theorem~\ref{real:main} and Part~II give
\[
 \bigl(\operatorname{sch}\mathcal M_{D_4}\bigr)(2\tau)
 =q^{-2/9}H_{D_4}(q^2)
 =\operatorname{Tr}_{K(\mathfrak{so}_8,3)}
       \left(\sigma q^{L_0-2/9}\right).
\]
The left-hand side uses module parity for an algebra of central
charge $16/7$. The right-hand side uses the Chevalley involution
on an algebra of central charge $16/3$.

The type $A$ constructions of Stoyanovsky \cite{Stoyanovsky}
and Creutzig--Garner \cite{CG} suggest a further question.
Can one recover $W_X$ by deforming the realizing pair
$(\mathcal V_X,\mathcal M_X)$ of Part~I?
For an ordinary vacuum realization one seeks a graded flat family
with generic fiber $\mathcal V_X$ and special fiber $W_X$.
For a nonvacuum realization one seeks a family of pairs
$(\mathbf V,\mathbf M)$ over $\mathbb C[t]$ with
\[
 (\mathbf V_a,\mathbf M_a)\cong(\mathcal V_X,\mathcal M_X)
 \quad(a\ne0),\qquad
 \deg_{\mathcal M_X}=L_0-c_{\mathcal V_X}/24+\delta_X.
\]
For an ordinary character one would like to identify
$\mathbf M_0$ with $W_X$ in this grading, describe the action
of $\mathbf V_0$ and prove flatness degree by degree.
For a twisted module, such as the Ramond module in type $E_6$,
one must also account for the twisting automorphism.

Equality of supercharacters alone cannot establish flatness, since
it determines only the difference of the even and odd dimensions
in each degree. In odd rank type $A$, Creutzig--Garner
\cite[Theorem~4.6 and Corollary~4.7]{CG} control the defining ideal
of a principal superspace under deformation and recover the
ordinary principal subspace as its homology. A comparable explanation of our
supercharacter identities would require control of the defining
ideals and of the cohomology of the special fiber. How the
realizing pairs of Part~I are related to the degeneration of
the charged parafermion space in Part~II remains open.

\subsection{Proofs and organization}
Sections~\ref{sec:quiver}--\ref{sec:modular-shifts} treat type $D$.
The finite Durfee identity obtained from the quantum pentagon
in Section~\ref{sec:quiver} is used to prove classical freeness
in Section~\ref{sec:classical-freeness}. Section~\ref{sec:modularity}
reduces the shifted type $A$ Nahm sums for both parities of the
rank to one recurrence. Gaussian binomials give its solution,
Hall--Littlewood identities evaluate its initial functions, and
theta decomposition proves modularity of the branching functions.
Sections~\ref{sec:realizations} and~\ref{sec:odd-modularity} give the
coset realizations for even and odd rank, respectively.
The common theta formula in Subsection~\ref{compareD:sec} is the
principal subspace input for the independent affine comparison in
Part~II \cite[Section~5]{Twining}. Section~\ref{sec:modular-shifts}
studies rational linear shifts and determines the four-dimensional
modular representation in rank four.

Section~\ref{sec:exceptional} contains the $E_6$ Durfee transformation
and the $E_8$ parity identities. Section~\ref{Bn:sec} treats types
$B$ and $C$, including the uniform Durfee proof in type $C$.
Sections~\ref{FGT:sec} and~\ref{T:sec} treat $F_4$, $G_2$, and
tadpoles. Section~\ref{sec:higher-level-principal} gives the higher
level matrices and growth conjectures for types $B,C,F,G$ and
concludes with the type $C$ factorization conjecture.

{\bf Use of AI.}  The core ideas in this paper are due to the author and are strongly influenced by joint work with Li  \cite{LiMilas} on $A$-type principal subspaces, as well as recent work on $G_2$ principal subspaces \cite{Milas}. All conjectures were formulated by the author by analyzing the modularity and asymptotic properties of Nahm sums and matching them, via representation-theoretic clues, with known characters of vertex operator algebras (VOAs) and their modules. Once these conjectures were established, the ideas were provided to ChatGPT across a series of sessions to generate proofs of the required identities. The most extensive prompting and iterative work occurred in Sections~4.2--4.9 and Section~\ref{sec:exceptional}. Finally, the manuscript text and formal proofs were drafted and refined through guided discussions with ChatGPT.


\section{Quiver character formulas and the quantum pentagon}
\label{sec:quiver}
A finite quiver $Q=(Q_0,Q_1)$ consists of vertices $Q_0$ and oriented
arrows $Q_1$. A finite-dimensional representation over a field $\kk$
assigns a vector space $U_i$ to each vertex and a linear map
$U_a:U_i\to U_j$ to each arrow $a:i\to j$. A morphism is a family
of linear maps commuting with the arrow maps. These representations
are equivalently finite-dimensional modules over the path algebra
$\kk Q$, and their dimension vectors are
$\dim U=(\dim_\kk U_i)_{i\in Q_0}$.

A nonzero representation is indecomposable if it is not a direct
sum of two nonzero representations. Over an algebraically closed
field, Gabriel's theorem says that a connected finite quiver has
only finitely many indecomposable isomorphism classes precisely
when its underlying graph is of type $A$, $D$, or $E$. In that
case, dimension vectors give a bijection from those classes to
the positive roots \cite{Gabriel}; see also \cite[Chapter~VII]{ASS}.
The Krull--Schmidt theorem then parametrizes every representation
by its indecomposable multiplicities. In type $D$ we use explicit
split representatives, so the same parametrization is available
over the finite fields needed for counting.

Let $n\ge4$, $\ell=n-2$, and orient the Dynkin diagram of type $D_n$ by
\[
 Q:\quad1\longrightarrow\cdots\longrightarrow\ell,
 \qquad \ell\longrightarrow+,
 \quad\ell\longrightarrow-.
\]
The leaves $+,-$ are vertices $n-1,n$. Fix an orthonormal basis
$\varepsilon_1,\ldots,\varepsilon_n$ of $\mathbb{R}^n$ and write
\begin{equation}\label{quiv:rootlabels}
 M_{ij}=\varepsilon_i-\varepsilon_j,\qquad
 P_{ij}=\varepsilon_i+\varepsilon_j\quad(1\le i<j\le n).
\end{equation}
These denote positive roots. The simple roots are
$M_{12},\ldots,M_{n-1,n},P_{n-1,n}$; $U_\beta$ will denote the
indecomposable representation of dimension vector $\beta$ in this basis.
Thus $\mathbf x^\beta$ records simple root coordinates, not the
coordinates in the $\varepsilon_i$ basis.
We use the multivariate Nahm sum
\begin{equation}\label{eq:HDn-multivariate}
 H_{D_n}(\mathbf x;q)
 =\sum_{\mathbf d\ge0}
   \frac{\mathbf x^{\mathbf d}
       q^{\frac12\mathbf d^{\mathsf T}C_{D_n}\mathbf d}}
        {\prod_i(q)_{d_i}}.
\end{equation}

\subsection{Indecomposables and the endomorphism form}
\label{subsec:indecomposables}\label{subsec:hom}
Representations are defined over an arbitrary field $\kk$. All omitted
spaces and maps are zero. A thin representation has one-dimensional
spaces on its support and identity maps on supported arrows. The
indecomposables are well-known \cite{Gabriel}; see also
\cite[Section~VII.5]{ASS}:
\begin{itemize}
\item $\mathsf I[a,b]$, $1\le a\le b<\ell$: the thin spine interval
      $a,\ldots,b$;
\item $\mathsf F[a,S]$, $1\le a\le\ell$, $S\subseteq\{+,-\}$:
      the thin representation on $a,\ldots,\ell$ and the leaves in $S$;
\item $\mathsf T[a,b]$, $1\le a<b\le\ell$: dimensions one on
      $a,\ldots,b-1$, two on $b,\ldots,\ell$, and one at each leaf;
      the transition map is $z\mapsto(z,z)$, the two-dimensional
      spine maps are identities, and the leaf maps are the two
      coordinate projections;
\item $\mathsf L_+,\mathsf L_-$: the leaf simples.
\end{itemize}
Their root labels are
\[
\begin{array}{c|c@{\qquad}c|c}
\mathsf I[a,b]&M_{a,b+1}&\mathsf F[a,\varnothing]&M_{a,n-1}\\
\mathsf F[a,\{+\}]&M_{a,n}&\mathsf F[a,\{-\}]&P_{a,n}\\
\mathsf F[a,\{+,-\}]&P_{a,n-1}&\mathsf T[a,b]&P_{a,b}\\
\mathsf L_+&M_{n-1,n}&\mathsf L_-&P_{n-1,n}.
\end{array}
\]
Every endomorphism of a listed representation is scalar.
For the thick representation the leaf
maps force a diagonal central matrix, and the line $\kk(1,1)$ forces
equal diagonal entries. Thus the listed representations remain indecomposable over
$\overline{\kk}$. Their dimension vectors exhaust the positive
roots, so Gabriel's theorem gives the classification over
$\overline{\kk}$.

For completeness, let $U\ne0$ be a representation over $\kk$ and
choose a listed $V$ such that $V_{\overline{\kk}}$ is a summand of
$U_{\overline{\kk}}$. The composition pairing
\[
 \Hom_Q(V,U)\times\Hom_Q(U,V)\longrightarrow\End_Q(V)=\kk
\]
is nonzero after extension of scalars. Indeed, the Hom spaces
commute with scalar extension, being kernels of linear maps, and
the inclusion and projection compose to the identity. Hence the
pairing is already nonzero over $\kk$. Rescaling one of the two maps
gives a splitting over $\kk$, and induction on the total dimension
proves completeness over every field.

Put $h(U,V)=\dim\Hom_Q(U,V)$ and let $\I{E}$ be $1$ if $E$ holds
and $0$ otherwise.
The following table specifies the quadratic form used below.
\begin{proposition}\label{thm:hom}
With source indexing rows and target indexing columns, the Hom
dimensions are
\[
\resizebox{\textwidth}{!}{$
\begin{array}{c|cccc}
 &\mathsf I[c,d]&\mathsf F[c,R]&\mathsf T[c,d]&\mathsf L_t\\\hline
\mathsf I[a,b]&\I{c\le a\le d\le b}&0&0&0\\[2pt]
\mathsf F[a,S]&\I{c\le a\le d}
 &\I{c\le a}\I{R\subseteq S}
 &\I{c\le a<d}\I{|S|=2}+\I{d\le a}|S|&0\\[2pt]
\mathsf T[a,b]&\I{c\le a\le d}+\I{c\le b\le d}
 &(2-|R|)\I{c\le a}+\I{R=\varnothing}\I{a<c\le b}
 &\I{c\le a}\I{d\le b}(1+\I{d\le a})&0\\[2pt]
\mathsf L_s&0&\I{s\in R}&1&\I{s=t}
\end{array}$}
\]
where $d<\ell$ in the first column and $c<d\le\ell$ in the third.
\end{proposition}
\begin{proof}
For a representation $U$, write $U_i$ for its space at vertex $i$
and $U_{i\to j}$ for its map along an arrow. A morphism
$f:U\to V$ consists of linear maps $f_i:U_i\to V_i$ satisfying
\[
 f_jU_{i\to j}=V_{i\to j}f_i
\]
for every arrow. We use these equations to compute the entries.

\medskip
\noindent\emph{Maps between representations of types
$\mathsf F$ and $\mathsf T$.}
All spine maps of these representations are injective. We may
therefore identify their spine spaces with nested subspaces of
the space at the fork vertex $\ell$. Put
\[
 D=\kk(1,1)\subset\kk^2.
\]
Under these identifications, the spine spaces are
\[
 \mathsf F[a,S]_i=
 \begin{cases}
  0,&i<a,\\
  \kk,&a\le i\le\ell,
 \end{cases}
 \qquad
 \mathsf T[a,b]_i=
 \begin{cases}
  0,&i<a,\\
  D,&a\le i<b,\\
  \kk^2,&b\le i\le\ell.
 \end{cases}
\]

Let $\pi_s^U:U_\ell\to U_s$ denote the arrow to the leaf
$s\in\{+,-\}$, including the zero map when $U_s=0$.
These maps are surjective. A morphism $U\to V$ is uniquely
determined by the linear map
\[
 A=f_\ell:U_\ell\longrightarrow V_\ell.
\]
Indeed, the spine equations force $f_i$ to be the restriction
of $A$ to $U_i$. Such restrictions exist precisely when
\[
 A(U_i)\subseteq V_i
 \qquad(1\le i\le\ell).
\]
At a leaf, the required equation is
\[
 f_s\pi_s^U=\pi_s^V A.
\]
Since $\pi_s^U$ is surjective, a unique $f_s$ exists precisely
when $\pi_s^V A$ vanishes on $\ker\pi_s^U$. Thus the complete
set of conditions on $A$ is
\[
 A(U_i)\subseteq V_i\quad(1\le i\le\ell),
 \qquad
 A(\ker\pi_s^U)\subseteq\ker\pi_s^V
 \quad(s=+,-).
\]
These conditions are both necessary and sufficient.

\smallskip
\noindent
$\mathsf F[a,S]\longrightarrow\mathsf F[c,R]$.
Here $A:\kk\to\kk$ is multiplication by a scalar.
If $a<c$, the source space at $a$ is $\kk$ and the target
space is zero, so $A=0$. Suppose that $c\le a$.
If a leaf belongs to $R$ but not to $S$, the corresponding
leaf equation again forces $A=0$: the source leaf map is
zero and the target leaf map is the identity.
There are no further restrictions when $R\subseteq S$.
Consequently
\[
 h(\mathsf F[a,S],\mathsf F[c,R])
 =\I{c\le a}\I{R\subseteq S}.
\]

\smallskip
\noindent
$\mathsf F[a,S]\longrightarrow\mathsf T[c,d]$.
Write $A(1)=w=(w_+,w_-)\in\kk^2$.
The spine conditions say that
\[
 w\in
 \begin{cases}
  0,&a<c,\\
  D,&c\le a<d,\\
  \kk^2,&d\le a.
 \end{cases}
\]
For each leaf $s\notin S$, the source leaf map is zero,
so the leaf equation requires $w_s=0$.
If $c\le a<d$, a vector in $D$ has the form $(t,t)$.
It can be nonzero only when both leaves belong to $S$;
in that case there is one free parameter.
If $d\le a$, the coordinates indexed by $S$ are free and
the other coordinates vanish. Hence
\[
 h(\mathsf F[a,S],\mathsf T[c,d])
 =\I{c\le a<d}\I{|S|=2}+\I{d\le a}|S|.
\]

\smallskip
\noindent
$\mathsf T[a,b]\longrightarrow\mathsf F[c,R]$.
Now $A:\kk^2\to\kk$ is a functional, which we write as
\[
 A(x,y)=ux+vy.
\]
If $+\in R$, the leaf condition requires $A$ to vanish
on $\ker(x,y\mapsto x)=\kk(0,1)$, so $v=0$.
Similarly, $-\in R$ requires $u=0$.
Before imposing the spine conditions, the space of allowable
functionals therefore has dimension $2-|R|$.

If $c\le a$, the target is already nonzero when the source
begins, so the spine imposes no additional condition.
If $a<c\le b$, the target is zero on the initial
one-dimensional part of the source. We must therefore have
\[
 A(D)=0,\qquad\text{equivalently}\qquad u+v=0.
\]
When $R=\varnothing$, this leaves one parameter.
When $R\ne\varnothing$, at least one of $u,v$ already
vanishes, and the equation $u+v=0$ forces both to vanish.
Finally, if $b<c$, the whole source space $\kk^2$ occurs
before the target begins, so $A=0$. Thus
\[
 h(\mathsf T[a,b],\mathsf F[c,R])
 =(2-|R|)\I{c\le a}
   +\I{R=\varnothing}\I{a<c\le b}.
\]

\smallskip
\noindent
$\mathsf T[a,b]\longrightarrow\mathsf T[c,d]$.
Both leaf maps are coordinate projections. The leaf conditions
require $A$ to preserve each coordinate axis, so
\[
 A=\begin{pmatrix}u&0\\0&v\end{pmatrix}.
\]
If $a<c$, the spine condition at $a$ gives $A(D)=0$.
Since $A(1,1)=(u,v)$, this forces $u=v=0$.

If $b<d$, the source has become $\kk^2$ at vertex $b$,
whereas the target is still contained in $D$.
Thus $A(\kk^2)\subseteq D$. A diagonal matrix with this
property is zero: both $(u,0)$ and $(0,v)$ must belong
to $D$, which forces $u=v=0$.

A nonzero map can therefore occur only when
$c\le a$ and $d\le b$. Under these assumptions,
if $a<d$, the condition at $a$ is $A(D)\subseteq D$,
which is equivalent to $u=v$ and leaves one parameter.
If $d\le a$, the target is already $\kk^2$ when the source
begins, and $u,v$ are independent. This gives
\[
 h(\mathsf T[a,b],\mathsf T[c,d])
 =\I{c\le a}\I{d\le b}\bigl(1+\I{d\le a}\bigr).
\]

\medskip
\noindent\emph{Maps involving finite spine intervals.}
First consider $\mathsf I[a,b]\to\mathsf I[c,d]$.
On the intersection of the two supports, commutativity with
the identity arrows forces every component of a morphism
to be multiplication by the same scalar.
If the supports do not intersect, every component is zero.

Suppose that they intersect. If $a<c$, the arrow entering
vertex $c$ forces this scalar to vanish, because the source
is nonzero on both sides of that arrow while the target
starts at $c$. If $b<d$, the arrow leaving vertex $b$
forces it to vanish, because the source ends at $b$
while the target continues.
Conversely, when $c\le a\le d\le b$, multiplication by any
scalar on vertices $a,\ldots,d$, with zero components elsewhere,
defines a morphism. Hence
\[
 h(\mathsf I[a,b],\mathsf I[c,d])
 =\I{c\le a\le d\le b}.
\]

Next let $U$ be of type $\mathsf F$ or $\mathsf T$, and
consider a map $U\to\mathsf I[c,d]$.
The component at $d$ is a functional
$\lambda:U_d\to\kk$. The identity arrows of the target
determine every earlier component on its support by restriction:
\[
 f_i=\lambda|_{U_i}\qquad(c\le i\le d),
\]
where the source spaces are identified with subspaces of $U_d$.
The arrow entering $c$ requires $\lambda$ to vanish on
$U_{c-1}$; we put $U_0=0$ when $c=1$.
There is no condition at the right endpoint, since the target
space at $d+1$ is zero. Therefore
\[
 \Hom_Q(U,\mathsf I[c,d])
 \cong (U_d/U_{c-1})^*.
\]
For $\mathsf F[a,S]$, the spine dimension increases by one
at $a$. For $\mathsf T[a,b]$, it increases by one at each
of $a$ and $b$. Taking the dimension of this quotient gives
\[
 \begin{aligned}
 h(\mathsf F[a,S],\mathsf I[c,d])
   &=\I{c\le a\le d},\\
 h(\mathsf T[a,b],\mathsf I[c,d])
   &=\I{c\le a\le d}+\I{c\le b\le d}.
 \end{aligned}
\]

In the opposite direction, every map
$\mathsf I[a,b]\to V$, with $V$ of type $\mathsf F$ or
$\mathsf T$, is zero. Indeed, the source ends at $b<\ell$.
The equation for the arrow $b\to b+1$ gives
\[
 V_{b\to b+1}f_b=0.
\]
The target spine map is injective, so $f_b=0$.
Applying the same argument successively along the preceding
arrows gives $f_{b-1}=\cdots=f_a=0$.

\medskip
\noindent\emph{Maps involving leaf simples.}
Since $s$ is a sink, a morphism $\mathsf L_s\to V$ is
an arbitrary linear map $\kk\to V_s$. All arrow equations
are automatic. Hence
\[
 h(\mathsf L_s,V)=\dim V_s.
\]
For the four possible target types this gives, respectively,
\[
 0,\qquad \I{s\in R},\qquad 1,\qquad \I{s=t},
\]
which is the last row of the table.

It remains to consider maps to $\mathsf L_t$.
For a source $U$ of type $\mathsf F$ or $\mathsf T$,
the only potentially nonzero component is $f_t$.
The equation for the arrow $\ell\to t$ is
\[
 f_t\pi_t^U=0.
\]
Since $\pi_t^U$ is surjective, $f_t=0$.
A finite interval has zero space at every leaf, so it also
has no nonzero map to $\mathsf L_t$.
These are the remaining entries in the last column.
\end{proof}

For $\mathbf m=(m_\beta)_{\beta\in\Delta_+}$, set
\begin{equation}\label{quiv:End}
 U(\mathbf m)=\bigoplus_{\beta\in\Delta_+}U_\beta^{\oplus m_\beta},
 \qquad E_n(\mathbf m)
 =\sum_{\beta,\gamma}h(U_\beta,U_\gamma)m_\beta m_\gamma
 =\dim\End_Q U(\mathbf m).
\end{equation}

\subsection{The Dynkin counting identity}
\label{subsec:counting}
The following is the scalar Dynkin identity of Reineke--Rim\'anyi
\cite{Reineke,Rimanyi}. 
We include the orbit counting proof to fix
the exponent and its field independent interpretation.
\begin{theorem}\label{thm:count}
For every dimension vector $\mathbf d$,
\begin{equation}\label{eq:fixed}
 \sum_{\sum_\beta m_\beta\beta=\mathbf d}
   \frac{q^{E_n(\mathbf m)}}{\prod_\beta(q)_{m_\beta}}
 =\frac{q^{\frac12\mathbf d^{\mathsf T}C_{D_n}\mathbf d}}
        {\prod_i(q)_{d_i}}.
\end{equation}
Consequently
\begin{equation}\label{eq:full}
 H_{D_n}(\mathbf x;q)
 =\sum_{\mathbf m\ge0}
   \frac{\mathbf x^{\sum_\beta m_\beta\beta}q^{E_n(\mathbf m)}}
        {\prod_\beta(q)_{m_\beta}}.
\end{equation}
\end{theorem}

\begin{proof}
Fix a dimension vector $\mathbf d=(d_i)_{i\in Q_0}$ and a
finite field $\mathbb F_t$, and put $q=t^{-1}$. 
\medskip
Choose the vector space $\mathbb F_t^{d_i}$ at each vertex $i$.
A representation with these vertex spaces is specified by choosing
a linear map for every arrow. Since the quiver has no imposed
relations,
\[
 \operatorname{Rep}_{\mathbf d}(Q,\mathbb F_t)
 =
 \prod_{i\to j}
 \operatorname{Hom}_{\mathbb F_t}
       (\mathbb F_t^{d_i},\mathbb F_t^{d_j}).
\]
Consequently
\[
 \bigl|\operatorname{Rep}_{\mathbf d}(Q,\mathbb F_t)\bigr|
 =t^{\sum_{i\to j}d_id_j}.
\]

The group
\[
 G_{\mathbf d}=\prod_i\mathrm{GL}_{d_i}(\mathbb F_t)
\]
acts by changes of bases at the vertices. Explicitly, if
$A_{i\to j}$ is an arrow map, then
\[
 (g_i)_i\cdot(A_{i\to j})_{i\to j}
 =
 (g_jA_{i\to j}g_i^{-1})_{i\to j}.
\]
Two points lie in the same orbit precisely when the corresponding
representations are isomorphic. The stabilizer of a representation
$U$ consists of the invertible families commuting with all its
arrow maps, and is therefore $\Aut_Q(U)$.

The orbit--stabilizer theorem now gives
\[
 \bigl|\operatorname{Rep}_{\mathbf d}(Q,\mathbb F_t)\bigr|
 =
 \sum_{\substack{[U]\\\dim U=\mathbf d}}
 \frac{|G_{\mathbf d}|}{|\Aut_Q(U)|}.
\]
After division by $|G_{\mathbf d}|$, this becomes
\[
 \frac{\bigl|\operatorname{Rep}_{\mathbf d}(Q,\mathbb F_t)\bigr|}
      {|G_{\mathbf d}|}
 =
 \sum_{\substack{[U]\\\dim U=\mathbf d}}
 \frac1{|\Aut_Q(U)|}.
\]

Counting the columns of an invertible matrix successively gives
\[
 |GL_m(\mathbb F_t)|
 =\prod_{j=0}^{m-1}(t^m-t^j)
 =t^{m^2}\prod_{j=1}^m(1-t^{-j})
 =t^{m^2}(q)_m.
\]
It follows that
\[
 \sum_{\substack{[U]\\\dim U=\mathbf d}}
 \frac1{|\Aut_Q(U)|}
 =
 \frac{q^{\sum_i d_i^2-\sum_{i\to j}d_id_j}}
      {\prod_i(q)_{d_i}}.
\]

\medskip
By the Krull--Schmidt theorem,
every representation has a decomposition
\[
 U(\mathbf m)=
 \bigoplus_{\beta\in\Delta_+}U_\beta^{\oplus m_\beta},
\]
where the multiplicities $m_\beta$ are uniquely determined.
Its dimension vector is
\[
 \dim U(\mathbf m)=\sum_{\beta\in\Delta_+}m_\beta\beta.
\]
Thus the isomorphism classes occurring in the preceding sum
are indexed precisely by the multiplicity vectors satisfying
$\sum_\beta m_\beta\beta=\mathbf d$.
Let
\[
 A=\End_Q(U(\mathbf m)).
\]
Writing endomorphisms in blocks relative to the displayed
decomposition gives
\[
 \dim_{\mathbb F_t}A
 =
 \sum_{\beta,\gamma\in\Delta_+}
 m_\beta m_\gamma
 \dim_{\mathbb F_t}\Hom_Q(U_\beta,U_\gamma)
 =E_n(\mathbf m).
\]
We have already shown that
$\End_Q(U_\beta)=\mathbb F_t$ for every $\beta$.
Hence the diagonal block corresponding to
$U_\beta^{\oplus m_\beta}$ is
$\operatorname{Mat}_{m_\beta}(\mathbb F_t)$.

We explain the quotient of $A$ obtained by retaining these
diagonal blocks. If $\beta\ne\gamma$, any composition
\[
 U_\beta\xrightarrow{f}U_\gamma\xrightarrow{g}U_\beta
\]
is zero. Indeed, a nonzero composition would be a nonzero scalar
multiple of the identity on $U_\beta$. Then $f$ would be a split
injection, making $U_\beta$ a direct summand of the indecomposable
representation $U_\gamma$. This would imply
$U_\beta\cong U_\gamma$, a contradiction.

It follows that taking diagonal blocks defines a surjective
algebra homomorphism
\[
 \pi:A\longrightarrow
 \prod_{\beta:m_\beta>0}
       \operatorname{Mat}_{m_\beta}(\mathbb F_t).
\]
Let $J=\ker\pi$. This ideal is nilpotent. To see this, let $r$
be the number of distinct indecomposable types occurring in $U$.
A block term in a product of $r$ elements of $J$ passes through
$r+1$ indecomposable types, with consecutive types distinct.
Some type must repeat. The corresponding part of the composition
is a map from an indecomposable back to itself through a different
indecomposable, and is zero by the preceding argument.
Thus $J^r=0$.

In particular, $J$ is the Jacobson radical of $A$, and
\[
 A/J\cong
 \prod_{\beta:m_\beta>0}
       \operatorname{Mat}_{m_\beta}(\mathbb F_t),
 \qquad
 \dim_{\mathbb F_t}J
 =E_n(\mathbf m)-\sum_\beta m_\beta^2.
\]

An element of $A$ is invertible if and only if its image in
$A/J$ is invertible. Here this can be seen directly.
An invertible tuple of diagonal blocks has a block diagonal
invertible lift $D\in A$. Every element of its fiber has the
form
\[
 D+j=D(1+D^{-1}j),\qquad j\in J.
\]
Since $J$ is nilpotent, $1+D^{-1}j$ is invertible by a finite
geometric series. Conversely, an algebra homomorphism sends
invertible elements to invertible elements.

Each such fiber has $|J|=t^{\dim J}$ elements. Since
$\Aut_Q(U)=A^\times$, we obtain
\[
 \begin{aligned}
 |\Aut_Q(U(\mathbf m))|
 &=
 t^{E_n(\mathbf m)-\sum_\beta m_\beta^2}
 \prod_\beta|\mathrm{GL}_{m_\beta}(\mathbb F_t)|\\
 &=t^{E_n(\mathbf m)}
   \prod_\beta(q)_{m_\beta}.
 \end{aligned}
\]
Therefore
\[
 \frac1{|\Aut_Q(U(\mathbf m))|}
 =
 \frac{q^{E_n(\mathbf m)}}{\prod_\beta(q)_{m_\beta}}.
\]

\medskip
Substituting this expression into the orbit count gives
\[
 \sum_{\sum_\beta m_\beta\beta=\mathbf d}
 \frac{q^{E_n(\mathbf m)}}{\prod_\beta(q)_{m_\beta}}
 =
 \frac{q^{\sum_i d_i^2-\sum_{i\to j}d_id_j}}
      {\prod_i(q)_{d_i}}
 \qquad(q=t^{-1}).
\]
The Cartan matrix of $D_n$ has diagonal entries $2$ and an
entry $-1$ for each pair of adjacent vertices. Each edge of
our quiver occurs once in the arrow sum, so
\[
 \sum_i d_i^2-\sum_{i\to j}d_id_j
 =\frac12\mathbf d^{\mathsf T}C_{D_n}\mathbf d.
\]
This proves \eqref{eq:fixed} at every value $q=t^{-1}$ with
$t$ a prime power.

For fixed $\mathbf d$, only finitely many multiplicity vectors
satisfy $\sum_\beta m_\beta\beta=\mathbf d$, because every
positive root has nonnegative coordinates and is nonzero.
Both sides of \eqref{eq:fixed} are therefore rational functions
of $q$. Their difference vanishes at infinitely many distinct
values $q=t^{-1}$, so it is identically zero. All denominators
have constant term one; hence the same equality holds for
their formal power series expansions at $q=0$.

Multiplying by $\mathbf x^{\mathbf d}$ and summing over
$\mathbf d$ gives \eqref{eq:full}. This is valid as a
multivariate formal identity, since each coefficient of
$\mathbf x^{\mathbf d}$ involves only the finite sum just
considered. The specialization $\mathbf x=\mathbf1$ is valid
coefficientwise in $q$ by positive definiteness of $C_{D_n}$
on the left and the bound $E_n(\mathbf m)\ge\sum_\beta m_\beta^2$
on the right.
\end{proof}

To express the same identity in terms of extensions, recall that
the path algebra of an acyclic quiver is hereditary:
$\Ext_Q^a(U,V)=0$ for $a\ge2$. Its Euler form is
\[
 \langle\mathbf d,\mathbf e\rangle_Q
 =\sum_{i\in Q_0}d_i e_i-\sum_{a:i\to j}d_i e_j.
\]
The standard two term complex computing Hom and Ext gives the
exact sequence
\[
\begin{aligned}
 0\longrightarrow\Hom_Q(U,V)
 &\longrightarrow\bigoplus_{i\in Q_0}\Hom_\kk(U_i,V_i)
 \xrightarrow{\ d\ }
 \bigoplus_{a:i\to j}\Hom_\kk(U_i,V_j)\\
 &\longrightarrow\Ext_Q^1(U,V)\longrightarrow0,
 \qquad d((f_i))_a=V_a f_i-f_jU_a;
\end{aligned}
\]
see \cite[Chapter~VII]{ASS}. Taking dimensions yields the
hereditary Euler identity
\[
 \dim\Hom_Q(U,V)-\dim\Ext_Q^1(U,V)
 =\langle\dim U,\dim V\rangle_Q.
\]
For $U=V=U(\mathbf m)$ of dimension vector $\mathbf d$, it reads
\[
 E_n(\mathbf m)
 =\tfrac12\mathbf d^{\mathsf T}C_{D_n}\mathbf d
   +\dim\Ext_Q^1(U(\mathbf m),U(\mathbf m)).
\]
Dividing \eqref{eq:fixed} by
$q^{\frac12\mathbf d^{\mathsf T}C_{D_n}\mathbf d}$ therefore gives
\begin{equation}\label{eq:ext-count}
 \sum_{\sum m_\beta\beta=\mathbf d}
 \frac{q^{\dim\Ext_Q^1(U(\mathbf m),U(\mathbf m))}}
      {\prod_\beta(q)_{m_\beta}}
 =\frac1{\prod_i(q)_{d_i}}.
\end{equation}
No comparison between finite field point counts and complex Betti
numbers is required: the split representatives and their Hom
dimensions are field independent, and the proof is a rational function
argument at each dimension vector.

\subsection{Quantum dilogarithms and the splitting identity}
\label{quiv:pentagon}
In the completed quantum plane $XY=qYX$, define
\[
 \Psi(Z)=(-Z;q)_\infty
        =\sum_{a\ge0}\frac{q^{\binom a2}Z^a}{(q)_a}.
\]
The quantum pentagon is
\begin{equation}\label{quiv:quantum-pentagon}
 \Psi(Y)\Psi(X)=\Psi(X)\Psi(YX)\Psi(Y).
\end{equation}
Its coefficient of $X^aY^b$, divided by
$q^{\binom a2+\binom b2-ab}$, is the finite identity
\begin{equation}\label{arc:eq:durfee}
 \frac1{(q)_a(q)_b}
 =\sum_{t=0}^{\min(a,b)}
   \frac{q^{(a-t)(b-t)}}{(q)_{a-t}(q)_{b-t}(q)_t}.
\end{equation}
Indeed $(YX)^t=q^{-t(t+1)/2}X^tY^t$; substitution in the three
factors on the right gives the displayed exponent. This is the
coefficient identity used in the quantum dilogarithm calculations
of \cite[Section~4]{LiMilas}.

We specify precisely the operation on Nahm sums induced by
\eqref{arc:eq:durfee}. For a finite list of positive charges
$(\rho_u)_{u\in I}$ and a symmetric matrix $K$, put
\[
 Z(K,\rho)=\sum_{\mathbf m\ge0}
 \frac{\mathbf x^{\sum_u m_u\rho_u}
               q^{\frac12\mathbf m^{\mathsf T}K\mathbf m}}
      {\prod_u(q)_{m_u}}.
\]
Suppose $K_{uu}=K_{vv}=2$ and $K_{uv}=-1$. A \emph{splitting at
$(u,v)$} retains the old indices, adjoins $w$ of charge
$\rho_w=\rho_u+\rho_v$, and replaces $K$ by
\begin{equation}\label{arc:eq:move}
 K'_{uv}=0,\quad K'_{ww}=2,\quad K'_{uw}=K'_{vw}=1,
 \quad K'_{zw}=K_{zu}+K_{zv}\quad(z\ne u,v),
\end{equation}
with all other old entries unchanged. Then $Z(K,\rho)=Z(K',\rho')$.
To prove this, use \eqref{arc:eq:durfee} on the two denominator
factors and write the old occupations as $a+t,b+t$. The local
exponent becomes
\[
 (a+t)^2+(b+t)^2-(a+t)(b+t)+ab
       =a^2+b^2+t^2+at+bt.
\]
The remaining couplings add as in \eqref{arc:eq:move}, and total
charge is preserved. All sums at fixed charge are finite. This
defines every ``splitting'' used in Section~\ref{sec:classical-freeness}.
Intermediate matrices may have negative entries; only their final
nonnegative matrices are used as quiver adjacency matrices.
For general linking operations see \cite{DFKR,JKLNS}.

\subsection{Symmetric quivers, arc algebras, and CoHA}
\label{quiv:symmetric}\label{quiv:DFR}\label{quiv:CoHA}
Let $G_n$ be the matrix constructed in
Section~\ref{arc:sec:recursion}, with diagonal two and off diagonal
entries zero or one. Define a symmetric quiver $\mathcal Q_n$ with
vertices $\Delta_+$ and $(G_n)_{\beta\gamma}$ arrows from $\beta$
to $\gamma$. If $S_\beta$ is the vertex simple with every arrow
acting by zero and $S(\mathbf m)=\bigoplus_\beta S_\beta^{m_\beta}$,
the vertex--arrow complex has zero differential and gives
\begin{equation}\label{quiv:Extentries}
 (G_n)_{\beta\gamma}=\dim\Ext^1_{\mathcal Q_n}(S_\beta,S_\gamma),
 \qquad
 \widehat B_n(\mathbf m):=\tfrac12\mathbf m^{\mathsf T}G_n\mathbf m
 =\tfrac12\dim\Ext^1_{\mathcal Q_n}(S(\mathbf m),S(\mathbf m)).
\end{equation}
This is an Ext statistic for the symmetric quiver, whereas
$E_n$ in \eqref{quiv:End} is an endomorphism statistic for $Q$.

Dotsenko--Feigin--Reineke associate to $\mathcal Q_n$ the
commutative differential algebra generated by coefficients of
$e_\beta(z)=\sum_{k\ge0}e_{\beta,k}z^k$, with relations
\begin{equation}\label{quiv:DFRrelations}
 e_\beta(z)\frac{d^p}{dz^p}e_\gamma(z)=0,
 \qquad 0\le p<(G_n)_{\beta\gamma}.
\end{equation}
Give $e_{\beta,k}$ energy $k+1$ and charge $\mathbf e_\beta$.
Their character theorem \cite[Proposition~3.4 and Corollary~3.5]{DFR} is
\begin{equation}\label{quiv:DFRcharacter}
 \Hilb_{\mathbf y,q}A_{\mathcal Q_n}
 =\sum_{\mathbf m\ge0}
   \frac{\mathbf y^{\mathbf m}q^{\widehat B_n(\mathbf m)}}
        {\prod_\beta(q)_{m_\beta}}.
\end{equation}
Set $S_n=\mathbb C[X_\beta:\beta\in\Delta_+]$ and
$J_n=(X_\beta^2,\ X_\beta X_\gamma:
\beta\ne\gamma,\ (G_n)_{\beta\gamma}=1)$. Then
\begin{equation}\label{quiv:DFRarc}
 A_{\mathcal Q_n}\cong J_\infty(S_n/J_n).
\end{equation}
Indeed the diagonal derivative relation follows from
$(e_\beta^2)'=2e_\beta e'_\beta$, and all other coefficient
relations are exactly the defining arc relations.
The specialization $y_\beta=\mathbf x^\beta$ of
\eqref{quiv:DFRcharacter} will equal $H_{D_n}(\mathbf x;q)$ by
Corollary~\ref{arc:cor:sum}. The general character formula is
therefore prior work; the construction of $G_n$ and its
compatibility with the principal subspace relations are proved below.

The component of the cohomological Hall algebra (CoHA) of
$\mathcal Q_n$ in dimension vector $\mathbf m$ is
\[
 H^*_{\prod_\beta\mathrm{GL}_{m_\beta}}
       \bigl(\operatorname{Rep}_{\mathbf m}(\mathcal Q_n)\bigr)
\]
with the Euler form shift. Multiplication is defined by the
Hall correspondence \cite{KS,Efimov}.
In the motivic convention of \cite{DFR}, put
$\chi(\mathbf m,\mathbf m)=\sum m_\beta^2-\mathbf m^{\mathsf T}G_n\mathbf m$.
Its series is
\begin{align}
 \mathscr A_{\mathcal Q_n}(\mathbf y,q)
 &=\sum_{\mathbf m\ge0}
   \frac{(-q^{1/2})^{-\chi(\mathbf m,\mathbf m)}\mathbf y^{\mathbf m}}
        {\prod_\beta(q^{-1};q^{-1})_{m_\beta}}\label{quiv:motivic}\\
 &=\sum_{\mathbf m\ge0}
   \frac{\mathbf y^{\mathbf m}
       q^{\widehat B_n(\mathbf m)+\frac12\sum m_\beta}}
        {\prod_\beta(q)_{m_\beta}},\qquad
 \Hilb_{\mathbf y,q}A_{\mathcal Q_n}
       =\mathscr A_{\mathcal Q_n}(q^{-1/2}\mathbf y,q).
       \label{quiv:CoHAcharacter}
\end{align}
The second line follows coefficientwise from
$(q^{-1};q^{-1})_m=(-1)^mq^{-m(m+1)/2}(q)_m$; the signs cancel
because the diagonal of $G_n$ is even. Thus the principal subspace
series is obtained by $y_\beta=q^{-1/2}\mathbf x^\beta$. This identifies the graded series. The comparison
makes no assertion about the two products.

\section{Classical freeness of \texorpdfstring{type $D_n$}{type-Dn} principal subspaces}
\label{sec:classical-freeness}
We prove classical freeness by constructing a quadratic monomial
degeneration whose arc Hilbert series is $H_{D_n}(\mathbf x;q)$.
We first recall the conventions on arc algebras and the canonical
filtration of a vertex algebra; see \cite{LiAbelian,ArakawaC2,LiMilas}.

\subsection{Arc algebras and classical freeness}
For a finitely generated algebra $A=\mathbb C[y_1,\ldots,y_N]/I$,
the arc algebra is
\begin{equation}\label{arc:eq:arc-definition}
 J_\infty(A)=
 \frac{\mathbb C[y_i^{(m)}:1\le i\le N,\ m\ge0]}
 {\bigl([z^r]f(y_1(z),\ldots,y_N(z)):f\in I,\ r\ge0\bigr)},
 \qquad y_i(z)=\sum_{m\ge0}y_i^{(m)}z^m.
\end{equation}
It represents $B\mapsto\Hom_{\mathbb C\text{-alg}}(A,B[[z]])$ and
is the universal commutative differential algebra generated by $A$,
with $\partial y_i^{(m)}=(m+1)y_i^{(m+1)}$.
Surjections induce surjections of arc algebras. The inclusion
$A\to J_\infty(A)$ is split by setting all positive jets to zero.
If $y_i$ has energy $d_i>0$ and charge $\beta_i$, give $y_i^{(m)}$
energy $d_i+m$, charge $\beta_i$, and jet order $m$. We write
$\Hilb_{\mathbf x,q}$ for charge and energy, summing out jet order.
In the applications below the generators of the base algebra have energy one.

For example, put $A=\mathbb C[x]/(x^2)$. Then
\[
 J_\infty(A)=
 \frac{\mathbb C[x^{(0)},x^{(1)},\ldots]}
 {\bigl(\sum_{a+b=m}x^{(a)}x^{(b)}:m\ge0\bigr)}.
\]
Let $e$ be the positive root vector of $\mathfrak{sl}_2$.
The level-one presentation in \cite{CalLM1} identifies this algebra
with $W_{A_1}\subset L_1(\mathfrak{sl}_2)$ by
$x^{(m)}\mapsto e(-m-1)\one$. Indeed, the defining principal
subspace relations are precisely the coefficients of $x(z)^2$,
and translation satisfies
$\partial e(-m-1)\one=(m+1)e(-m-2)\one$.
Thus this is an isomorphism of commutative differential algebras.
Moreover, $R_{W_{A_1}}\cong\mathbb C[x]/(x^2)$, and the same
presentation is homogeneous for the Li filtration, so its
canonical arc map is an isomorphism.
Giving $x^{(m)}$ energy $m+1$ and charge one yields
\[
 \Hilb_{s,q}J_\infty(\mathbb C[x]/(x^2))
 =\sum_{j\ge0}\frac{s^j q^{j^2}}{(q)_j}.
\]
This is the principal subspace character obtained from the
intertwining operator exact sequences and Rogers--Ramanujan
recursion in \cite{CapLM1}. At $s=1$ this is the first
Rogers--Ramanujan series \cite{Slater}.

For a positively graded, strongly finitely generated vertex algebra
$V$ with $V_0=\mathbb C\one$, set
$R_V=V/C_2(V)$, where
$C_2(V)=\operatorname{span}\{a_{(-2)}b:a,b\in V\}$.
Li's decreasing filtration \cite{LiAbelian} is
\begin{equation}\label{arc:eq:Li-filtration}
 F^pV=\operatorname{span}\{
 a^1_{(-m_1-1)}\cdots a^k_{(-m_k-1)}\one:
 m_i\ge0,\ \sum_i m_i\ge p\}.
\end{equation}
Its associated graded is a commutative differential algebra with
degree zero part $R_V$, generated differentially by this part.
The canonical surjection is
\begin{equation}\label{arc:eq:canonical-map}
 \Phi_V:J_\infty(R_V)\twoheadrightarrow\gr^{\rm Li}V,
 \qquad \partial^m\bar a\longmapsto\sigma_m(T^ma).
\end{equation}
Here $T$ is translation and $\sigma_m:F^mV\to F^mV/F^{m+1}V$
is the projection. See \cite[Lemma~4.2]{LiAbelian} and
\cite[Section~2.5]{ArakawaC2}. Classical freeness means that
$\Phi_V$ is an isomorphism \cite{vEH}. Since the filtration is
finite on each energy component,
\begin{equation}\label{arc:eq:Li-Hilbert}
 \Hilb_{\mathbf x,q}\gr^{\rm Li}V=\ch_{\mathbf x,q}V
 \le\Hilb_{\mathbf x,q}J_\infty(R_V).
\end{equation}
Equality implies classical freeness. The following comparison
provides the reverse inequality in our case. It was used as one of the main 
tools for proving classical freeness in type $A$ in \cite{LiMilas}.

\begin{lemma}\label{arc:lem:weight-comparison}
Let $S=\mathbb C[y_1,\ldots,y_N]$ have positive energy degrees and let
$I\subset S$ be homogeneous in energy and charge. Assign positive
integer auxiliary weights $w_i$ to its generators, and use initial forms
of maximal auxiliary weight. Suppose that a monomial ideal $J$ is
generated by monomials $m$ for which there exists $f_m\in I$ with
$\operatorname{in}_w(f_m)=m$. Give every jet $y_i^{(r)}$ the auxiliary
weight $w_i$. Then there is a surjection
\begin{equation}\label{arc:eq:weight-surjection}
 J_\infty(S/J)\twoheadrightarrow\gr_wJ_\infty(S/I),
\end{equation}
and hence
$\Hilb_{\mathbf x,q}J_\infty(S/I)
\le\Hilb_{\mathbf x,q}J_\infty(S/J)$.
\end{lemma}
\begin{proof}
The polynomial jet ring is filtered increasingly by auxiliary weight.
Every term of $\partial^r m$ has the same auxiliary weight as $m$,
whereas derivatives of the other terms of $f_m$ have strictly smaller
auxiliary weight. Thus
$\operatorname{in}_w(\partial^r f_m)=\partial^r m$ for all $r\ge0$.
The differential ideal generated by $J$ is therefore contained in the
initial ideal of the differential ideal generated by $I$. Taking
quotients gives \eqref{arc:eq:weight-surjection}. The auxiliary filtration
is finite on each energy component, which proves the Hilbert series
inequality. This argument uses only the displayed containment; it does
not assume that taking initial ideals commutes with forming arc algebras.
\end{proof}

\subsection{The principal subspace and the quadratic degeneration}
Penn and the author \cite{MilasPenn} construct combinatorial bases for
principal subalgebras of lattice vertex (super)algebras associated
to an arbitrary integral lattice basis. Hao Li \cite{HaoLiEJM}
studies the corresponding $C_2$ and arc algebras, including graph
examples and criteria for classical freeness for positive lattice
bases. These results relate the lattice principal subspace
construction to the arc algebra viewpoint used here.

Let $Q(D_n)$ be the root lattice with its standard positive definite form,
normalized so that roots have squared length two. The lattice vertex
algebra $V_{Q(D_n)}$ realizes $L_1(\mathfrak{so}_{2n})$; we use its
standard energy grading. Use the root notation \eqref{quiv:rootlabels} and write $\Delta_+$ for this positive root system. The simple roots are
$M_{12},M_{23},\ldots,M_{n-1,n},P_{n-1,n}$. Let $\mathfrak n_+$ be the positive nilpotent subalgebra of
$\mathfrak{so}_{2n}$. Its level-one principal subspace is
\[
 W_n=U\bigl(\mathfrak n_+\otimes t^{-1}\mathbb C[t^{-1}]\bigr)\mathbf1
 \subset V_{Q(D_n)}.
\]
It is a graded vertex subalgebra strongly generated by the weight-one
states $e^\beta$, $\beta\in\Delta_+$. In particular, it inherits the
energy grading even though the ambient conformal vector does not belong
to $W_n$. The character formula of \cite[Corollary~5.1]{CLM} identifies its
root charge and energy Hilbert series with \eqref{eq:HDn-multivariate}:
\begin{equation}\label{arc:eq:cartan}
 \ch_{\mathbf x,q}W_n=H_{D_n}(\mathbf x;q).
\end{equation}
All charges in exponents of $\mathbf x$ are expressed in the simple root basis. There is no $q^{-c/24}$ normalization.

We construct a symmetric matrix $G_n$, indexed by $\Delta_+$, with diagonal entries two and off-diagonal entries zero or one. The construction is specified by the initial case in Subsection~\ref{arc:sec:seed} and the recursion in Subsection~\ref{arc:sec:recursion}. Put
\begin{equation}\label{arc:eq:form}
 \widehat B_n(r)=\frac12r^tG_nr
 =\sum_{\beta\in\Delta_+}r_\beta^2+
 \sum_{\substack{\{\beta,\gamma\}\subset\Delta_+\\(G_n)_{\beta\gamma}=1}}
 r_\beta r_\gamma.
\end{equation}

The proof of Theorem~\ref{arc:thm:main} combines a finite summation identity with an auxiliary weight
comparison of quadratic relations. The resulting upper bound on the arc
Hilbert series coincides with the character in \eqref{arc:eq:cartan}.
The auxiliary weights used for this comparison are distinct from the Li
filtration and from the energy grading.

\subsection{The initial graph in type \texorpdfstring{$D_3=A_3$}{D3=A3}}
\label{arc:sec:seed}
Apply the splitting operation \eqref{arc:eq:move} to the Cartan
matrix on $(M_{12},M_{23},P_{23})$, in the order
\begin{equation}\label{arc:eq:seedmoves}
 M_{12}+P_{23}\longrightarrow P_{13},\qquad
 M_{12}+M_{23}\longrightarrow M_{13},\qquad
 M_{23}+P_{13}\longrightarrow P_{12}.
\end{equation}
Each selected entry is $-1$. In the insertion order
\begin{equation}\label{arc:eq:seedorder}
 (M_{12},M_{23},P_{23},P_{13},M_{13},P_{12}),
\end{equation}
the resulting $G_3$ has diagonal two and off-diagonal entries one,
except for the following unordered pairs, whose entries are zero:
\begin{equation}\label{arc:eq:seedmatrix}
\begin{gathered}
 (M_{12},M_{23}),\ (M_{12},P_{23}),\ (M_{23},P_{23}),\\
 (M_{23},P_{13}),\ (P_{23},M_{13}),\ (P_{13},M_{13}).
\end{gathered}
\end{equation}
For the induction, define
$T_k=\{M_{1j},P_{1j}:2\le j\le k\}$,
$b_k=M_{1k}$ and $c_k=P_{1k}$. The properties to be preserved are
\begin{align}
 (G_k)_{\delta\eta}&=1
 &&(\delta\ne\eta\in T_k,\ \{\delta,\eta\}\ne\{b_k,c_k\}),\notag\\
 (G_k)_{b_kc_k}&=0,\label{arc:eq:tip}\\
 (G_k)_{b_k\theta}+(G_k)_{c_k\theta}&=1
 &&(\theta\notin T_k).\label{arc:eq:partition}
\end{align}
They hold for $G_3$ by \eqref{arc:eq:seedmatrix}.

\subsection{The rank induction and its matrix}\label{arc:sec:recursion}
For $n\ge4$, assume that a matrix on $D_{n-1}$ has properties \eqref{arc:eq:tip}--\eqref{arc:eq:partition}. Relabel its coordinates as $2,\ldots,n$, and write $G$ for this old matrix. Set
\[
 T=\{M_{2j},P_{2j}:3\le j\le n\},\qquad
 b=M_{2n},\quad c=P_{2n},\qquad a=M_{12}.
\]
Use the following fixed order on $T$:
\begin{equation}\label{arc:eq:Torder}
 b\prec M_{23}\prec M_{24}\prec\cdots\prec M_{2,n-1}
 \prec P_{23}\prec P_{24}\prec\cdots\prec P_{2,n-1}\prec c.
\end{equation}
For $\delta\in T$, define its lift by
\[
 (M_{2j})^+=M_{1j},\qquad(P_{2j})^+=P_{1j}.
\]
First perform the old $D_{n-1}$ sequence of splittings with $a$ as a spectator. Its final couplings are $-1$ to every $\delta\in T$ and zero to every other old root: the coefficient at the first simple root of $D_{n-1}$ is one precisely on $T$.

Now split, in the order \eqref{arc:eq:Torder},
\begin{equation}\label{arc:eq:rowmoves}
 a+\delta\longrightarrow\delta^+\qquad(\delta\in T),
\end{equation}
and finish with
\begin{equation}\label{arc:eq:lastmove}
 b^++c=M_{1n}+P_{2n}\longrightarrow h=P_{12}.
\end{equation}
The $2(n-2)$ moves in \eqref{arc:eq:rowmoves} and the final move create all missing positive roots.

\begin{lemma}\label{arc:lem:extension}
All these moves are valid. Their final matrix $G_n$ has only zero or one off the diagonal and satisfies \eqref{arc:eq:tip}--\eqref{arc:eq:partition} with
\[
 T_n=\{a,h\}\cup T^+,\qquad b_n=b^+=M_{1n},\quad c_n=c^+=P_{1n}.
\]
\end{lemma}
\begin{proof}
The entry between $a$ and an unselected $\delta\in T$ stays $-1$ until its move. When $\delta^+$ is created, its coupling to an old $\eta\ne\delta$ in $T$ is $G_{\delta\eta}-1$ if $\delta\prec\eta$, and $G_{\delta\eta}$ if $\eta\prec\delta$. Since $b$ comes first and $c$ last, the sole negative entry created in these comparisons is $K_{b^+,c}=-1$. It is removed by \eqref{arc:eq:lastmove}.

For two distinct lifts the coupling is $G_{\delta\eta}$. A lift has coupling $G_{\delta\theta}$ to an old root $\theta\notin T$. In the last move, $h$ has coupling one to $a$, to every old root in $T$, and to every lift. Its coupling to an old $\theta\notin T$ is
\[
 G_{b\theta}+G_{c\theta}=1.
\]
Thus $h$ has coupling one to every other particle, and no coefficient two occurs.

For completeness, the resulting matrix is specified without executing any moves by the following rules, together with symmetry and diagonal entries two:
\begin{align}
 G_n|_{\mathrm{old}\times\mathrm{old}}&=G,&
 (G_n)_{a,\rho}&=0\quad(\rho\ \mathrm{old}),\notag\\
 (G_n)_{a,\delta^+}&=1,&
 (G_n)_{h,\rho}&=1\quad(\rho\ne h),\notag\\
 (G_n)_{\delta^+,\eta^+}&=G_{\delta\eta}\quad(\delta\ne\eta),&
 (G_n)_{\delta^+,\theta}&=G_{\delta\theta}\quad(\theta\notin T\ \mathrm{old}),\notag\\
 (G_n)_{\delta^+,\eta}&=
 \begin{cases}
 1,&\eta=\delta,\\
 0,&\{\delta,\eta\}=\{b,c\},\\
 \one_{\{\eta\prec\delta\}},&\text{otherwise},
 \end{cases}
 &&(\delta,\eta\in T).\label{arc:eq:matrixrec}
\end{align}
The new tip block has its unique zero at $b^+,c^+$. For an old $\eta\in T$, the sum of its couplings to $b^+,c^+$ is one: the two values are $(1,0)$ for $\eta=b$ and $(0,1)$ otherwise. For an old $\theta\notin T$ the sum is one by the old partition property. These are all roots outside $T_n$, proving the induction.
\end{proof}

\begin{corollary}\label{arc:cor:sum}
For all $n\ge4$,
\[
 \sum_{r\ge0}\frac{\mathbf x^{\sum r_\beta\beta}q^{\widehat B_n(r)}}
 {\prod_\beta(q)_{r_\beta}}=H_{D_n}(\mathbf x;q).
\]
\end{corollary}
\begin{proof}
Use the three substitutions in \eqref{arc:eq:seedmoves}, then Lemma~\ref{arc:lem:extension} inductively. There are
$3+\sum_{k=4}^n(2k-3)=n(n-2)$ moves. Every move preserves the sum and every positive root appears once.
\end{proof}
All intermediate identities preserve the simple root charges, so this is
an identity of multivariate formal series. As in Section~\ref{sec:quiver},
the specialization $\mathbf x=\mathbf1$ is valid coefficientwise because
the final exponent is at least $\sum_\beta r_\beta^2$.

\subsection{Quadratic \texorpdfstring{$C_2$}{C2} relations from the lattice realization}\label{arc:sec:quadrics}
Let $S_n=\mathbb C[X_\beta:\beta\in\Delta_+]$, with every generator of conformal weight one, and let $I_{n,2}$ be the ideal generated by the quadratic kernel of $S_n\to R_{W_n}$. Set $A_n^{(2)}=S_n/I_{n,2}$. We initially assume no presentation of $R_{W_n}$ beyond the evident surjection $A_n^{(2)}\twoheadrightarrow R_{W_n}$.

The complete quadratic kernel has a simple description. Fix a charge $\lambda=\alpha+\beta$ and normalize a product by its nonzero lattice cocycle factor. Its image, at conformal weight two, is
\begin{equation}\label{arc:eq:quadraticmap}
 X_\alpha X_\beta\longmapsto
 \begin{cases}
 0,&(\alpha,\beta)>0,\\
 1\in\mathbb C e^\lambda,&(\alpha,\beta)=0,\\
 \alpha\bmod\mathbb C\lambda\in
     \mathbb C^n/\mathbb C\lambda,&(\alpha,\beta)=-1.
 \end{cases}
\end{equation}
In the last line, the target means the span of the displayed vectors, not necessarily the entire quotient.
Indeed, the lattice vertex operator formula (see \cite[Section~2]{CLM}) gives
\[
 Y(e^\alpha,z)e^\beta
 =\epsilon(\alpha,\beta)z^{(\alpha,\beta)}
 \bigl(1+z\alpha(-1)+\cdots\bigr)e^{\alpha+\beta}.
\]
For a root charge $\lambda$, the only $C_2$ vectors of weight two and charge $\lambda$ are multiples of
$\partial e^\lambda=\lambda(-1)e^\lambda$. This proves \eqref{arc:eq:quadraticmap}. For charges of squared norm four there is no such derivative vector. Ordering a pair differently changes the normalized representative consistently by a nonzero scalar and, in the root case, by a multiple of $\lambda$; none of the basis or weight arguments depends on that choice.

\begin{definition}
Call a weight vector $w$ compatible with a graph $G$ if, charge by charge, the products with $G_{\alpha\beta}=0$ form a basis of the quadratic quotient, and every other nonsquare product is either zero or a linear combination of those basis products having strictly smaller total $w$-weight. Squares are zero. We take initial forms of maximal auxiliary weight. Compatibility implies
that the degree-two part of the initial ideal is spanned by the squares
and the forbidden cross products. At this stage no assertion is
made about initial forms in higher polynomial degrees.
\end{definition}

\paragraph{Initial weights.}\label{arc:sec:seedweights}
In the order \eqref{arc:eq:seedorder}, take
\begin{equation}\label{arc:eq:seedweights}
 w_3=(1,1,1,1,1,2).
\end{equation}
Products with positive root inner product vanish. Among the other
products, the only relation is, up to nonzero cocycle coefficients,
\[
 X_{M_{12}}X_{P_{12}}\sim X_{M_{13}}X_{P_{13}}.
\]
Both have charge $2\varepsilon_1$, and their weights are $3$ and
$2$, respectively. The six products listed in
\eqref{arc:eq:seedmatrix} are nonzero. Four have distinct charges;
the other two, $X_{M_{23}}X_{P_{13}}$ and
$X_{P_{23}}X_{M_{13}}$, have independent images in
$\mathbb C^3/\mathbb C P_{12}$ under
\eqref{arc:eq:quadraticmap}. They therefore form bases charge by
charge, proving compatibility of $w_3$ and $G_3$.

\subsection{Explicit auxiliary weights in every rank}\label{arc:sec:weights}
The induction requires weights for which each forbidden
quadratic product has larger weight than the basis products in
its charge sector. We construct these weights by separating the
old comparisons, the order of the lifted roots, and the products
involving $h$.

\begin{proposition}\label{arc:prop:weights}
Suppose positive integer weights $w$ are compatible with the old graph $G$. Then there are explicit positive integer weights compatible with $G_n$ in \eqref{arc:eq:matrixrec}.
\end{proposition}
\begin{proof}
Let $s=|T|=2(n-2)$, let $t_\delta\in\{0,\ldots,s-1\}$ be the position of $\delta$ in \eqref{arc:eq:Torder}, and put
\[
 W=\max_\rho w_\rho,\qquad C=W+1,\qquad L=2s+1,
 \qquad \bar w_\rho=L(w_\rho+C),\qquad
 B=\max_\rho\bar w_\rho+s.
\]
Define temporary weights by
\begin{equation}\label{arc:eq:weightrec}
 w'_\rho=\bar w_\rho\quad(\rho\ \mathrm{old}),\qquad
 w'_a=0,\qquad
 w'_{\delta^+}=\bar w_\delta+t_\delta,\qquad
 w'_h=2B+1.
\end{equation}
Finally add one to every weight. This last operation changes no comparison between quadratic monomials. We check compatibility using the temporary weights.

Every old strict comparison has gap at least $L$ after rescaling. Any comparison involving at most two lifts changes this gap by at most $2(s-1)<L$. Also, for every decomposition $\delta=\eta+\theta$ into old positive roots,
\begin{equation}\label{arc:eq:pairabove}
 \bar w_\eta+\bar w_\theta>\bar w_\delta.
\end{equation}
Indeed the unscaled difference is $w_\eta+w_\theta-w_\delta+C>0$. All monomials not involving $h$ have weight at most $2B$, while every monomial involving $h$ has weight at least $2B+1$.

Products with positive inner product vanish, and their graph
entries are one (or two on the diagonal), by
\eqref{arc:eq:matrixrec} and the induction hypothesis. For the
remaining products, \eqref{arc:eq:quadraticmap} reduces compatibility
to a basis and weight comparison in each charge sector. We group
these sectors by the coefficient of $\varepsilon_1$.

\begin{enumerate}
\item If the $\varepsilon_1$ coefficient is zero, only old roots
occur. Their bases and strict comparisons are preserved by the
common shift and rescaling.

\item Suppose the $\varepsilon_1$ coefficient is one. For a root
charge $\lambda=\delta^+$, with $\delta\in T$, the decompositions are $a+\delta$ and the lifts of old decompositions of $\delta$, each of which has one factor in $T$ and one old factor outside $T$. The free monomials are $X_aX_\delta$ together with the lifts of the old free monomials. To check their independence in \eqref{arc:eq:quadraticmap}, use the linear map identifying $\varepsilon_1$ with $\varepsilon_2$:
\[
 \mathbb C^n/\mathbb C\delta^+\longrightarrow
 \mathbb C^{n-1}/\mathbb C\delta.
\]
Its kernel is the line of $a$, supplied by $X_aX_\delta$, and the other free monomials map to the old basis. A forbidden lifted product therefore straightens into lifted old basis products and possibly $X_aX_\delta$. Old strict comparisons survive the position offsets, and \eqref{arc:eq:pairabove} puts the extra monomial below the forbidden product.

For a charge of squared norm four whose $\varepsilon_2$ coefficient is zero,
the products come from a lift and an old root outside $T$. Identifying $\varepsilon_1$ with $\varepsilon_2$ gives a old charge of squared norm four. Its unique free monomial lifts to the unique free monomial in the new sector. All weight comparisons are inherited, with a position offset smaller than $L$.

If the charge of squared norm four has $\varepsilon_2$ coefficient $-1$,
its only decomposition is $a+\theta$ with $\theta$ old and outside $T$. Its graph entry is zero. There is no relation to orient.

The charges of squared norm four with $\varepsilon_2$ coefficient one have
the form $\varepsilon_1+\varepsilon_2+\sigma\varepsilon_j+
\tau\varepsilon_k$, where $3\le j<k\le n$ and
$\sigma,\tau\in\{\pm1\}$. Write $\delta=\varepsilon_2+\sigma\varepsilon_j$ and $\eta=\varepsilon_2+\tau\varepsilon_k$, so $\delta,\eta\in T$. The decompositions give the two monomials
\[
 X_{\delta^+}X_\eta,\qquad X_{\eta^+}X_\delta,
\]
and, if $\theta=\sigma\varepsilon_j+\tau\varepsilon_k$ is positive, also $X_hX_\theta$. Assume $\delta\prec\eta$. The first monomial is the unique free one, and
\[
 \wt_{w'}(X_{\eta^+}X_\delta)
 -\wt_{w'}(X_{\delta^+}X_\eta)=t_\eta-t_\delta>0.
\]
The possible $h$-monomial is strictly heavier by construction. Thus both forbidden products straighten correctly.

It remains in this case to consider the root charge
$h=\varepsilon_1+\varepsilon_2$. Its decompositions are the two products for each complementary pair
$\{M_{2j},P_{2j}\}$, $3\le j\le n$. For $j\ne n$, exactly the product lifting the earlier member of that pair is free. For the distinguished pair $b,c$, both
\[
 X_{b^+}X_c,\qquad X_{c^+}X_b
\]
are free. These $n-1$ products form a basis of $\mathbb C^n/\mathbb Ch$: each $j\ne n$ contributes its own $\varepsilon_j$ coordinate, and the two distinguished products span the remaining two directions modulo $h$. A forbidden product for a nondistinguished pair straightens using its free partner and these two distinguished products. Its partner has smaller position offset. The distinguished products are smaller because, in the old charge of squared norm four $2\varepsilon_2$, compatibility gives
\[
 w_{M_{2j}}+w_{P_{2j}}>w_b+w_c\qquad(j\ne n).
\]
After multiplication by $L$, this gap dominates all position offsets.

\item If the $\varepsilon_1$ coefficient is two, the only nonzero
sector is the charge of squared norm four $2\varepsilon_1$. Its products are the lifted complementary products and $X_aX_h$. The unique free product is $X_{b^+}X_{c^+}$. The old complementary product inequalities remain strict after two position offsets. The product $X_aX_h$ is larger than all products not involving $h$.

\end{enumerate}
These cases exhaust all nonzero quadratic charge sectors involving a new root: a positive root has $\varepsilon_1$ coefficient zero or one, so a quadratic charge has coefficient zero, one, or two; the nonzero sectors have squared norm two or four. This proves compatibility.
\end{proof}

\begin{corollary}\label{arc:cor:initial}
For every $n\ge4$, the graph monomial ideal
\[
 J_n=\bigl(X_\beta^2,\ X_\beta X_\gamma:
       \beta\ne\gamma,\ (G_n)_{\beta\gamma}=1\bigr)
\]
is contained in the weight initial ideal of $I_{n,2}$, for the explicit weights obtained from \eqref{arc:eq:seedweights} and \eqref{arc:eq:weightrec}.
\end{corollary}
No assertion about differential closure commuting with initial ideals has been used. The displayed containment suffices for the upper bound below.

\subsection{Equality of the arc and principal subspace Hilbert series}\label{arc:sec:arcs}
\begin{proof}[Proof of Theorem~\ref{arc:thm:main}]
By \eqref{quiv:DFRcharacter}--\eqref{quiv:DFRarc}, the graph
monomial algebra has arc Hilbert series
\begin{equation}\label{arc:eq:grapharc}
 \Hilb J_\infty(S_n/J_n)
 =\sum_{\mathbf m\ge0}
 \frac{\mathbf x^{\sum_\beta m_\beta\beta}q^{\widehat B_n(\mathbf m)}}
      {\prod_\beta(q)_{m_\beta}}.
\end{equation}

Extend the auxiliary weight of a generator to all its jets by giving $\partial^kX_\beta$ the same auxiliary weight as $X_\beta$. By Corollary~\ref{arc:cor:initial} and
Lemma~\ref{arc:lem:weight-comparison}, there is a surjection
\[
 J_\infty(S_n/J_n)\twoheadrightarrow
 \gr_w J_\infty(A_n^{(2)}).
\]
All maps preserve root charge and energy. The canonical Li filtration
map gives the lower bound by \eqref{arc:eq:Li-Hilbert}, and the
surjection $A_n^{(2)}\twoheadrightarrow R_{W_n}$ induces a surjection of
arc algebras. We therefore obtain
\begin{equation}\label{arc:eq:sandwich}
 \ch W_n\ \le\ \Hilb J_\infty(R_{W_n})
 \ \le\ \Hilb J_\infty(A_n^{(2)})
 \ \le\ \Hilb J_\infty(S_n/J_n).
\end{equation}
The outer terms agree by Corollary~\ref{arc:cor:sum} and \eqref{arc:eq:grapharc}. Equality holds throughout, proving \eqref{arc:eq:main} and injectivity of the canonical arc map.

The map $J_\infty(A_n^{(2)})\to J_\infty(R_{W_n})$ is also an isomorphism. The natural inclusion of an algebra into its arc algebra is split by setting all positive jets to zero. It follows that $A_n^{(2)}\to R_{W_n}$ is injective, proving the quadratic presentation. Likewise the surjection from $J_\infty(S_n/J_n)$ to $\gr_wJ_\infty(A_n^{(2)})$ is an isomorphism. It preserves total jet order, since the auxiliary filtration assigns the same weight to every jet of a given generator. Restricting to jet order zero yields $\gr_w A_n^{(2)}=S_n/J_n$, proving the stated quadratic monomial degeneration. \end{proof}

\section{Modularity of the \texorpdfstring{type $D_{2n}$}{type-D2n} Nahm sums}
\label{sec:modularity}

Fixing the occupation $m$ of a short leaf of $D_{2n}$ leaves a
shifted sum $U_m$ on $A_{2n-1}$. We will prove
\begin{equation}\label{mod:overview:factor}
 U_m=\sum_{j=0}^np_{m,j}F_j,\qquad
 H_{D_{2n}}=\sum_{j=0}^nF_jB_{n,j},\qquad
 B_{n,j}=\sum_{m\ge0}\frac{q^{m^2}}{(q)_m}p_{m,j}.
\end{equation}
The $n+1$ functions $F_j$ are independent of the leaf occupation.
The coefficients $p_{m,j}$ are finite sums of Gaussian binomials.
Thus the dependence on $m$ can be summed before evaluating a single
$F_j$. We evaluate the branching functions $B_{n,j}$ by theta
decomposition and the $F_j$ by Hall--Littlewood identities.

The finite reduction works for both parities of the rank. We prove
it once, for a diagram of rank $d=2n$ or $2n+1$, $n\ge2$, and
then specialize to $d=2n$ for the modularity proof. Put
\[
 N=d-1,\qquad \ell=d-2,\qquad L=d+3,\qquad \nu=n+1.
\]
Our convention is $\gb ab=(q)_a/((q)_b(q)_{a-b})$ for integers
$0\le b\le a$, and zero for every other lower index.

\subsection{Leaf deletion and the basic \texorpdfstring{$q$}{q}-difference equation}
\label{mod:sec:deletion}
For the path on $N$ vertices write
\[
 Q_N(\mathbf a)=\sum_{i=1}^N a_i^2-\sum_{i=1}^{N-1}a_ia_{i+1},\qquad
 \A_N(\mathbf x;q)=\sum_{\mathbf a\in\N^N}
 \frac{q^{Q_N(\mathbf a)}\mathbf x^{\mathbf a}}
      {\prod_{i=1}^N(q)_{a_i}}.
\]
We suppress the argument $q$. Delete a short terminal vertex of
$D_d$ and number the remaining path so that the deleted vertex was
attached to vertex $2$. Its contribution to the exponent is
$m^2-ma_2$, so
\begin{equation}\label{mod:leaf}
 H_{D_d}(q)=\sum_{m\ge0}\frac{q^{m^2}}{(q)_m}U_m(q),\qquad
 U_m=\A_N(1,q^{-m},1,\ldots,1).
\end{equation}
For $F(v)=\A_N(q^{v_1},\ldots,q^{v_N})$ we use the elementary
difference equation \cite{CLM}
\begin{equation}\label{mod:shift}
 F(v)-F(v+e_i)
 =q^{v_i+1}F(v+2e_i-e_{i-1}-e_{i+1}),
 \qquad e_0=e_{N+1}=0.
\end{equation}
Indeed the difference inserts $1-q^{a_i}$, which cancels against
$(q)_{a_i}$, and we then decrease $a_i$ by one. In particular
\[
 U_m-U_{m-1}
 =q^{1-m}\A_N(q^{-1},q^{2-m},q^{-1},1,\ldots,1).
\]
We next remove the negative exponents at the two neighbors of
vertex $2$. All fixed integral shifts give normally convergent
series for $0<|q|<1$ by positive definiteness. The finite identities
also hold as formal Laurent series.

\subsection{The fixed sums and the finite reduction formula}
\label{mod:sec:coefficient}
Relabel vertices $3,\ldots,N$ as $1,\ldots,\ell-1$. Let
$\mathcal I$ be the subsets of these positions containing no
consecutive integers. For $S\in\mathcal I$ and $a,m\in\Z$, write
\begin{equation}\label{mod:qd:G}
 G_m^{(a)}(S)=\A_N(q^a,q^{-m},q^{\mathbf1_S}),
 \qquad q^{\mathbf1_S}=(q^{\mathbf1_{i\in S}})_{1\le i<\ell}.
\end{equation}
For $S=\{s_1<\cdots<s_k\}$ set $s_{k+1}=\ell+1$ and put
\begin{equation}\label{mod:qd:seedweights}
 A_S(x)=x^k\prod_{i=1}^k[s_{i+1}-s_i-1]_x,\qquad
 [b]_x=1+x+\cdots+x^{b-1},\qquad A_\varnothing(x)=1.
\end{equation}
For nonempty $S$ the degree is $\ell+1-s_1-k<\ell$. We collect
the auxiliary sums into two polynomials
\[
 u_m(x)=\sum_S A_S(x)G_m^{(0)}(S),\qquad
 v_m(x)=\sum_S A_S(x)G_m^{(1)}(S),
\]
where the sums are over $\mathcal I$. In particular $u_m(0)=U_m$.
The fixed functions, called seeds below, are
\begin{equation}\label{mod:lin:natural}
 F_0=U_0,\qquad
 F_j=\bigl([x^{j-1}]-[x^{d-j}]\bigr)v_1(x)
 \quad(1\le j\le n).
\end{equation}
The two indices add to $d-1$. This reflection gives the upper
boundary condition of the recurrence below. For instance
$F_1=v_1(0)$ and $F_2=[x]v_1$, since $\deg v_1\le d-3$.
In general the second term first contributes at $j=3$.

For $m\ge0$ and $j\in\Z$ define
\begin{align}
 D_{m,j}&=\sum_{k=0}^m q^{\binom{m-k}{2}}
       \gb{m}{k}\gb{m+k}{(m+k-j)/2},\label{mod:fin:D}\\
 E_{m,j}&=D_{m,j}-q^{j+1}D_{m,j+2}.\label{mod:fin:E}
\end{align}
\begin{theorem}\label{mod:fin:main}
For $d=2n$ or $2n+1$, $m\ge0$ and $0\le j\le n$, put
\begin{equation}\label{mod:fin:finite}
 q^{m(m-1)}p_{m,j}(q)
 =\sum_{a\in\Z}q^{La(a-1)/2+a(j+1)}E_{m,j+La}(q).
\end{equation}
This sum is finite, $p_{m,j}\in\Z[q^{-1}]$, $p_{0,j}=\delta_{0j}$,
and
\begin{equation}\label{mod:qd:reduction}
 \A_N(1,q^{-m},1,\ldots,1)=\sum_{j=0}^n p_{m,j}(q)F_j(q).
\end{equation}
\end{theorem}
We prove the theorem by deriving the same two recurrences for
the shifted sums and for the Gaussian polynomials. Their first
coordinates give the reduction formula and, later, the insertion
identity in Subsection~\ref{mod:ins:sub}.

\subsection{Removing a negative exponent along the path}
\label{mod:sec:tail}
Let $K_m^{(a)}(S)$ be $G_m^{(a)}(S)$ with the exponent at vertex
$3$ lowered by one. On polynomials of degree less than $\ell$ put
\[
 (Pf)(x)=\frac{f(x)-x^\ell f(x^{-1})}{1-x},
 \qquad (Qf)(x)=\frac{f(x)-f(0)}x.
\]
Both operators preserve this polynomial space.

\begin{lemma}\label{mod:qd:path}
If $g_m=\sum_S A_S G_m^{(a)}(S)$, then
\begin{equation}\label{mod:qd:pathidentity}
 \sum_S A_S K_m^{(a)}(S)=P g_m+Q g_{m+1}.
\end{equation}
\end{lemma}
\begin{proof}
When $1\in S$, lowering the first exponent in the relabeled path
gives $G_m^{(a)}(S\setminus\{1\})$. Otherwise apply
\eqref{mod:shift} at the exponent $-1$. Its prefactor is one.
The first term is $G_m^{(a)}(S)$. The second changes $m$ to $m+1$
and moves the negative exponent one place to the right.
Iterate until reaching the first member of $S$ or the endpoint.

More explicitly, if $s=\min S>1$, the terms with subscript $m+1$
have labels
\[
 S\cup\{i\}\quad(1\le i\le s-2),\qquad
 (S\setminus\{s\})\cup\{s-1\}.
\]
At the last step the exponent at $s$ drops from $1$ to $0$.
For $S=\varnothing$ the labels are all singletons.

Collect the coefficient of a nonempty target $T=\{a_1\}\cup T'$,
where $a_1=\min T$. At subscript $m+1$ its two possible sources are
$T'$ and $\{a_1+1\}\cup T'$, the latter only if admissible.
The sum of their weights is $A_T(x)/x$, by
$[b]_x=1+x[b-1]_x$ with $[0]_x=0$. The empty target never
occurs at this subscript. This gives $Qg_{m+1}$.

At subscript $m$ a target containing $1$ cannot occur. For
$a_1\ge2$ the sources are $T$ and, if admissible, $\{1\}\cup T$.
Their weights sum to $[a_1-1]_x A_T(x)$. This is $P A_T$,
since $x^\ell A_T(x^{-1})=x^{a_1-1}A_T(x)$, and the same
formula gives zero when $a_1=1$. For the empty target the weight
is $1+A_{\{1\}}(x)=[\ell]_x=P1$. This gives $Pg_m$.
\end{proof}

\subsection{Two polynomial difference equations}
\label{mod:sec:shiftrec}
Apply \eqref{mod:shift} at vertex $2$ with first argument $q$.
The new first argument is $1$, so the preceding lemma gives
\[
 v_m-v_{m-1}=q^{1-m}(Q u_{m-1}+P u_{m-2}).
\]
Starting instead with first argument $1$ produces $q^{-1}$.
At this endpoint \eqref{mod:shift} gives two terms with first
two arguments $(1,q^{2-m})$ and $(q,q^{1-m})$. The first term
is the one just computed. Subtracting it gives
\[
 (u_m-v_m)-(u_{m-1}-v_{m-1})
 =q^{1-m}(Qv_m+Pv_{m-1}).
\]
This is the reason to keep the difference $u_m-v_m$.

For $m\in\Z$ put $z=q^{m-1}$ and normalize by
\[
 a_m=q^{m(m-1)}u_m,\qquad b_m=q^{(m-1)^2}v_m,\qquad
 c_m=q^{m(m-1)}(u_m-v_m)=a_m-zb_m .
\]
In the first equation replace $m$ by $m+1$. The two equations become
\begin{equation}\label{mod:lin:update}
 \begin{aligned}
 b_{m+1}&=qz^2 b_m+Q a_m+z^2P a_{m-1},\\
 c_m&=z^2 c_{m-1}+Q b_m+(z^2/q)P b_{m-1}.
 \end{aligned}
\end{equation}

\subsection{Reflected coefficients}
\label{mod:sec:seeds}
For $f(x)=\sum f_kx^k$ put $f_k=0$ outside $0\le k<\ell$.
Define two columns, indexed by $0\le k<n$, by
\[
 (Rf)_k=f_k-f_{d-1-k},\qquad
 (Tf)_k=f_{k-1}-f_{d-2-k}.
\]
The second column accounts for the displacement by one in $Q$.
Write $e=(1,0,\ldots,0)^{\mathsf T}$ and let $J$ act on
$n$-component columns by
\begin{equation}\label{mod:ref:ends}
 (Jy)_k=y_{k-1}+y_{k+1},\qquad
 y_{-1}=0,\qquad
 y_n=\begin{cases}-y_{n-1},&d=2n,\\0,&d=2n+1.\end{cases}
\end{equation}
Indeed, extending the definition of $Rf$ to $k=n$ gives precisely
this upper boundary. The four identities we need are
\begin{equation}\label{mod:ref:operators}
 RP=R+T,\qquad RQ=JR-T,\qquad TP=0,\qquad
 TQf=Rf-f(0)e.
\end{equation}
To see this, write $p=Pf$. Then $p_k=p_{\ell-1-k}$ and
$p_k-p_{k-1}=f_k-f_{\ell-k}$. Thus
$(Rp)_k=p_k-p_{k-2}=(Rf)_k+(Tf)_k$ and $(Tp)_k=0$.
The other two identities follow from $(Qf)_k=f_{k+1}$ for
$k\ge0$, with $(Qf)_{-1}=0$.

Define columns of length $\nu=n+1$, indexed from $1$, by
\begin{equation}\label{mod:ref:columns}
 A_m=\begin{pmatrix}a_m(0)\\ R b_{m+1}\end{pmatrix},\qquad
 C_m=\begin{pmatrix}b_m(0)\\ R c_m\end{pmatrix}.
\end{equation}
Here the upper entry is a scalar and the lower block has length
$n$. In particular,
\[
 A_0=(F_0,\ldots,F_n)^{\mathsf T},\quad
 A_m^1=q^{m(m-1)}U_m,\quad
 C_m^1=q^{(m-1)^2}\A_N(q,q^{-m},1^{N-2}).
\]
The superscripts denote coordinates. We shall need $C_m^1$ as
well as $A_m^1$ in the Hall--Littlewood calculation.

\subsection{The recurrence for the reflected coefficients}
\label{mod:sec:initial}
For any column $Y$ of length $\nu$ set
$Y^{\nu+1}=-Y^\nu$ for $d=2n$ and $Y^{\nu+1}=0$ for $d=2n+1$.
\begin{lemma}\label{mod:fin:aux}
For $m\ge1$ and $z=q^{m-1}$ the first coordinates satisfy
\begin{equation}\label{mod:ref:first}
 C_m^1=A_{m-1}^2,\qquad A_m^1=C_m^2+zC_m^1.
\end{equation}
For $2\le b\le\nu$ one has
\begin{align}
 C_m^b&=A_{m-1}^{b-1}+A_{m-1}^{b+1}
 +(z^2-1)C_{m-1}^b
 +\frac{z^2-z}{q} A_{m-2}^b,\label{mod:fin:auxC}\\
 A_m^b&=C_m^{b-1}+C_m^{b+1}+zC_m^b
 +(qz^2-1)A_{m-1}^b
 +z^2(1-z)C_{m-1}^b.\label{mod:fin:auxA}
\end{align}
At $m=1$ all terms involving $C_0$ or $A_{-1}$ have zero
coefficient. Hence $A_0$ alone determines first $C_1,A_1$ and
then every subsequent pair.
\end{lemma}
\begin{proof}
The first two identities follow from $(Rf)_0=f(0)$ and
$a_m=c_m+zb_m$. To prove the others, apply $T$ to
\eqref{mod:lin:update}, using the first line at $m-1$. By
\eqref{mod:ref:operators},
\begin{align*}
 T b_m-(z^2/q)T b_{m-1}&=R a_{m-1}-a_{m-1}(0)e,\\
 T c_m-z^2T c_{m-1}&=R b_m-b_m(0)e.
\end{align*}
Applying $R$ to the second line of \eqref{mod:lin:update} and
using the first of these equalities gives
\begin{align*}
 R c_m
 &=J R b_m+z^2R c_{m-1}+(z^2/q)R b_{m-1}
      -R a_{m-1}+a_{m-1}(0)e\\
 &=J R b_m+a_{m-1}(0)e+(z^2-1)R c_{m-1}
       +\frac{z^2-z}{q}R b_{m-1},
\end{align*}
which is \eqref{mod:fin:auxC}. For the first line use
\begin{align*}
 T a_m-z^2T a_{m-1}
 &=T c_m-z^2T c_{m-1}+z\bigl(T b_m-(z^2/q)T b_{m-1}\bigr)\\
 &=R b_m-b_m(0)e+z\bigl(R a_{m-1}-a_{m-1}(0)e\bigr).
\end{align*}
Consequently
\[
 R b_{m+1}
 =J R a_m+(qz^2-1)R b_m+(z^2-z)R a_{m-1}
       +\bigl(b_m(0)+z a_{m-1}(0)\bigr)e.
\]
Insert $a_m=c_m+zb_m$ and
$a_{m-1}=c_{m-1}+(z/q)b_{m-1}$. The formula for $R c_m$ eliminates
$J R b_m+a_{m-1}(0)e$. The $R b_{m-1}$ terms cancel, leaving
\[
 R b_{m+1}=J R c_m+b_m(0)e+z R c_m+(qz^2-1)R b_m
              +z^2(1-z)R c_{m-1}.
\]
This proves \eqref{mod:fin:auxA}, including both endpoints.
\end{proof}

\subsection{Gaussian polynomials}
\label{mod:sec:gaussian}
We now solve the recurrence. With a new variable $y$ put
\[
 H_b(y)=\sum_{k=0}^b\gb bk y^{b-2k},\qquad
 H_0=1,\qquad H_{-1}=0,\qquad Y=y+y^{-1}.
\]
These are the continuous $q$-Hermite polynomials in Laurent form.
The Gaussian binomial recurrence gives
\begin{equation}\label{mod:fin:Hermite}
 H_{b+1}=YH_b-(1-q^b)H_{b-1}.
\end{equation}
Let $\mathsf E$ raise the subscript of $H_b$. For $a,b\ge0$ define
\begin{equation}\label{mod:fin:P}
 P_{a,b}(y)=\prod_{i=0}^{a-1}(\mathsf E+q^i)H_b(y)
   =\sum_{k=0}^a q^{\binom{a-k}{2}}\gb ak H_{b+k}(y).
\end{equation}
The finite $q$-binomial theorem \cite{GasperRahman} gives the second equality. Thus
$[y^j]P_{m,m}=D_{m,j}$. The product gives
\begin{equation}\label{mod:fin:P1}
 P_{a+1,b}=P_{a,b+1}+q^aP_{a,b}.
\end{equation}
Applying \eqref{mod:fin:Hermite} term by term for $a,b\ge1$ gives
\begin{equation}\label{mod:fin:P2}
 P_{a,b+1}=Y P_{a,b}-P_{a,b-1}
      +q^{a+b}P_{a-1,b}+q^{a+b-1}P_{a-1,b-1}.
\end{equation}
Indeed the terms containing $q^{b+k}$ use
$\prod_{i=0}^{a-1}(q\mathsf E+q^i)
=q^a(\mathsf E+q^{-1})\prod_{i=0}^{a-2}(\mathsf E+q^i)$.

We need only two diagonals of this array. Write
$D_m(y)=P_{m,m}(y)$ and $I_m(y)=P_{m-1,m}(y)$ for $m\ge1$,
with $D_0=1$. Eliminating the other entries by
\eqref{mod:fin:P1} in \eqref{mod:fin:P2} gives, for $m\ge2$,
\begin{equation}\label{mod:fin:diagonals}
 \begin{aligned}
 I_m&=Y D_{m-1}+(z^2-1)I_{m-1}+\frac{z^2-z}{q}D_{m-2},\\
 D_m&=(Y+z)I_m+(qz^2-1)D_{m-1}+z^2(1-z)I_{m-1}.
 \end{aligned}
\end{equation}
Here $z=q^{m-1}$. In the first line use $(a,b)=(m-1,m-1)$
in \eqref{mod:fin:P2} and replace
$P_{m-1,m-2}$ by $I_{m-1}+q^{m-2}D_{m-2}$. For the second,
write $D_m=P_{m-1,m+1}+zI_m$ and use $(a,b)=(m-1,m)$,
with $P_{m-2,m}=D_{m-1}-q^{m-2}I_{m-1}$.
For $m=1$ the same equations, with
zero terms omitted, give $I_1=H_1$ and $D_1=H_2+H_1$.

\subsection{Coefficient extraction at the two boundaries}
\label{mod:sec:boundary}
Fix $0\le j\le n$. For a symmetric Laurent polynomial $f$ put
$f_i=[y^i]f$ and define
\begin{equation}\label{mod:fin:S}
 \Sop_b^{(j)}(f)=
 \sum_{a\in\Z}q^{La(a-1)/2+a(j+1)}
 \left(f_{j+1+La-b}-q^{j+1+La}f_{j+1+La+b}\right).
\end{equation}
We omit the superscript $j$ when it is fixed. Multiplication by
$Y$ and reindexing the finite sums give
\begin{equation}\label{mod:fin:adj}
 \Sop_b(Yf)=\Sop_{b-1}(f)+\Sop_{b+1}(f),\qquad
 \Sop_{L-b}(f)=-\Sop_b(f).
\end{equation}
Indeed the weight of $a+1$ is $q^{j+1+La}$ times the weight
of $a$. The second identity gives the required upper boundary
\[
 \Sop_{\nu+1}=
 \begin{cases}
 -\Sop_\nu,&L=2\nu+1,\\
 0,&L=2\nu+2.
 \end{cases}
\]
At the lower boundary we have a raising identity
\begin{equation}\label{mod:fin:lower}
 \Sop_1(H_{k+1})=\Sop_2(H_k)\qquad(k\ge0).
\end{equation}
To prove it, the coefficient of $y^{k-2i}$ in
\[
 H_k(y)-H_k(qy)
 =(1-q^k)\bigl(yH_{k-1}(y)-q^{-1}y^{-1}H_{k-1}(qy)\bigr)
\]
is the Gaussian identity
\[
 (1-q^{k-2i})\gb ki
 =(1-q^k)\left(\gb{k-1}i-q^{k-2i}\gb{k-1}{i-1}\right)
 \quad(k\ge1).
\]
Taking coefficients at $j+1+La$ and summing with the weights in
\eqref{mod:fin:S} gives
$\Sop_0(H_k)=(1-q^k)\Sop_1(H_{k-1})$, also true for $k=0$.
Now use \eqref{mod:fin:Hermite} and \eqref{mod:fin:adj} to obtain
\eqref{mod:fin:lower}.

\subsection{Solution of the recurrence}
\label{mod:sec:matching}
\begin{proof}[Proof of Theorem~\ref{mod:fin:main}]
Form the two columns with entries $\Sop_b^{(j)}(D_m)$ and
$\Sop_b^{(j)}(I_m)$, $1\le b\le\nu$. For $b\ge2$ they satisfy
\eqref{mod:fin:auxC}--\eqref{mod:fin:auxA} by
\eqref{mod:fin:diagonals} and \eqref{mod:fin:adj}. For $b=1$,
apply \eqref{mod:fin:lower} to the expansions \eqref{mod:fin:P}.
Since $I_m=P_{m-1,m}$ and $D_m=P_{m-1,m+1}+zI_m$, this gives
\[
 \Sop_1(I_m)=\Sop_2(D_{m-1}),\qquad
 \Sop_1(D_m)=\Sop_2(I_m)+z\Sop_1(I_m).
\]
These are exactly \eqref{mod:ref:first}. Finally
$\Sop_b^{(j)}(D_0)=\delta_{b,j+1}$, since $D_0=1$ and $2\nu<L$.
By uniqueness in Lemma~\ref{mod:fin:aux},
\begin{equation}\label{mod:ref:solution}
 A_m^b=\sum_{j=0}^n F_j\Sop_b^{(j)}(D_m),\qquad
 C_m^b=\sum_{j=0}^n F_j\Sop_b^{(j)}(I_m)\quad(m\ge1).
\end{equation}
The first identity also holds at $m=0$. Its first coordinate
is \eqref{mod:qd:reduction}, by \eqref{mod:fin:D}--\eqref{mod:fin:E}
and \eqref{mod:fin:finite}.

For completeness, all the entries in the two Gaussian columns
are in $\Z[q]$. This follows by induction, since the coefficient
$(z^2-z)/q$ vanishes at $m=1$ and is a polynomial for $m\ge2$.
The same recurrence bounds the degrees in the $I_m$ and $D_m$
columns by $m(m-1)$ and $m^2$, respectively. Indeed the three
bounds in \eqref{mod:fin:auxC} are $(m-1)^2$,
$2m-2+(m-1)(m-2)$ and $2m-3+(m-2)^2$ for $m\ge2$.
In \eqref{mod:fin:auxA} the largest bound is
$2m-1+(m-1)^2=m^2$. For the first coordinate,
\eqref{mod:ref:first} improves the $D_m$ bound to
$\max\{m(m-1),m-1+(m-1)^2\}=m(m-1)$.
Thus $p_{m,j}\in\Z[q^{-1}]$. The value at $m=0$ follows from $D_0=1$.
\end{proof}

From now on in this section take $d=2n$, so
$N=2n-1$, $\ell=2n-2$ and $L=2n+3$.

\subsection{The finite reduction in type \texorpdfstring{$D_4$}{D4}}
\label{mod:example:D4}

For $n=2$ we have $N=3$, $\ell=2$, $\nu=3$ and $L=7$.
Deleting any leaf gives
\[
 H_{D_4}(q)=\sum_{m\ge0}\frac{q^{m^2}}{(q)_m}U_m(q),
 \qquad U_m=\A_3(1,q^{-m},1).
\]
There is only one vertex to the right of the shifted vertex, so
\[
\mathcal I=\{\varnothing,\{1\}\}.
\]
On the coefficient vectors of $1,x$, the operators of
Subsection~\ref{mod:sec:tail} have matrices
\[
 P=\begin{pmatrix}1&0\\1&0\end{pmatrix},\qquad
 Q=\begin{pmatrix}0&1\\0&0\end{pmatrix}.
\]
Indeed, the endpoint difference equation is simply
\[
\mathcal A_3(x,q^{-m},q^{-1})
=
\mathcal A_3(x,q^{-m},1)
+
\mathcal A_3(x,q^{-m-1},q).
\]
The seed weight polynomials are
$A_\varnothing(x)=1$ and $A_{\{1\}}(x)=x$.
Consequently, the general definition
\eqref{mod:lin:natural} gives the three individual Nahm sums
\begin{equation}\label{mod:D4:seeds}
F_0=\mathcal A_3(1,1,1),\qquad
F_1=\mathcal A_3(q,q^{-1},1),\qquad
F_2=\mathcal A_3(q,q^{-1},q).
\end{equation}
For orientation, their first terms are
\[
\begin{aligned}
F_0&=1+6q+12q^2+O(q^3),\\
F_1&=3+8q+21q^2+O(q^3),\\
F_2&=2+3q+12q^2+O(q^3).
\end{aligned}
\]

Reversal of the remaining path fixes its middle vertex, so
\[
\mathcal A_3(x_1,x_2,x_3)
=
\mathcal A_3(x_3,x_2,x_1).
\]
We can therefore simplify the general recurrence further. Define,
for integral $m$,
\[
V_m=\mathcal A_3(q,q^{-m},1),
\qquad
W_m=\mathcal A_3(q,q^{-m},q).
\]
The two polynomials are
\[
 u_m(x)=U_m+xV_m,\qquad v_m(x)=V_m+xW_m.
\]
Applying the difference equation at the middle vertex and removing
negative endpoint exponents gives, with $t_m=q^{1-m}$,
\[
\begin{aligned}
V_m&=(1+t_m)V_{m-1}+t_mU_{m-2},\\
W_m&=W_{m-1}+t_mU_{m-2},\\
U_m&=U_{m-1}+2t_mV_{m-1}
                  +t_mW_m+t_mU_{m-2}.
\end{aligned}
\]
Equivalently,
\begin{equation}\label{mod:D4:recurrence}
\begin{pmatrix}
U_m\\V_m\\W_m\\U_{m-1}
\end{pmatrix}
=
\begin{pmatrix}
1&2t_m&t_m&t_m+t_m^2\\
0&1+t_m&0&t_m\\
0&0&1&t_m\\
1&0&0&0
\end{pmatrix}
\begin{pmatrix}
U_{m-1}\\V_{m-1}\\W_{m-1}\\U_{m-2}
\end{pmatrix}.
\end{equation}
In particular, the reflected columns of \eqref{mod:ref:columns}
can be read off without any auxiliary sums. Here $Rf=(f_0,f_1)^{\mathsf T}$,
so
\[
 A_m=\bigl(q^{m(m-1)}U_m,\ q^{m^2}V_{m+1},\
            q^{m^2}W_{m+1}\bigr)^{\mathsf T}.
\]

At $m=1$, the parameter is $t_1=1$. The first row of the
recurrence matrix is then the sum of its other three rows.
Those three rows are independent, so the matrix has rank three.
In particular,
\[
U_1=U_0+V_1+W_1=F_0+F_1+F_2.
\]
The initial column is therefore
\begin{equation}\label{mod:D4:initial}
\begin{pmatrix}
U_1\\V_1\\W_1\\U_0
\end{pmatrix}
=
\begin{pmatrix}
F_0+F_1+F_2\\F_1\\F_2\\F_0
\end{pmatrix}.
\end{equation}
Although four-coordinates occur in the recurrence, only the three
fixed functions in \eqref{mod:D4:seeds} are needed to determine
every $U_m$.

For example, the next step gives
\[
 U_2=(1+q^{-1}+q^{-2})F_0+(1+2q^{-1})F_1+(1+q^{-1})F_2.
\]
The negative powers record the negative central shift in $U_m$.
The seeds themselves remain unchanged as $m$ varies.

Theorem~\ref{mod:fin:main} supplies a closed formula for these
recurrence coefficients:
\begin{equation}\label{mod:D4:Gaussian}
q^{m(m-1)}p_{m,j}
=
\sum_{a\in\mathbb Z}
q^{7a(a-1)/2+a(j+1)}E_{m,j+7a},
\qquad 0\le j\le2,
\end{equation}
where $D_{m,j}$ and
$E_{m,j}=D_{m,j}-q^{j+1}D_{m,j+2}$ are the Gaussian polynomials
defined in \eqref{mod:fin:D}--\eqref{mod:fin:E}.
For fixed $m$, only finitely many translated indices contribute.

The translations in \eqref{mod:D4:Gaussian} already matter at
$m=2$. Directly,
\[
E_{2,0}=1+q+q^2,\qquad
E_{2,1}=E_{2,2}=1+2q+q^2.
\]
The nonzero translated contributions give
\[
\begin{aligned}
q^2p_{2,0}&=E_{2,0},\\
q^2p_{2,1}&=E_{2,1}-1,\\
q^2p_{2,2}&=E_{2,2}-(1+q),
\end{aligned}
\]
recovering the displayed recurrence coefficients.
For all $m$ the upper boundary in Lemma~\ref{mod:fin:aux} is
$Y^4=-Y^3$, the same sign as in $\Sop_4=-\Sop_3$ for $L=7$.

Finally, substituting the finite reduction into the leaf sum gives
\begin{equation}\label{mod:D4:factorization}
H_{D_4}(q)
=
F_0(q)B_{2,0}(q)+F_1(q)B_{2,1}(q)+F_2(q)B_{2,2}(q),
\qquad
B_{2,j}(q)=
\sum_{m\ge0}\frac{q^{m^2}}{(q;q)_m}p_{m,j}(q).
\end{equation}
For example,
\[
\begin{aligned}
B_{2,0}&=1+q+2q^2+3q^3+O(q^4),\\
B_{2,1}&=q+q^2+3q^3+O(q^4),\\
B_{2,2}&=q+q^2+2q^3+O(q^4),
\end{aligned}
\]
and hence
\[
H_{D_4}(q)=1+12q+36q^2+O(q^3).
\]

\subsection{Summing the coefficients to obtain the branching functions}
\label{mod:sec:branchsum}
Substituting \eqref{mod:qd:reduction} into \eqref{mod:leaf}
gives \eqref{mod:overview:factor}. To evaluate the branching
functions, write
\[
B_{n,j}(q)=\sum_{m\ge0}\frac{q^{m^2}}{(q)_m}p_{m,j}(q),
\qquad
\C_j(q)=\sum_{m\ge0}\frac{q^m}{(q)_m}E_{m,j}(q)\quad(j\ge0).
\]
The first definition agrees with \eqref{mod:overview:factor}; the second
collects the terms at one fixed nonnegative index. To obtain an explicit
expression for it, use the Gaussian difference formula
\[
\gb{2a+j}{a}-q^{j+1}\gb{2a+j}{a-1}
=\frac{(1-q^{j+1})(q)_{2a+j}}{(q)_a(q)_{a+j+1}}
\]
and substitute $u=m-k$, $v=k$. This gives
\begin{equation}\label{mod:fin:double}
\C_j(q)=(1-q^{j+1})
\sum_{\substack{u,v\ge0\\u\equiv j\ (2)\\u+2v\ge j}}
\frac{q^{v+u(u+1)/2}(q)_{u+2v}}
{(q)_u(q)_v(q)_{v+(u-j)/2}(q)_{v+(u+j)/2+1}}.
\end{equation}

\begin{theorem}\label{mod:fin:branch}
For every $n\ge2$ and $0\le j\le n$, with $L=2n+3$,
\begin{equation}\label{mod:fin:branches}
\begin{aligned}
B_{n,j}(q)=\sum_{a\ge0}\big[&
q^{La(a-1)/2+a(j+1)}\C_{j+La}(q)\\
&-q^{La(a+1)/2-a(j+1)}\C_{L-2-j+La}(q)\big].
\end{aligned}
\end{equation}
Together with \eqref{mod:fin:double}, this evaluates every coefficient
series in the decomposition \eqref{mod:overview:factor}.
\end{theorem}
\begin{proof}
Multiply~\eqref{mod:fin:finite} by $q^m/(q)_m$ and sum over $m$.
The symmetry $D_{m,-j}=D_{m,j}$ gives
$E_{m,-j-2}=-q^{-j-1}E_{m,j}$. Pairing negative image indices
$a=-b-1$ with positive ones yields~\eqref{mod:fin:branches}.
All rearrangements are valid formally: $E_{m,j}$ is a polynomial for
$j\ge0$, vanishes for $j>2m$, and each outer summand has valuation
at least $m$. The two exponents in~\eqref{mod:fin:branches} are nonnegative
and grow quadratically with $a$.
For $|q|<1$, the same formulas converge absolutely and locally normally:
Gaussian binomials and $1/(q)_m$ are uniformly bounded on compact
subdisks, and $|q|^{m+\binom{m-k}{2}}$ supplies a summable bound.
\end{proof}

\subsection{Normalization of the branching functions}
\label{mod:sec:branchnorm}
For $D_{2n}$ put
\[
 L=2n+3,\qquad M=4n+1=2L-5,\qquad \kappa=1-L/2.
\]
The finite identity \eqref{mod:fin:finite} gives the bilateral expression
\begin{equation}\label{mod:jac:B}
 B_{n,j}(q)=\sum_{m\ge0}\frac{q^m}{(q)_m}
 \sum_{a\in\mathbb Z}q^{La(a-1)/2+a(j+1)}E_{m,j+La}(q).
\end{equation}
Here $E_{m,j}$ is defined in \eqref{mod:fin:E}.
Set
\begin{equation}\label{mod:jac:normalizations}
\beta_n=\frac{5n(2n-1)}{12(4n+1)(2n+3)},\qquad
h_j=\frac{j(2n+1-j)}{2(2n+3)},\qquad
\Phi_{n,j}(\tau)=q^{-\beta_n-h_j}B_{n,j}(q).
\end{equation}
\begin{theorem}\label{mod:jac:main}
For every $n\ge2$ and $0\le j\le n$, the function $\Phi_{n,j}$ is a
weight-zero modular function for a congruence subgroup. It is holomorphic
on $\mathbb H$ and meromorphic at all cusps. Formula~\eqref{mod:jac:torsion}
below evaluates it as a finite sum of quotients of theta constants and
eta functions.
\end{theorem}

\subsection{Evaluation of the universal kernel}
Use the polynomials $H_d$ and $P_{m,m}$ from
\eqref{mod:fin:Hermite}--\eqref{mod:fin:P}. Define
\begin{equation}\label{mod:jac:kerneldef}
\K(x;q)=\sum_{m\ge0}\frac{q^m}{(q)_m}P_{m,m}(x)
=\sum_{u,v\ge0}\frac{q^{u(u+1)/2+v}}{(q)_u(q)_v}
 H_{u+2v}(x).
\end{equation}
Both expressions converge normally in the annulus
$|q|^{1/2}<|x|<|q|^{-1/2}$. They also define a formal power series in
$q$ with Laurent polynomial coefficients in $x$.

\begin{theorem}\label{mod:jac:kernelproduct}
In the stated annulus,
\begin{equation}\label{mod:jac:product}
\K(x;q)=
\frac{(-q;q)_\infty}
{(qx,q/x,qx^2,q/x^2;q^2)_\infty}.
\end{equation}
Writing $K_j(q)=[x^j]\K(x;q)$ in that annulus, the universal functions
in the closed branching formula are
\begin{equation}\label{mod:jac:C}
\mathcal C_j(q)=K_j(q)-q^{j+1}K_{j+2}(q)\quad(j\ge0).
\end{equation}
\end{theorem}

\begin{proof}
We first derive a three-parameter generating identity. Let
\[
g(t)=\frac1{(at,bt,ct;q)_\infty}=\sum_{d\ge0}c_d t^d.
\]
Then
\begin{equation}\label{mod:jac:rogers}
\sum_{d\ge0}c_dH_d(x)
=\frac{(ab;q)_\infty}
{(ax,a/x,bx,b/x,cx;q)_\infty}
\,{}_2\phi_1\!\left(\begin{matrix}ax,bx\\ab\end{matrix};q,c/x\right).
\end{equation}
Here parameters are initially chosen in a domain of absolute convergence.
For a direct proof, define $D_t f=(f(t)-f(qt))/t$. Since
$D_t^s t^d=(q)_d t^{d-s}/(q)_{d-s}$, the left side equals
\[
\left.\sum_{s\ge0}\frac{x^{-s}}{(q)_s}D_t^s g(t)\right|_{t=x}.
\]
The $q$-Leibniz rule and $D_t^s(at;q)_\infty^{-1}
=a^s(at;q)_\infty^{-1}$ turn this into
\[
\frac1{(ax,bx,cx;q)_\infty}
\sum_{i,j,k\ge0}
\frac{(a/x)^i(b/x)^j(c/x)^k(ax;q)_{j+k}(bx;q)_k}
{(q)_i(q)_j(q)_k}.
\]
Sum $i$ by Euler's formula. Next use
$(ax;q)_{j+k}=(ax;q)_k(axq^k;q)_j$ and the $q$-binomial theorem to sum $j$:
\[
\sum_{j\ge0}\frac{(axq^k;q)_j}{(q)_j}(b/x)^j
=\frac{(abq^k;q)_\infty}{(b/x;q)_\infty}.
\]
The remaining sum is exactly~\eqref{mod:jac:rogers}.

The coefficient of $H_d$ in~\eqref{mod:jac:kerneldef} has generating
function
\begin{equation}\label{mod:jac:cgenerating}
\sum_{u,v\ge0}\frac{q^{u(u+1)/2+v}t^{u+2v}}{(q)_u(q)_v}
=\frac{(-qt;q)_\infty}{(qt^2;q)_\infty}
=\frac1{(qt,q^{1/2}t,-q^{1/2}t;q)_\infty}.
\end{equation}
Apply~\eqref{mod:jac:rogers} with $(a,b,c)=(q,q^{1/2},-q^{1/2})$. This gives
\[
\K(x;q)=\frac{(q^{3/2};q)_\infty}
{(qx,q/x,q^{1/2}x,q^{1/2}/x,-q^{1/2}x;q)_\infty}
\,{}_2\phi_1\!\left(\begin{matrix}qx,q^{1/2}x\\q^{3/2}\end{matrix};q,-q^{1/2}/x\right).
\]
The Bailey--Daum $q$-Kummer summation is
\begin{equation}\label{mod:jac:BD}
{}_2\phi_1\!\left(\begin{matrix}A,B\\Aq/B\end{matrix};q,-q/B\right)
=\frac{(-q;q)_\infty(Aq,Aq^2/B^2;q^2)_\infty}
{(-q/B,Aq/B;q)_\infty}.
\end{equation}
See DLMF~17.6.5~\cite{DLMF}. Substituting $A=qx$, $B=q^{1/2}x$
and cancelling products gives~\eqref{mod:jac:product}. All convergence conditions
hold in $|q|^{1/2}<|x|<|q|^{-1/2}$; the square root choice disappears
from the resulting product. Finally, extracting Laurent coefficients
in~\eqref{mod:jac:kerneldef} proves~\eqref{mod:jac:C}.
\end{proof}

\subsection{Cancellation of poles in the theta quotient}
The theta calculation works for both parities of the diagram.
In this and the next two subsections we allow any integer $L\ge7$
and set $M=2L-5$ and $\kappa=1-L/2$. In type $D_{2n}$ we take
$L=2n+3$, and in type $D_{2n+1}$ we will take $L=2n+4$.

Put $x=e^{2\pi iz}$ and use the convention
\[
\vartheta_4(z;2\tau)=\sum_{a\in\Z}(-1)^a q^{a^2}x^a
=(q^2;q^2)_\infty(qx,q/x;q^2)_\infty.
\]
Then~\eqref{mod:jac:product} says
\begin{equation}\label{mod:jac:meromorphic}
q^{5/24}\K(x;q)=
\frac{\eta(2\tau)^3}
{\eta(\tau)\vartheta_4(z;2\tau)\vartheta_4(2z;2\tau)}.
\end{equation}
This is a meromorphic Jacobi function of weight zero and index $-5/4$
relative to $\tau$, on a suitable congruence subgroup.

For an integer $1\le r<L/2$ define
\begin{align}
\Theta_{r,L}(z;\tau)
&=\sum_{a\in\Z}
 q^{(La+r-L/2)^2/(2L)}x^{La+r-L/2},\label{mod:jac:thetaL}\\
N_{r,L}(z;\tau)&=\Theta_{r,L}(z;\tau)-\Theta_{L-r,L}(z;\tau),\label{mod:jac:N}\\
\J_{r,L}(z;\tau)
&=\frac{\eta(2\tau)^3}{\eta(\tau)}
\frac{N_{r,L}(z;\tau)}
{\vartheta_4(z;2\tau)\vartheta_4(2z;2\tau)}.
\label{mod:jac:J}
\end{align}
All powers of $x$ here mean $e^{2\pi iz(\cdot)}$, so no branch choice
in $z$ is implicit.

\begin{lemma}\label{mod:jac:holomorphic}
For every integer $L\ge7$, $\J_{r,L}$ is holomorphic on
$\mathbb C\times\mathbb H$. Its weight is $1/2$ and its Jacobi index
relative to $\tau$ is $M/4$, where $M=2L-5$. Its elliptic laws are
\begin{equation}\label{mod:jac:elliptic}
\J_{r,L}(z+1;\tau)=(-1)^L\J_{r,L}(z;\tau),\quad
\J_{r,L}(z+2\tau;\tau)=-q^{-M}x^{-M}\J_{r,L}(z;\tau).
\end{equation}
Its modular law is understood on a sufficiently small congruence
subgroup preserving the rational theta characteristics.
\end{lemma}
\begin{proof}
The numerator is odd in $z$ and has the transformations
\begin{equation}\label{mod:jac:Ntransform}
N(-z)=-N(z),\quad N(z+1)=(-1)^LN(z),\quad
N(z+\tau)=q^{-L/2}x^{-L}N(z).
\end{equation}
These follow by reindexing the defining theta sums. They imply
\[
N(0)=N(\tau/2)=N((\tau+1)/2)=0.
\]
Indeed, translating $-\tau/2$ by $\tau$ gives multiplier $1$.
Translating $-(\tau+1)/2$ by $\tau+1$ gives two factors
$(-1)^L$, again with product $1$. In both cases oddness forces
the value to vanish.

Modulo $\Z+2\tau\Z$, the five simple zeros of the denominator in
\eqref{mod:jac:J} are
\begin{equation}\label{mod:jac:zeros}
\tau,\quad \tau/2,\quad(\tau+1)/2,\quad
3\tau/2,\quad(3\tau+1)/2.
\end{equation}
The two denominator factors have disjoint zero sets for every $\tau\in\mathbb H$.
Every point in~\eqref{mod:jac:zeros} is a zero of $N$ by~\eqref{mod:jac:Ntransform}.
Consequently every apparent pole is removable. Simplicity of the
denominator zeros also gives joint holomorphy in $(z,\tau)$.

The weight of~\eqref{mod:jac:J} is $1+1/2-1=1/2$. The numerator theta index
is $L/2$ and the denominator index is $1/4+1=5/4$, giving $M/4$.
Under $z\mapsto z+2\tau$, the numerator acquires $q^{-2L}x^{-2L}$,
while the denominator acquires $-q^{-5}x^{-5}$. This proves
\eqref{mod:jac:elliptic}; the horizontal law is immediate.
The modular assertion follows from the transformation laws of eta and
theta functions with rational characteristics.
\end{proof}

\subsection{Identification of the branching functions}
The horizontal law in \eqref{mod:jac:elliptic} gives Fourier
exponents in $\kappa+\Z$, half-integral for $L$ odd and integral
for $L$ even. For $s\in\kappa+\Z$ put
\begin{equation}\label{mod:jac:basis}
\vartheta^-_{s,M}(z;2\tau)
=\sum_{t\in\Z}(-1)^t q^{(s+Mt)^2/M}x^{s+Mt}.
\end{equation}
It has the same elliptic laws as~\eqref{mod:jac:elliptic}, and
$\vartheta^-_{s+M,M}=-\vartheta^-_{s,M}$.
Choose any $M$ consecutive representatives $s\in\kappa+\Z$ modulo $M$.
The elementary theta decomposition (cf.~\cite[Section~5]{EZ}) is
\begin{equation}\label{mod:jac:decomposition}
\J_{r,L}(z;\tau)=\sum_{s\bmod M}h_{r,s}(\tau)
 \vartheta^-_{s,M}(z;2\tau),\qquad
h_{r,s}=q^{-s^2/M}[x^s]\J_{r,L}.
\end{equation}
To see this directly, write $\J=\sum_{s\in\kappa+\Z}a_s x^s$.
Holomorphy in $z$ gives a globally convergent Fourier expansion.
The vertical elliptic law gives $a_{s+M}=-q^{M+2s}a_s$.
Iteration yields the terms in~\eqref{mod:jac:basis}, proving~\eqref{mod:jac:decomposition}.

\begin{proposition}\label{mod:jac:identify}
For $L=2n+3$ and $0\le j\le n$, the branch $\Phi_{n,j}$ is
the theta coefficient
\begin{equation}\label{mod:jac:identifyeq}
\Phi_{n,j}(\tau)=h_{j+1,\kappa}(\tau).
\end{equation}
\end{proposition}
\begin{proof}
Take $r=j+1$ and write $\delta_r=(r-L/2)^2/(2L)$ and
$w_a=q^{La(a-1)/2+ar}$. The calculation below applies
to either parity of $L$. Symmetry gives $K_{-b}=K_b$.
Extracting the coefficient $x^\kappa$ from $\K N_{r,L}$ gives
\begin{align*}
[x^\kappa]\K N_{r,L}
&=q^{\delta_r}\sum_{a\in\Z}w_a
 (K_{La+r-1}-K_{La+r+1-L})\\
&=q^{\delta_r}\sum_{a\in\Z}w_a
 (K_{La+r-1}-q^{La+r}K_{La+r+1})\\
&=q^{\delta_r}B_{n,j}.
\end{align*}
For the second equality reindex the second sum and use
$w_{a+1}=q^{La+r}w_a$. The last equality follows from~\eqref{mod:jac:B}
and~\eqref{mod:jac:kerneldef}. All extractions are legitimate in the common
annulus about $|x|=1$; theta Gaussian decay makes the image sums normally
convergent there.
By~\eqref{mod:jac:meromorphic} and~\eqref{mod:jac:decomposition},
\[
h_{r,\kappa}=q^{5/24+\delta_r-\kappa^2/M}B_{n,j}.
\]
The exact arithmetic identity
\begin{equation}\label{mod:jac:normalidentity}
\frac5{24}+\frac{(j+1-L/2)^2}{2L}
-\frac{(1-L/2)^2}{M}=-\beta_n-h_j
\end{equation}
proves the proposition.
\end{proof}

\subsection{A finite theta quotient formula and modularity}
\label{mod:sec:branchmod}
The theta coefficient can be extracted by a finite Fourier transform.
Set
\begin{equation}\label{mod:jac:torsiondata}
z_\ell=\frac{2\ell+1}{2M}\quad(0\le\ell<M),\qquad
\theta_{\kappa,M}(\tau)=\sum_{t\in\Z}q^{(\kappa+Mt)^2/M}.
\end{equation}
For either parity of $L$ we obtain
\begin{equation}\label{mod:jac:torsion}
\begin{aligned}
h_{j+1,\kappa}(\tau)
={}&\frac{\eta(2\tau)^3}{M\eta(\tau)\theta_{\kappa,M}(\tau)}\\
&\times\sum_{\ell=0}^{M-1}e^{-2\pi i\kappa z_\ell}
\frac{\Theta_{j+1,L}(z_\ell;\tau)-\Theta_{L-j-1,L}(z_\ell;\tau)}
{\vartheta_4(z_\ell;2\tau)\vartheta_4(2z_\ell;2\tau)}.
\end{aligned}
\end{equation}
In particular, the left side equals $\Phi_{n,j}$ when $L=2n+3$.
\begin{proof}[Proof of formula~\eqref{mod:jac:torsion} and Theorem~\ref{mod:jac:main}]
Apply the discrete Fourier projector to~\eqref{mod:jac:decomposition}:
\[
\frac1M\sum_{\ell=0}^{M-1}e^{-2\pi i\kappa z_\ell}\J_{r,L}(z_\ell;\tau)
=h_{r,\kappa}(\tau)\theta_{\kappa,M}(\tau).
\]
Indeed, for each Fourier charge $s$ the sum vanishes unless
$s-\kappa\in M\Z$. For $s=\kappa+Mt$, the torsion phase is
$(-1)^t$, cancelling the $(-1)^t$ in~\eqref{mod:jac:basis}.
The denominator never vanishes on $\mathbb H$. Indeed the $z_\ell$
are real, so \eqref{mod:jac:zeros} excludes the two $\vartheta_4$
zeros. Jacobi's triple product gives
\[
 \theta_{\kappa,M}=q^{\kappa^2/M}
 (q^{2M},-q^{M+2\kappa},-q^{M-2\kappa};q^{2M})_\infty,
\]
with $M>2|\kappa|$. Inserting \eqref{mod:jac:J} therefore proves
\eqref{mod:jac:torsion} and holomorphy on $\mathbb H$.

At the rational points $z_\ell$ all the theta factors are unary
theta constants with rational characteristics and rational scale.
The eta factors have the same form by Euler's pentagonal number
identity. On a common principal congruence subgroup they transform
with the same weight $1/2$ multiplier \cite{Schoeneberg}. Each
summand of \eqref{mod:jac:torsion} has four such factors in the
numerator and four in the denominator, so has weight zero and
trivial multiplier. At every cusp the transformation formulas give
Puiseux series, and the quotients have at most finite-order poles.
Together with \eqref{mod:jac:identifyeq} this proves
Theorem~\ref{mod:jac:main}.
\end{proof}

\subsection{The harmonic theta seed functions}
\label{mod:sec:seedtheta}
Put $L=2n+3$, $d_n=n(2n-1)$, and
\[
 a^0=(1,3,\ldots,2n-1),\qquad
 \Delta(y)=\prod_{i<k}(y_k-y_i).
\]
For $0\le j\le n$, let $a^{(j)}$ be the increasing list obtained
from $(1,3,\ldots,2n+1)$ by deleting $2(n-j)+1$. Define
\begin{equation}\label{mod:seed:Tj}
 T_{n,j}(q)=\frac1{(q)_\infty^{d_n}}
 \sum_{u\in\mathbb Z^n}(-1)^{\sum_i u_i}
 \frac{\Delta((2Lu+a^{(j)})^2)}{\Delta((a^0)^2)}
 q^{\frac12\sum_i(Lu_i^2+a_i^{(j)}u_i)}.
\end{equation}
Squares of vectors in $\Delta$ are coordinatewise squares. Set
\[
 \gamma_n=\frac{n(2n-1)}{12(2n+3)},\qquad
 h_j=\frac{j(2n+1-j)}{2(2n+3)},\qquad
 \Sigma_{n,j}=q^{h_j-\gamma_n}T_{n,j}.
\]
Completing squares gives
\begin{equation}\label{mod:seed:normalized}
 \Sigma_{n,j}(\tau)=
 \frac{\displaystyle\sum_{u\in\mathbb Z^n}(-1)^{\sum_i u_i}
   \Delta((2Lu+a^{(j)})^2)
   q^{\|2Lu+a^{(j)}\|^2/(8L)}}
 {\Delta((a^0)^2)\eta(\tau)^{d_n}}.
\end{equation}
Indeed,
$\|a^{(j)}\|^2-\|a^0\|^2=4j(2n+1-j)$ and
$\|a^0\|^2/(8L)=d_n/24-\gamma_n$.

\begin{proposition}\label{mod:seed:modular}
Every $\Sigma_{n,j}$ is a weight-zero modular function on a
congruence subgroup, holomorphic on $\mathbb H$ and meromorphic
at the cusps.
\end{proposition}
\begin{proof}
The polynomial $\Delta(v^2)$ is the Weyl discriminant of type
$D_n$, of degree $n(n-1)$. It is harmonic: its Laplacian is
Weyl alternating of degree two less, whereas every alternating
polynomial is divisible by the discriminant. This argument applies
also to $D_2=A_1\times A_1$.
The harmonic theta transformation formula therefore gives weight
$n/2+n(n-1)=d_n/2$ for the numerator of
\eqref{mod:seed:normalized}; see~\cite{Schoeneberg}.
Splitting the lattice sum according to the parity of $u$ expresses
the sign and rational shift using finitely many lattice cosets.
Thus its multiplier, relative to the weight-$d_n/2$ factor $\eta^{d_n}$,
is trivial on a sufficiently small congruence subgroup. This proves
modularity of weight zero on a congruence subgroup. Gaussian convergence gives
holomorphy of the numerator on $\mathbb H$, and $\eta$ has no zeros
there. The same transformation formulas give Fourier expansions
with exponents bounded below at every cusp; the quotient is
therefore meromorphic there.
\end{proof}

It remains to identify $F_j$ with $T_{n,j}$, where $F_j$ is the
natural seed in \eqref{mod:lin:natural}. The vacuum identity
$F_0=T_{n,0}$ is Warnaar--Zudilin's Theorem~1.2~\cite{WZ}.
The argument below evaluates all the remaining seeds uniformly.

\subsection{A family of exact Hall--Littlewood insertions}
For an alphabet $X$ define
\[
O_b(X)=\sum_{m\ge0}\frac{q^m}{(q)_m}Q'_{(2^m,1^b)}(X;q),
\qquad O_b=O_b(1^N).
\]
The normalization is $Q'_\lambda=\sum_\mu K_{\mu\lambda}(q)s_\mu$;
see~\cite[Chapter~III]{Macdonald}.
\begin{lemma}\label{mod:seed:HLnahm}
For every $b\ge0$ and $N\ge2$,
\begin{equation}\label{mod:seed:Ob}
O_b=q^{\binom b2}\A_N(q^b,q^{-b},1^{N-2}).
\end{equation}
\end{lemma}
\begin{proof}
Use the one-variable skew formula of Lascoux, as stated in
\cite[(4.3)]{WZ}, along a chain from $(2^m,1^b)$ to the empty partition.
Parametrize the intermediate partitions by
$\mu^{(i)}=(2^{B_i},1^{k_i})$, with $k_0=b$, $k_N=0$, and
\[
 B_0=m,\qquad B_N=0,\qquad
 r_i=B_{i-1}-B_i+k_{i-1}\quad(1\le i\le N).
\]
Containment of consecutive partitions is equivalent to
$r_i\ge\max(k_{i-1},k_i)$. Conversely, these inequalities recover
a chain by solving backwards from $B_N=0$. Thus for fixed $r_i$,
the internal indices range independently over
$0\le k_i\le\min(r_i,r_{i+1})$. The $i$th skew factor at $1$ is
\[
q^{\binom{r_i-k_i}{2}+\binom{r_i-k_{i-1}}2}
\gb{r_i}{k_i}\frac{(q)_{B_{i-1}}}
{(q)_{B_i}(q)_{r_i-k_{i-1}}}.
\]
The factors $(q)_{B_i}$ telescope against $(q)_m$, and
$m=\sum_i r_i-b-\sum_{i=1}^{N-1}k_i$.
For each internal $k_i$ apply \eqref{arc:eq:durfee} with
$(r,s)=(r_i,r_{i+1})$, multiplied by $(q)_r q^{-rs}$, in the form
\[
\sum_{k=0}^{\min(r,s)}\frac{q^{k(k-r-s)}}{(q)_{s-k}}
\gb rk=\frac{q^{-rs}}{(q)_s}.
\]
The result is
\[
O_b=q^{\binom b2}\sum_{r_1\ge b,\ r_2,\ldots,r_N\ge0}
\frac{q^{Q_N(r)-br_1}}{(q)_{r_1-b}\prod_{i=2}^N(q)_{r_i}}.
\]
Replacing $r_1$ by $r_1+b$ proves \eqref{mod:seed:Ob}.
\end{proof}

\subsection{The insertion identity for shifted Nahm sums}
\label{mod:ins:sub}
In this subsection we again allow $d=2n$ or $2n+1$, with
$N=d-1$ and $L=d+3$. Use $O_b=O_b(1^N)$, the seeds
\eqref{mod:lin:natural} and the coefficient functionals
\eqref{mod:fin:S} for this rank. Set
\[
 G_m(a)=G_m^{(a)}(\varnothing)=\A_N(q^a,q^{-m},1^{N-2}),\qquad
 \mathcal S(f)=\sum_{j=0}^n\Sop_1^{(j)}(f)F_j .
\]
\begin{theorem}\label{mod:ins:theorem}
For $0\le b\le n$ one has
\begin{equation}\label{mod:ins:main}
 O_b=\sum_{k=0}^{\lfloor b/2\rfloor}
 q^{-k}\left(\gb bk-\gb b{k-1}\right)F_{b-2k}.
\end{equation}
\end{theorem}
\begin{proof}
The first coordinates in \eqref{mod:ref:columns} and
\eqref{mod:ref:solution} give
\begin{align}
 q^{m(m-1)}G_m(0)&=\mathcal S(P_{m,m}),\label{mod:ins:base0}\\
 q^{(m-1)^2}G_m(1)&=\mathcal S(P_{m-1,m})\qquad(m\ge1).
 \label{mod:ins:base1}
\end{align}
For $0\le a\le m$ we claim that
\begin{equation}\label{mod:ins:general}
 q^{E(m,a)}G_m(a)=\mathcal S(P_{m-a,m}),\qquad
 E(m,a)=m(m-1)-am+\tfrac12a(a+1).
\end{equation}
The cases $a=0,1$ are the preceding identities. For $a\ge2$
apply \eqref{mod:shift} at the first vertex to get
\[
 G_m(a)=q^{1-a}\bigl(G_{m-1}(a-2)-G_{m-1}(a-1)\bigr).
\]
After multiplication by $q^{E(m,a)}$, induction on $a$ gives
$\mathcal S(P_{m-a+1,m-1}-q^{m-a}P_{m-a,m-1})$,
which is \eqref{mod:ins:general} by \eqref{mod:fin:P1}.

Now set $m=a=b$. Since $E(b,b)=\binom b2$, Lemma~\ref{mod:seed:HLnahm}
gives
\begin{equation}\label{mod:ins:allb}
 O_b=\mathcal S(H_b)\qquad(b\ge0).
\end{equation}
For $b\le n$ the indices with nonzero translation in
\eqref{mod:fin:S} have absolute value at least $L-j-2\ge n+1$.
Only the zero translation contributes. The possible labels are
$j=b-2k$ with $0\le k\le\lfloor b/2\rfloor$, and
\[
 \Sop_1^{(b-2k)}(H_b)=
 \gb bk-q^{b-2k+1}\gb b{k-1}
 =q^{-k}\left(\gb bk-\gb b{k-1}\right).
\]
The last equality follows by bringing the two expressions to the
common denominator $(q)_k(q)_{b-k+1}$. This proves \eqref{mod:ins:main}.
\end{proof}

We return to $N=2n-1$, $L=2n+3$ and $d_n=n(2n-1)$.

\subsection{Hall--Littlewood insertions and Weyl alternants}
We use the two alphabets
\[
 x=(x_1,\ldots,x_{n-1},1),\qquad
 X=(x_1,x_1^{-1},\ldots,x_{n-1},x_{n-1}^{-1},1).
\]
Put
\[
\Pi(X)=\prod_i(qX_i^2;q)_\infty\prod_{i<j}(qX_iX_j;q)_\infty,
\quad
\Delta_B(z)=\prod_i(1-z_i)\prod_{i<j}(z_i-z_j)(z_iz_j-1).
\]
For $u\in\mathbb Z^n$ write $|u|=\sum_i u_i$ (a signed sum), and set $Y_i=x_iq^{u_i}$. Put
\[
W_n(u;x)=(-1)^{\sum_i u_i}q^{L\|u\|^2/2-(n-1/2)|u|}
\prod_i x_i^{Lu_i}\frac{\Delta_B(-Y)}{\Delta_B(-x)}.
\]
\begin{proposition}\label{mod:seed:kernel}
For generic paired variables, with removable limits understood,
\begin{equation}\label{mod:seed:kernelEq}
\Pi(X)\sum_{b\ge0}\frac{t^b}{(q)_b}O_b(X)
=\sum_{u\in\Z^n}W_n(u;x)
\frac{\prod_{i=1}^n(-tY_i,-t/Y_i;q)_\infty}{(-t;q)_\infty}.
\end{equation}
\end{proposition}
\begin{proof}
Apply Bartlett--Warnaar \cite[Theorem 5.2, (5.6b)]{BW} with $m=1$,
parameter $b_{\rm BW}=-q/t$, and $c_{\rm BW}\to\infty$.
The Hall--Littlewood side is
$\sum_{a,b\ge0}q^a t^b Q'_{(2^a,1^b)}(X)/((q)_a(q)_b)$.
Relative to the limit where both parameters tend to infinity, each
coordinate of the bilateral side acquires
\[
\frac{(-tq^{-u_i}/x_i;q)_{u_i}}{(-tx_i;q)_{u_i}}.
\]
The prefactor contributes $\prod_{X_i\in X}(-tX_i;q)_\infty$.
For a reciprocal pair these combine into
\[(-tx_iq^{u_i},-tq^{-u_i}/x_i;q)_\infty.\]
The unpaired variable $1$ contributes the additional denominator
$(-t;q)_\infty$. This proves \eqref{mod:seed:kernelEq}.
Coefficient extraction at any fixed degree is justified by normal
convergence of the Gaussian bilateral series after the finite
coefficient is taken; its additional growth is at most exponential in
$\sum|u_i|$. The same argument gives the confluent limits used below.
\end{proof}

Use a virtual alphabet $\mathsf X=Y_1+Y_1^{-1}+\cdots+Y_n+Y_n^{-1}-1$,
meaning $p_k[\mathsf X]=\sum_i(Y_i^k+Y_i^{-k})-1$.
Euler's identity gives
\begin{equation}\label{mod:seed:Qcol}
(q)_b[t^b]\frac{\prod_i(-tY_i,-t/Y_i;q)_\infty}{(-t;q)_\infty}
=Q'_{(1^b)}[\mathsf X;q].
\end{equation}
All dependence on the insertion degree is now finite.

For a partition $\lambda$ with length at most $n$, let
\begin{equation}\label{mod:seed:psi}
\psi_\lambda(Y)=
\frac{\det(Y_i^{\lambda_j+n-j+1/2}+Y_i^{-\lambda_j-n+j-1/2})}
{\det(Y_i^{n-j+1/2}+Y_i^{-n+j-1/2})}.
\end{equation}
These are Weyl alternant quotients. For the argument here we use
their purely symmetric function description as universal symplectic
characters evaluated at $\mathsf X$. In particular, with $h_k=h_k[\mathsf X]$,
$h_0=1$ and $h_k=0$ for $k<0$, their Jacobi--Trudi determinant is
\begin{equation}\label{mod:seed:JT}
\psi_\lambda=\det(M_{ij})_{1\le i,j\le\ell(\lambda)},\quad
M_{i1}=h_{\lambda_i-i+1},\quad
M_{ij}=h_{\lambda_i-i+j}+h_{\lambda_i-i-j+2}\ (j>1).
\end{equation}

Here is a direct verification of \eqref{mod:seed:JT}. Work first at
generic nonzero $Y_i$ with all $Y_i^{\pm1}$ distinct, and put
\[
 P(s)=\prod_{i=1}^n(s-Y_i)(s-Y_i^{-1}),\qquad
 c_s=\frac{(s-1)s^{2n-2}}{P'(s)}
 \quad(s\in\{Y_i,Y_i^{-1}\}_{i=1}^n).
\]
Partial fractions of
$H(t)=(1-t)/\prod_i(1-tY_i)(1-t/Y_i)$ give
$h_k=\sum_s c_s s^k$ for $k\ge0$. Its expansion at infinity
shows that the same formula is zero for $2-2n\le k<0$,
so it is valid for every subscript in the Jacobi--Trudi matrix
padded to size $n$. Reciprocity of $P$ gives
$c_{s^{-1}}=s^{1-2n}c_s$.
Pairing the two reciprocal roots therefore factors that matrix as
\[
 \big(Y_a^{\lambda_i+n-i+1/2}
       +Y_a^{-\lambda_i-n+i-1/2}\big)_{i,a}
 \operatorname{diag}(c_{Y_a}Y_a^{-n+1/2})\,B,
\]
where $B_{a1}=1$ and
$B_{ak}=Y_a^{k-1}+Y_a^{-(k-1)}$ for $k>1$.
For the empty partition the Jacobi--Trudi determinant is $1$.
Dividing the two factorizations thus proves the Weyl quotient
\eqref{mod:seed:psi}. Polynomial continuation proves the identity
at all removable specializations.

For $0\le b\le n$, use the universal expansion below and then
specialize to $\mathsf X$:
\begin{equation}\label{mod:seed:cbl}
Q'_{(1^b)}[\mathsf X;q]=\sum_{|\lambda|\le b}c_{b,\lambda}(q)\psi_\lambda(Y).
\end{equation}
The expansion is triangular by degree, since the top homogeneous
part of the universal determinant \eqref{mod:seed:JT} is
$s_\lambda$. Its coefficients are determined below in
Lemma~\ref{mod:new:cauchy}. Only $|\lambda|\equiv b\pmod 2$ occurs.

\subsubsection*{Affine straightening and its normalization}
Define $\mathcal L_n[P]$ by the confluent specialization
\[
 \Pi(X)^{-1}\sum_uW_n(u;x)P(Y),\qquad
 x_1,\ldots,x_{n-1}\longrightarrow1.
\]
Proposition~\ref{mod:seed:kernel} says
\begin{equation}\label{mod:seed:LOb}
O_b=\mathcal L_n\bigl[Q'_{(1^b)}[\mathsf X;q]\bigr].
\end{equation}

We make the theta calculation explicit. Put
$\rho_j=n-j+\tfrac12$, $r_j=\lambda_j+\rho_j$, and
\[
 D_0(x)=\det(x_i^{\rho_j}+x_i^{-\rho_j})_{i,j=1}^n,\qquad
 \theta_r(x)=\sum_{u\in\mathbb Z}(-1)^u
 q^{(Lu+r)^2/(2L)}x^{Lu+r}.
\]
The finite Weyl denominator identity is
\[
 \Delta_B(-x)=(-1)^{\binom n2}
 \left(\prod_i x_i^{n-1/2}\right)D_0(x).
\]
Consequently, multiplying $W_n(u;x)$ by $\psi_\lambda(Y)$
cancels the Weyl denominator and the linear exponent in $u$.
Multilinearity of the determinant and completion of squares give
\begin{equation}\label{mod:seed:beforelimit}
 \sum_{u\in\mathbb Z^n}W_n(u;x)\psi_\lambda(Y)
 =\frac{q^{-\|r\|^2/(2L)}}{D_0(x)}
 \det\big(\theta_{r_j}(x_i)+\theta_{-r_j}(x_i)\big)_{i,j=1}^n.
\end{equation}
Indeed, in each entry the two terms before completing squares are
$\sum_u(-1)^u q^{Lu^2/2\pm r_j u}x_i^{Lu\pm r_j}$.
In the limit $x_i=e^{z_i}\to1$, both numerator and denominator
are alternants in $z_i^2$. Their first $n$ even Taylor
coefficients give
\[
 \frac{\det\big(\sum_u(-1)^u(Lu+r_j)^{2k}
               q^{(Lu+r_j)^2/(2L)}\big)_{0\le k<n,\,1\le j\le n}}
      {\det(\rho_j^{2k})_{0\le k<n,\,1\le j\le n}}.
\]
All factors $2/(2k)!$ cancel. Expanding the remaining determinant,
using $\Pi(1^{2n-1})=(q)_\infty^{d_n}$, and writing $a_j=2r_j$
therefore yields
\begin{equation}\label{mod:seed:generaltheta}
 \mathcal L_n[\psi_\lambda]
 =\frac{1}{(q)_\infty^{d_n}}
 \sum_{u\in\mathbb Z^n}(-1)^{\sum_i u_i}
 \frac{\Delta((2Lu+a)^2)}{\Delta((2\rho)^2)}
 q^{(\|2Lu+a\|^2-\|a\|^2)/(8L)}.
\end{equation}
The vectors $a$ and $2\rho$ are both in decreasing order;
reversing both leaves the quotient unchanged. Normal convergence
of the Gaussian sums, also after any fixed number of derivatives,
justifies the confluence, including the prescribed coordinate
$x_n=1$.
This proves the following explicit straightening rule.
Reduce each $a_i$ modulo $2L$, with a minus sign for each period;
replace a residue larger than $L$ by $2L-a_i$ with another minus sign.
A residue $L$ gives zero. Repeated resulting residues also give zero.
Otherwise sort in decreasing order, including the permutation sign.
For $b\le n$, the resulting $n$ distinct residues form the list
$a^{(j)}$, up to reversal, for a unique $j$. If the total sign is
$\epsilon$ and the reduced vector is $\widetilde a$, then
\begin{equation}\label{mod:seed:straighten}
\mathcal L_n[\psi_\lambda]=
\epsilon q^{(\|\widetilde a\|^2-\|a\|^2)/(8L)}T_{n,j}.
\end{equation}
The exponent is an integer. This rule follows directly from
$\theta_{a+2L}=-\theta_a$, $\theta_{-a}=\theta_a$, and
$\theta_L=0$, including their even elliptic derivatives, where
$\theta_a=\sum_u(-1)^uq^{(2Lu+a)^2/(8L)}$.
The factor in \eqref{mod:seed:straighten} is essential: omitting it gives an
incorrect insertion identity from degree three onward.

\subsection{A determinant specialization that realizes the reflections}
We now prove the finite symmetric function identity required to
evaluate every insertion. All symmetric functions in this subsection
are first regarded as elements of the universal ring $\Lambda$ over
$\mathbb Q$. Write $\operatorname{sp}_\lambda$ for the Jacobi--Trudi
determinant in \eqref{mod:seed:JT}, with the abstract complete symmetric
functions $h_k$ in place of $h_k[\mathsf X]$.
The determinant can be padded with zero parts without changing its
value: the additional bottom block is upper triangular with diagonal
entries $1$ and lower-left block zero.

Let $z$ be an indeterminate, set $x=z+z^{-1}$, and define a ring
homomorphism $\rho:\Lambda\longrightarrow\mathbb Q[z,z^{-1}]$ by
\begin{equation}\label{mod:new:rho}
 \sum_{k\ge0}\rho(h_k)t^k
 =(1-t^2)(1+zt)(1+z^{-1}t)
 =1+xt-xt^3-t^4.
\end{equation}
Thus $\rho(h_0)=1$, $\rho(h_1)=x$, $\rho(h_2)=0$,
$\rho(h_3)=-x$, $\rho(h_4)=-1$, and all other
$\rho(h_k)$, including those with $k<0$, are zero. In particular,
\begin{equation}\label{mod:new:rowanti}
 \rho(h_{4-k})=-\rho(h_k)\qquad(k\in\mathbb Z).
\end{equation}
Let
\[
 X_j(z)=z^j+z^{j-2}+\cdots+z^{-j}\quad(j\ge0).
\]
These form a basis of the symmetric Laurent polynomials.

\begin{lemma}\label{mod:new:fold}
Let $|\lambda|\le b\le n$, pad $\lambda$ to length $n$, and put
$a_i=2(\lambda_i+n-i)+1$. Perform the straightening of
\eqref{mod:seed:straighten}. If it is singular, then
$\rho(\operatorname{sp}_\lambda)=0$. Otherwise let $j$ and
$\epsilon$ be its final column label and sign. Then
\begin{equation}\label{mod:new:foldpair}
 \rho(\operatorname{sp}_\lambda)=\epsilon X_j(z),\qquad
 \mathcal L_n[\psi_\lambda]
 =\epsilon q^{(j-|\lambda|)/2}T_{n,j}.
\end{equation}
In particular, $0\le j\le|\lambda|$ and
$j\equiv|\lambda|\pmod2$ whenever the result is nonzero.
\end{lemma}
\begin{proof}
Set $\alpha_i=\lambda_i-i$, so that
$a_i=2n+1+2\alpha_i$. The $i$th row of the specialized
Jacobi--Trudi matrix is the row $R_{\alpha_i}$ with
\[
 R_a(1)=\rho(h_{a+1}),\qquad
 R_a(k)=\rho(h_{a+k})+\rho(h_{a-k+2})\quad(2\le k\le n).
\]
Equation~\eqref{mod:new:rowanti} gives the exact row identities
\begin{equation}\label{mod:new:reflection}
 R_{2-a}=-R_a,\qquad R_1=0.
\end{equation}
There is no period reduction in the stated degree range:
$1\le a_i\le4n-1<2L$. Thus $a_i=L$ is exactly $\alpha_i=1$,
and reflection $a_i\mapsto2L-a_i$ is exactly
$\alpha_i\mapsto2-\alpha_i$. Both operations have precisely the
sign or zero in \eqref{mod:new:reflection}. Coincident reflected
indices give coincident determinant rows and hence zero.

If no zero occurs, reflect every $\alpha_i>1$ and sort the resulting
indices in decreasing order, keeping the row permutation sign.
They are $n$ distinct elements of $\{-n,-n+1,\ldots,0\}$:
the original indices are at least $-n$, and a reflected one is
at least $3-n$ because $\lambda_i\le b\le n$.
There is consequently a unique omitted index $-j$.
The ordered list is the list $\mu_i-i$ for $\mu=(1^j)$.
This is the same $j$ and the same sign as in theta straightening.
Now
\[
 \operatorname{sp}_{(1^j)}=e_j-e_{j-2},\qquad
 \sum_{k\ge0}\rho(e_k)t^k
 =\frac1{(1-t^2)(1-zt)(1-z^{-1}t)}.
\]
The second identity follows from $E(t)H(-t)=1$.
Therefore $\rho(\operatorname{sp}_{(1^j)})=X_j$, proving the
first identity in \eqref{mod:new:foldpair}.

For the exponent, each reflected $\alpha_i>1$ changes the sum of
the indices by $-2(\alpha_i-1)$. Since the original and final sums
are $|\lambda|-n(n+1)/2$ and $j-n(n+1)/2$, respectively,
\[
 |\lambda|-j=2\sum_{\alpha_i>1}(\alpha_i-1).
\]
On the theta side the same reflection contributes
\[
 \frac{(2L-a_i)^2-a_i^2}{8L}
 =\frac{L-a_i}{2}=1-\alpha_i.
\]
Summing gives $(j-|\lambda|)/2$, which proves the second identity
and the assertions about the range and parity of $j$.
\end{proof}

\subsection{The dual Cauchy identity and the uniform bosonic insertion}
For completeness we derive the Cauchy identity needed in the argument.
It is an identity in completed symmetric function rings; completion
is by total degree in the second alphabet.

\begin{lemma}\label{mod:new:cauchy}
For alphabets $X,Y$,
\begin{equation}\label{mod:new:dualcauchy}
 \sum_\lambda\operatorname{sp}_\lambda(X)s_{\lambda'}(Y)
 =\prod_{i\le k}(1-y_i y_k)\prod_i E_X(y_i),
 \qquad E_X(t)=\sum_{a\ge0}e_a(X)t^a.
\end{equation}
Consequently, if
$Q'_{(1^b)}(X;q)=\sum_\lambda c_{b,\lambda}(q)
\operatorname{sp}_\lambda(X)$ and
\begin{equation}\label{mod:new:Dprod}
 D(t)=\prod_{0\le i\le k}(1-t^2q^{i+k}),
\end{equation}
then
\begin{equation}\label{mod:new:cgenerating}
 \sum_{b\ge0}\frac{c_{b,\lambda}(q)t^b}{(q)_b}
 =\frac{t^{|\lambda|}s_{\lambda'}(1,q,q^2,\ldots)}{D(t)}.
\end{equation}
In particular, $c_{b,\lambda}=0$ unless $|\lambda|\le b$ and
$b-|\lambda|$ is even.
\end{lemma}
\begin{proof}
For $Y=(y_1,\ldots,y_m)$, the elementary determinant identity
\[
 \det\big(y_i^{m-1},\,
     y_i^{m-2}+y_i^m,\ldots,1+y_i^{2m-2}\big)_{i=1}^m
 =\prod_{i<k}(y_i-y_k)(1-y_i y_k)
\]
follows either by its zeros and leading term or by the Weyl
denominator determinant. Multiply each row by
$H_X(y_i)=\sum_{a\ge0}h_a(X)y_i^a$ and apply Cauchy--Binet.
The coefficient of the alternant with decreasing exponents
$\lambda_j+m-j$ is the determinant with first column
$h_{\lambda_i-i+1}$ and subsequent entries
$h_{\lambda_i-i+j}+h_{\lambda_i-i-j+2}$.
After dividing by $\prod_{i<k}(y_i-y_k)$, this proves
\[
 \sum_\lambda\operatorname{sp}_\lambda(X)s_\lambda(Y)
 =\prod_{i<k}(1-y_i y_k)\prod_i H_X(y_i).
\]
It stabilizes as $m\to\infty$. Apply the involution
$\omega(p_r)=(-1)^{r-1}p_r$ in the $Y$ alphabet. It sends
$s_\lambda$ to $s_{\lambda'}$ and the Cauchy kernel to
$\prod_i E_X(y_i)$. Moreover,
\[
 \log\prod_{i<k}(1-y_i y_k)
 =-\frac12\sum_{r\ge1}\frac{p_r(Y)^2-p_{2r}(Y)}r
\]
is sent to the logarithm of $\prod_{i\le k}(1-y_i y_k)$.
This proves \eqref{mod:new:dualcauchy}.

The column Hall--Littlewood generating identity is
\begin{equation}\label{mod:new:columnGF}
 \sum_{b\ge0}\frac{Q'_{(1^b)}(X;q)t^b}{(q)_b}
 =\prod_{i\ge0}E_X(tq^i).
\end{equation}
For example, it follows from
$Q'_{(1^b)}=(q)_b e_b[X/(1-q)]$; this is also the column case
of the modified Hall--Littlewood definition
\cite[Chapter~III]{Macdonald}.
Specialize $Y=(t,tq,tq^2,\ldots)$ in
\eqref{mod:new:dualcauchy}, and compare with
\eqref{mod:new:columnGF}. This proves
\eqref{mod:new:cgenerating}. The parity assertion follows because
$D(t)^{-1}$ contains only even powers of $t$.
All statements can be read coefficientwise for $|q|<1$; the
principal specializations of the Schur functions are convergent
rational functions of $q$. Thus no unrestricted rearrangement of
formal bilateral $q$-series is involved.
\end{proof}

\begin{theorem}\label{mod:new:bosonic}
For every $n\ge2$ and $0\le b\le n$,
\begin{equation}\label{mod:new:ObT}
 O_b=\sum_{k=0}^{\lfloor b/2\rfloor}C_{b,k}(q)T_{n,b-2k},
 \qquad
 C_{b,k}(q)=q^{-k}\left(\gb bk-\gb b{k-1}\right).
\end{equation}
Equivalently,
\[
 C_{b,k}(q)=
 \frac{(q)_b(1-q^{b-2k+1})}{(q)_k(q)_{b-k+1}}.
\]
\end{theorem}
\begin{proof}
Apply $\rho$ to the $X$ alphabet in \eqref{mod:new:dualcauchy}.
Since $\rho(E_X(s))=((1-s^2)(1-zs)(1-z^{-1}s))^{-1}$,
we obtain
\[
 \sum_\lambda s^{|\lambda|}
 s_{\lambda'}(1,q,q^2,\ldots)\rho(\operatorname{sp}_\lambda)
 =\frac{D(s)}{(s^2;q^2)_\infty(sz,s/z;q)_\infty}.
\]
Substitute $s=tq^{-1/2}$ and divide by $D(t)$.
The only extra product cancels exactly, because
\begin{equation}\label{mod:new:cancel}
 \frac{D(tq^{-1/2})}{D(t)}=(t^2/q;q^2)_\infty.
\end{equation}
To verify this, the multiplicity of $1-t^2q^a$ in $D(t)$ is
$\lfloor a/2\rfloor+1$ for $a\ge0$. The quotient has one factor
at exponent $-1$, one at every positive odd exponent, and none at
the nonnegative even exponents. This proves \eqref{mod:new:cancel}.
Using \eqref{mod:new:cgenerating}, the result is
\begin{align}
 &\sum_{b\ge0}\frac{t^b}{(q)_b}
 \sum_\lambda c_{b,\lambda}(q)q^{-|\lambda|/2}
               \rho(\operatorname{sp}_\lambda)\notag\\
 &\hspace{22mm}
 =\frac1{(tq^{-1/2}z,tq^{-1/2}/z;q)_\infty}
 =\sum_{b\ge0}\frac{t^bq^{-b/2}}{(q)_b}H_b(z),
 \label{mod:new:master}
\end{align}
where $H_b(z)=\sum_{a=0}^b\gb ba z^{b-2a}$.
The last equality is Euler's $q$-binomial theorem in the two factors.
Comparing coefficients of $t^b$ gives an identity of symmetric
Laurent polynomials.

For the fixed degree $b\le n$, define a linear map on their basis by
\[
 X_j(z)\longmapsto q^{j/2}T_{n,j}\qquad(0\le j\le b).
\]
Lemma~\ref{mod:new:fold} shows that the image of the inner sum on
the left of \eqref{mod:new:master} is
\[
 \sum_\lambda c_{b,\lambda}(q)\mathcal L_n[\psi_\lambda]
 =\mathcal L_n[Q'_{(1^b)}[\mathsf X;q]]=O_b,
\]
where the last equality is \eqref{mod:seed:LOb}.
On the right use the elementary triangular expansion
\begin{equation}\label{mod:new:HermiteX}
 H_b(z)=\sum_{k=0}^{\lfloor b/2\rfloor}
 \left(\gb bk-\gb b{k-1}\right)X_{b-2k}(z).
\end{equation}
It follows by telescoping the coefficient of each Laurent monomial.
The factor $q^{-b/2}$, followed by the displayed linear map,
changes each coefficient to
$q^{-k}(\gb bk-\gb b{k-1})$. This is exactly
\eqref{mod:new:ObT}. All square roots of $q$ cancel.
\end{proof}

\subsection{Evaluation of every seed and completion of modularity}
\label{mod:sec:seedcompletion}
\begin{theorem}\label{mod:seed:all}
For every $n\ge2$ and every $0\le j\le n$,
\begin{equation}\label{mod:seed:allidentity}
 F_j(q)=T_{n,j}(q).
\end{equation}
Thus \eqref{mod:seed:normalized} evaluates every normalized seed.
\end{theorem}
\begin{proof}
The Nahm insertion theorem \eqref{mod:ins:main} and the independently
proved bosonic insertion \eqref{mod:new:ObT} have the same
coefficients $C_{b,k}(q)$. Their difference is
\[
 E_b=-\sum_{k=1}^{\lfloor b/2\rfloor}C_{b,k}(q)E_{b-2k},
 \qquad E_b=F_b-T_{n,b},
\]
because $C_{b,0}=1$. The cases $b=0,1$ give $E_0=E_1=0$.
Induction, separately on even and odd $b$, gives $E_b=0$ through
$b=n$. 
\end{proof}

\begin{proof}[Proof of Theorem~\ref{mod:main}]
The exact reduction proved above is
$H_{D_{2n}}=\sum_{j=0}^nF_jB_{n,j}$.
Since
\[
 \gamma_n+\beta_n
 =\frac{n(2n-1)}{12(2n+3)}
  +\frac{5n(2n-1)}{12(4n+1)(2n+3)}
 =s_n,
\]
Theorem~\ref{mod:seed:all} and the branching normalization yield
\eqref{mod:mainfactor}. Each factor in that finite sum is a
weight-zero congruence modular function, by
Proposition~\ref{mod:seed:modular} and
Theorem~\ref{mod:jac:main}. A common principal congruence subgroup
lies in their finitely many congruence subgroups. Their sums and
products remain holomorphic on $\mathbb H$ and meromorphic at the
cusps, proving the theorem.
\end{proof}

\section{Coset realizations for type \texorpdfstring{$D_{2r}$}{D2r}}
\label{sec:realizations}
Throughout this section $r\ge2$ and the diagram is $D_{2r}$.
For a parity-graded module $X$ over a conformal vertex superalgebra
$V$, use normalized traces; recall
\[
 \ch_VX=\operatorname{tr}_Xq^{L_0-c_V/24},\qquad
 \operatorname{sch}_VX=\operatorname{tr}_X(-1)^pq^{L_0-c_V/24},
 \qquad\operatorname{sch}_V(\Pi X)=-\operatorname{sch}_VX.
\]

\subsection{Affine seeds and fixed-charge modules}
Set $\mathcal S_r=L_1(\mathfrak{osp}(1|2r))$ and
$\mathcal A_r=L_r(\mathfrak{osp}(1|2))$.
Choose orthogonal coordinates $\epsilon_i^2=1/2$, put
$\omega_0=0$, $\omega_j=\epsilon_1+\cdots+\epsilon_j$, and let
$S_{r,j}=L_1(\mathfrak{osp}(1|2r);\omega_j)$ have even highest vector.
The Sugawara parameters are
\begin{equation}\label{real:seed:charges}
 c_{\mathcal S_r}=\frac{2r(2r-1)}{2r+3}=24\gamma_r,
 \qquad h(S_{r,j})=\frac{j(2r+1-j)}{2(2r+3)}=h_j.
\end{equation}

\begin{proposition}\label{real:seed}
The normalized seeds are
\begin{equation}\label{real:seed:identity}
 \operatorname{sch}_{\mathcal S_r}S_{r,j}
       =\Sigma_{r,j}=q^{h_j-\gamma_r}F_j(q).
\end{equation}
\end{proposition}
\begin{proof}
Put $L=2r+3$, $d=r(2r-1)$, and use $a^{(j)}$ from
\eqref{mod:seed:Tj}. These are the reversed coordinates of
$2(\omega_j+\rho)$, where
$\rho=\sum_i(r-i+1/2)\epsilon_i$. Specializing the affine
Weyl supercharacter formula \cite{KW,CG} at the finite Cartan
variables equal to one gives
\[
 \operatorname{sch}S_{r,j}
 =\frac{q^{h_j-\gamma_r}}{(q)_\infty^d}
   \sum_{u\in\Z^r}(-1)^{\sum u_i}
    \frac{\Delta((2Lu+a^{(j)})^2)}{\Delta((a^{(0)})^2)}
    q^{\frac12\sum_i(Lu_i^2+a_i^{(j)}u_i)}.
\]
The ratio of the finite factors for the long even and odd roots
is $\prod_i(1+e^{-\epsilon_i})$, which is nonzero at the identity.
The factors for $\varepsilon_i\pm\varepsilon_k$ give the displayed
discriminant. Thus the right side is $q^{h_j-\gamma_r}T_{r,j}$.
Theorem~\ref{mod:seed:all} identifies $T_{r,j}=F_j$.
\end{proof}

Let $\alpha^2=2$. Normalize the Cartan current of $\mathcal A_r$
by $H(z)H(w)\sim2r(z-w)^{-2}$, with odd and even root charges
$\pm1$ and $\pm2$, respectively. Define
\begin{align}
 \mathcal E_r&=\mathcal A_r\otimes V_{\Z\alpha},\qquad
 J=H+\alpha/2,\qquad M=4r+1,
 &J(z)J(w)&\sim\frac{M/2}{(z-w)^2},\label{real:J}\\
 \mathcal C_r&=\operatorname{Com}(\mathcal H_J,\mathcal E_r),
 &\omega_{\mathcal C_r}&=\omega_{\mathcal E_r}
                         -M^{-1}J_{-1}^2\one.\label{real:coset}
\end{align}
The lattice and Heisenberg central charges cancel, so
\begin{equation}\label{real:coset:c}
 c_{\mathcal C_r}=\frac{2r}{2r+3}.
\end{equation}
The coset has nonzero odd part: if $u^+$ is an odd current of
charge one, then $u^+_{-1}\one\otimes e^{-\alpha}$ is an odd
vector in $\mathcal C_r$ of conformal weight two.

Let $A_{r,\ell}$ be the integrable $\mathcal A_r$-module with
even highest vector of $H_0$-charge $\ell$, $0\le\ell\le r$.
Its finite top has dimension $2\ell+1$ and
\begin{equation}\label{real:rankone:h}
 h(A_{r,\ell})=\frac{\ell(\ell+1)}{2(2r+3)}.
\end{equation}
For $\varepsilon\in\{0,1/2\}$ and $s\in\Z+\varepsilon$, set
\begin{equation}\label{real:D}
 \mathcal D^\varepsilon_{r;\ell,s}
 =\{v\in A_{r,\ell}\otimes V_{\Z\alpha+\varepsilon\alpha}:
        J_0v=sv,\ J_av=0\ (a>0)\}.
\end{equation}
These are $\mathcal C_r$-modules with the inherited parity.
The Fock decomposition and its normalization are
\begin{align}
 A_{r,\ell}\otimes V_{\Z\alpha+\varepsilon\alpha}
  &\cong\bigoplus_{s\in\Z+\varepsilon}
     \mathcal F_s^J\otimes\mathcal D^\varepsilon_{r;\ell,s},
     \label{real:Fock:decomposition}\\
 \ch\mathcal F_s^J&=q^{s^2/M}/\eta(\tau).
     \label{real:Fock}
\end{align}
The finite decomposition below proves these assertions and
positive energy. In particular $\mathcal D^0_{r;0,0}=\mathcal C_r$.
The modules selected by the Nahm sum are
\begin{equation}\label{real:B}
 \kappa=-r-\tfrac12,\qquad
 \mathcal B_{r,j}=\Pi^j\mathcal D^{1/2}_{r;r-j,\kappa}.
\end{equation}

\subsection{Finite parafermion--lattice decompositions}
Let $K_r=K(\mathfrak{sl}_2,r)$ and
$\mathcal V_r=\Vir_{r+2,2r+3}$, with minimal model notation as in
\eqref{intro:Vir-data}.
The conformal decomposition of \cite[Sections~2--3]{CFK} is
\begin{equation}\label{real:CFK}
 A_{r,\ell}\cong\bigoplus_{a=0}^r
 L_r(\mathfrak{sl}_2;a\omega_1)
       \otimes \Vir_{r+2,2r+3}^{a+1,2\ell+1},
\end{equation}
where summand $a$ has parity $a-\ell$ modulo two. For the Cartan
lattice vector $\beta=H$, $\beta^2=2r$, the standard decomposition
\cite{DR,ALY} is
\begin{equation}\label{real:parafermion}
 L_r(\mathfrak{sl}_2;a\omega_1)
 \cong\bigoplus_{\substack{m\bmod2r\\m\equiv a\ (2)}}
 K_{a,m}\otimes V_{\Z\beta+m\beta/(2r)}.
\end{equation}
Thus $K_{a,m+2r}=K_{a,m}$ and
$K_{a,m}\cong K_{r-a,m+r}$. Put
\begin{equation}\label{real:lambda}
 \lambda=\beta-2r\alpha,\qquad
 (\lambda,J)=0,\qquad\lambda^2=2rM.
\end{equation}

\begin{proposition}\label{real:finite}
There is a conformal inclusion
\begin{equation}\label{real:base}
 \mathcal U_r:=K_r\otimes\mathcal V_r\otimes V_{\Z\lambda}
       \subset\mathcal C_r.
\end{equation}
For $\delta_{m,s}=m/(2r)-2s/M$,
\begin{equation}\label{real:finite:modules}
 \mathcal D^\varepsilon_{r;\ell,s}\big|_{\mathcal U_r}
 \cong\bigoplus_{a=0}^r\ 
       \bigoplus_{\substack{m\bmod2r\\m\equiv a\ (2)}}
 K_{a,m}\otimes \Vir_{r+2,2r+3}^{a+1,2\ell+1}
             \otimes V_{\Z\lambda+\delta_{m,s}\lambda}.
\end{equation}
The summand indexed by $a,m$ has parity $a-\ell$. These modules
have conformal weights bounded below and finite-dimensional graded
pieces.
\end{proposition}
\begin{proof}
Insert \eqref{real:parafermion} in \eqref{real:CFK}.
For actual Cartan charge $t=m+2ru$, the total charge condition
fixes the second lattice momentum as $(s-t)\alpha$. Orthogonal
decomposition gives
\[
 \frac{t}{2r}\beta+(s-t)\alpha
 =\frac{2s}{M}J+(u+\delta_{m,s})\lambda.
\]
The first component supplies $\mathcal F_s^J$; summing over
$u\in\Z$ gives the lattice module in \eqref{real:finite:modules}.
Its shift is in the dual lattice since
$(\delta_{m,s}\lambda,\lambda)=Mm-4rs\in\Z$.
The parity follows from \eqref{real:CFK}. All summands are ordinary
positive-energy modules. Taking $\varepsilon=\ell=s=0$ and the
vacuum constituents proves the conformal inclusion; the conformal
vectors agree by the same orthogonal decomposition.
\end{proof}

The parafermion coset of \cite[Section~4]{CFK} is
$\mathcal P_r=\operatorname{Com}(\mathcal H_H,\mathcal A_r)$,
of central charge $-3/(2r+3)$. Formula
\eqref{real:finite:modules} also exhibits $\mathcal C_r$ as a
finite extension of $\mathcal P_r\otimes V_{\Z\lambda}$.

\subsection{The branching supercharacters}
Use the theta functions of \eqref{mod:jac:N}--\eqref{mod:jac:J},
and put
\[
 \vartheta_1(z;2\tau)
 =-i\sum_{k\in\Z}(-1)^kq^{(k+1/2)^2}x^{k+1/2},\qquad
 \chi^{\mathrm{osp}}_{r,\ell}
 =\operatorname{tr}_{A_{r,\ell}}x^{H_0}q^{L_0-c_{\mathcal A_r}/24}.
\]
For $L=2r+3$, the Weyl character formula and quintuple product
denominator identity \cite{CFK,FMW} give
\begin{equation}\label{real:Jacobi:identity}
 \chi^{\mathrm{osp}}_{r,\ell}
       =\frac{N_{r+1-\ell,L}}{N_{1,3}},\qquad
 \mathcal J_{r+1-\ell,L}
       =-i\vartheta_1(z;2\tau)\chi^{\mathrm{osp}}_{r,\ell}.
\end{equation}
Explicitly,
$N_{1,3}=-i\vartheta_1\eta(\tau)
\vartheta_4(z;2\tau)\vartheta_4(2z;2\tau)/\eta(2\tau)^3$.
The leading quotient is
$q^{h(A_{r,\ell})-c_{\mathcal A_r}/24}\sum_{t=-\ell}^{\ell}x^t$,
fixing the ordinary character convention and the sign.

\begin{proposition}\label{real:branch}
For $s\in\Z+1/2$,
\begin{equation}\label{real:allcharges}
 q^{-s^2/M}[x^s]\mathcal J_{r+1-\ell,L}
 =(-1)^{s+1/2-\ell}\operatorname{sch}_{\mathcal C_r}
          \mathcal D^{1/2}_{r;\ell,s}.
\end{equation}
In particular
\begin{equation}\label{real:branch:identity}
 \Phi_{r,j}=\operatorname{sch}_{\mathcal C_r}\mathcal B_{r,j}.
\end{equation}
\end{proposition}
\begin{proof}
On $V_{\Z\alpha+\alpha/2}$ insert the operator acting trivially
on oscillators and by $-(-1)^k$ on $e^{(k+1/2)\alpha}$.
Its trace is $-i\vartheta_1/\eta$, so the tensor product trace
is $\mathcal J_{r+1-\ell,L}/\eta$ by
\eqref{real:Jacobi:identity}. A vector of affine charge $t$ has
parity $\ell-t$; at total charge $s$ one has $k=s-t-1/2$ and
\[
 -(-1)^k=(-1)^{s+1/2-\ell}(-1)^{\ell-t}.
\]
Extracting $x^s$ and removing the Fock factor
$q^{s^2/M}/\eta$ proves \eqref{real:allcharges}.
For $s=\kappa$ and $\ell=r-j$ the sign is $(-1)^j$.
Proposition~\ref{mod:jac:identify} and \eqref{real:B} give
\eqref{real:branch:identity}.
\end{proof}

\begin{proof}[Proof of Theorem~\ref{real:main}]
Apply Proposition~\ref{real:seed}, Proposition~\ref{real:branch},
and \eqref{mod:mainfactor}; supercharacters multiply on tensor
products and add on finite direct sums. Proposition~\ref{real:finite}
gives a lower bound on the grading and finite-dimensional graded
pieces. The central charge is the sum
of \eqref{real:seed:charges} and \eqref{real:coset:c}.
\end{proof}
The coset vacuum is $\mathcal D^0_{r;0,0}$, whereas the Nahm
branches have charge $-r-1/2$ in the shifted lattice sector.
The first nonzero supertrace degree in the total realization is
\begin{equation}\label{real:visibledegree}
 \frac{c_{\mathcal S_r\otimes\mathcal C_r}}{24}-s_r
 =\frac{r(1-r)}{2(2r+3)(4r+1)}.
\end{equation}
This identifies the conformal normalization of the module
supercharacter; no vertex algebra extension structure on
$\mathcal M_r$ is asserted.

\section{Modularity and coset realizations for type \texorpdfstring{$D_{2r+1}$}{D2r+1}}
\label{sec:odd-modularity}
For $D_{2r+1}$, deleting a short leaf leaves $A_{2r}$. The
upper boundary of the finite recurrence changes, and the seeds
evaluate to ordinary level-one $\mathfrak{sp}_{2r}$ characters.
We specialize the recurrence and theta formula of
Section~\ref{sec:modularity}, evaluate the seeds on an even path,
and identify the branches with the coset module supercharacters of
Theorem~\ref{odd:coset:main}.

Throughout this section set
\begin{equation}\label{odd:parameters}
 N=2r,\qquad \ell=2r-1,\qquad L=2r+4,\qquad
 M=2L-5=4r+3,\qquad \kappa=1-L/2=-r-1.
\end{equation}
Define
\begin{equation}\label{odd:normalizations}
 \gamma_r=\frac{r(2r+1)}{24(r+2)},\qquad
 \beta_r=\frac{5r(2r+1)}{24(r+2)(4r+3)},\qquad
 h_j=\frac{j(2r+2-j)}{4(r+2)}\quad(0\le j\le r).
\end{equation}
Here $24\gamma_r$ is the Sugawara central charge of
$L_1(\mathfrak{sp}_{2r})$, and $h_j$ is the conformal weight of
its module of highest weight $\omega_j$, with $\omega_0=0$.

\begin{theorem}\label{odd:main}
For every $r\ge2$, the function
\begin{equation}\label{odd:modularity}
 q^{-\delta_{2r+1}}H_{D_{2r+1}}(q),\qquad
 \delta_{2r+1}=\frac{r(2r+1)}{6(4r+3)},
\end{equation}
is a weight-zero modular function for a congruence subgroup,
holomorphic on $\mathbb H$ and meromorphic at its cusps. More
precisely, there are explicitly evaluated modular functions
$\Phi^{\mathrm{o}}_{r,j}$ such that
\begin{equation}\label{odd:factorization}
 q^{-\delta_{2r+1}}H_{D_{2r+1}}(q)
 =\sum_{j=0}^r
 \ch L_1(\mathfrak{sp}_{2r};\omega_j)(\tau)
 \Phi^{\mathrm{o}}_{r,j}(\tau).
\end{equation}
The characters in this formula include their usual $q^{-c/24}$
normalization. The branches are given by
\eqref{odd:branches} and \eqref{odd:branch-normal}, or equivalently
by \eqref{mod:jac:torsion} with $L=2r+4$ and \eqref{odd:torsion}.
\end{theorem}

\subsection{The finite reduction in odd rank}
Deleting a short leaf gives
\begin{equation}\label{odd:leaf}
 H_{D_{2r+1}}(q)=\sum_{m\ge0}\frac{q^{m^2}}{(q)_m}U_m,
 \qquad U_m=\A_{2r}(1,q^{-m},1^{2r-2}).
\end{equation}
In Theorem~\ref{mod:fin:main} take $d=2r+1$ and $n=r$.
For clarity, the polynomial whose coefficients give the seeds is
\[
 v_1(x)=\sum_{S\in\mathcal I} A_S(x)
       \A_{2r}(q,q^{-1},q^{\mathbf1_S}),
\]
with $S\subseteq\{1,\ldots,2r-2\}$ and $A_S$ as in
\eqref{mod:qd:seedweights}. Thus
\begin{equation}\label{odd:seeds}
 F_0=U_0,\qquad
 F_j=\bigl([x^{j-1}]-[x^{2r+1-j}]\bigr)v_1(x)
 \quad(1\le j\le r).
\end{equation}
The reflected coefficient at the middle position is zero:
$(Rf)_r=f_r-f_r=0$. This agrees with the upper boundary
$\Sop_{r+2}^{(j)}=0$ because $L=2r+4$. Hence the same calculation
gives $U_m=\sum_{j=0}^r p_{m,j}F_j$ with
\begin{equation}\label{odd:finiteformula}
 q^{m(m-1)}p_{m,j}
 =\sum_{a\in\Z}q^{La(a-1)/2+a(j+1)}E_{m,j+La}.
\end{equation}

\subsection{The branching functions in odd rank}
Define $b_{r,j}=\sum_{m\ge0}q^{m^2}p_{m,j}/(q)_m$. Summing
\eqref{odd:finiteformula}, exactly as in the proof of
Theorem~\ref{mod:fin:branch}, gives
\begin{equation}\label{odd:branches}
 \begin{aligned}
 b_{r,j}(q)=\sum_{a\ge0}\big[&
 q^{La(a-1)/2+a(j+1)}\C_{j+La}(q)\\
 &-q^{La(a+1)/2-a(j+1)}\C_{L-2-j+La}(q)\big],
 \qquad H_{D_{2r+1}}=\sum_{j=0}^rF_jb_{r,j}.
 \end{aligned}
\end{equation}
The universal functions $\C_j=K_j-q^{j+1}K_{j+2}$ and their
product kernel are exactly those of Theorem~\ref{mod:jac:kernelproduct}.
No new infinite product identity is required. The formal and analytic
convergence estimates in the proof of Theorem~\ref{mod:fin:branch}
apply unchanged, since $j\le r<L-2$.
Set
\begin{equation}\label{odd:branch-normal}
 \Phi^{\mathrm{o}}_{r,j}(\tau)=q^{-\beta_r-h_j}b_{r,j}(q).
\end{equation}

\subsection{Modularity of the odd-rank branching functions}
\begin{proposition}\label{odd:branch-modular}
Each function \eqref{odd:branch-normal} is a weight-zero
congruence modular function, holomorphic on $\mathbb H$ and
meromorphic at the cusps.
\end{proposition}
\begin{proof}
Here $L=2r+4$ and $\kappa=-r-1$ is integral. By
Lemma~\ref{mod:jac:holomorphic} and \eqref{mod:jac:decomposition},
the Fourier charges are integers and
\begin{equation}\label{odd:theta-decomposition}
 \J_{j+1,L}(z;\tau)=\sum_{s\bmod M}h_{j+1,s}(\tau)
                              \vartheta^-_{s,M}(z;2\tau),\qquad
 h_{j+1,s}=q^{-s^2/M}[x^s]\J_{j+1,L}.
\end{equation}
Using \eqref{odd:finiteformula} in the coefficient calculation of
Proposition~\ref{mod:jac:identify} gives
\begin{equation}\label{odd:torsion}
 h_{j+1,\kappa}
 =q^{5/24+(j+1-L/2)^2/(2L)-\kappa^2/M}b_{r,j}
 =q^{-\beta_r-h_j}b_{r,j}=\Phi^{\mathrm o}_{r,j}.
\end{equation}
The second equality follows by substituting
\eqref{odd:parameters}--\eqref{odd:normalizations}. The result now
follows from the finite theta formula \eqref{mod:jac:torsion}
and its proof, valid for either parity of $L$.
\end{proof}

\subsection{Hall--Littlewood insertions on the even path}
For $N=2r$ put $O_b=O_b(1^{2r})$ as in
Lemma~\ref{mod:seed:HLnahm}. Theorem~\ref{mod:ins:theorem} applies
to the odd-rank diagram with the seeds \eqref{odd:seeds}. Thus
\begin{equation}\label{odd:fermionic}
 q^{\binom b2}\A_{2r}(q^b,q^{-b},1^{2r-2})
 =O_b=\sum_{k=0}^{\lfloor b/2\rfloor}C_{b,k}(q)F_{b-2k}
 \qquad(0\le b\le r),
\end{equation}
where $C_{b,k}$ is the coefficient in \eqref{mod:new:ObT}.
We now compute $O_b$ on a paired alphabet with no unpaired
variable. The resulting Weyl alternant is of symplectic type.

\subsection{The paired Hall--Littlewood kernel and its Weyl alternant}
Let $x=(x_1,\ldots,x_r)$ and
$X=(x_1,x_1^{-1},\ldots,x_r,x_r^{-1})$. Put
\[
 \Pi(X)=\prod_i(qX_i^2;q)_\infty\prod_{i<j}(qX_iX_j;q)_\infty,
 \qquad
 \Delta_C(x)=\prod_i(1-x_i^2)
               \prod_{i<j}(x_i-x_j)(x_ix_j-1).
\]
For $u\in\mathbb Z^r$, set $Y_i=x_iq^{u_i}$ and define
\begin{equation}\label{odd:W}
 W_r(u;x)=q^{L\|u\|^2/2-r\sum_i u_i}
          \prod_i x_i^{Lu_i}\frac{\Delta_C(Y)}{\Delta_C(x)}.
\end{equation}
\begin{lemma}\label{odd:HLkernel}
For generic paired variables, with removable limits understood,
\begin{equation}\label{odd:kernel}
 \Pi(X)\sum_{b\ge0}\frac{t^b}{(q)_b}O_b(X)
 =\sum_{u\in\mathbb Z^r}W_r(u;x)
       \prod_{i=1}^r(-tY_i,-t/Y_i;q)_\infty.
\end{equation}
\end{lemma}
\begin{proof}
Apply Bartlett--Warnaar \cite[Theorem~5.2, (5.6a)]{BW} with
$m=1$, $b_{\rm BW}=-q/t$ and $c_{\rm BW}\to\infty$.
Their equation (5.7) makes the partition side
$\sum_{a,b\ge0}q^at^bQ'_{(2^a,1^b)}(X)/((q)_a(q)_b)$.
In the double infinite parameter limit the bilateral summand is
\eqref{odd:W}: its power of $q$ is
$(r+2)\|u\|^2-r\sum u_i$, and its power of $x_i$ is $Lu_i$.
Keeping $b_{\rm BW}=-q/t$ multiplies each coordinate by
\[
 \frac{(-tq^{-u_i}/x_i;q)_{u_i}}{(-tx_i;q)_{u_i}}.
\]
The prefactor contributes
$\prod_i(-tx_i,-t/x_i;q)_\infty$, which combines with these
ratios to give the product on the right of \eqref{odd:kernel}.
There is no unpaired variable and hence no additional factor
$(-t;q)_\infty^{-1}$.

The identity may first be used in the convergence region of the
bilateral summation and then continued. After extracting a fixed
power of $t$, the extra factor grows at most exponentially in
$\sum|u_i|$. Gaussian convergence justifies extraction, the
finite derivatives below, and their confluent limits.
\end{proof}

Let $\operatorname{sp}_\lambda(Y)$ be the finite symplectic character,
equivalently the universal Jacobi--Trudi expression
\eqref{mod:seed:JT} evaluated in the actual alphabet $Y^{\pm}$.
Define $\mathcal L_r^C[P]$ as the confluent limit $x_i\to1$ of
$\Pi(X)^{-1}\sum_uW_r(u;x)P(Y)$. The column generating
identity \eqref{mod:new:columnGF} and \eqref{odd:kernel} give
\begin{equation}\label{odd:LOb}
 O_b=\mathcal L_r^C[Q'_{(1^b)}(Y^{\pm};q)].
\end{equation}

Here the Weyl alternant has integer exponents. Put
$\rho=(r,r-1,\ldots,1)$ and
$a_i=\lambda_i+r-i+1$. The Weyl formula gives
\[
 \operatorname{sp}_\lambda(Y)
 =\frac{\det(Y_i^{a_j}-Y_i^{-a_j})}
        {\det(Y_i^{\rho_j}-Y_i^{-\rho_j})}.
\]
For $\theta_a(x)=\sum_{v\in\mathbb Z}q^{(Lv+a)^2/(2L)}x^{Lv+a}$,
cancellation of the Weyl denominator in \eqref{odd:W} gives
\begin{equation}\label{odd:alternant}
 \sum_uW_r(u;x)\operatorname{sp}_\lambda(Y)
 =q^{-\|a\|^2/(2L)}
   \frac{\det(\theta_{a_j}(x_i)-\theta_{-a_j}(x_i))}
        {\det(x_i^{\rho_j}-x_i^{-\rho_j})}.
\end{equation}
Indeed $\Delta_C(x)$ is a constant sign times
$\prod_i x_i^r\det(x_i^{\rho_j}-x_i^{-\rho_j})$;
its monomial cancels the linear power of $q$ in \eqref{odd:W}.
Confluence now uses the first $r$ \emph{odd} Taylor coefficients.
For
\[
 d=r(2r+1),\qquad
 \Xi(v)=\prod_i v_i\prod_{i<j}(v_i^2-v_j^2),
\]
we obtain the explicit formula
\begin{equation}\label{odd:theta-seed-general}
 \mathcal L_r^C[\operatorname{sp}_\lambda]
 =\frac1{(q)_\infty^d}
   \sum_{u\in\mathbb Z^r}
   \frac{\Xi(Lu+a)}{\Xi(\rho)}
   q^{(\|Lu+a\|^2-\|a\|^2)/(2L)}.
\end{equation}
All factorials from the odd Taylor coefficients cancel between
the two determinants. Also $\Pi(1^{2r})=(q)_\infty^d$.

For $0\le j\le r$ let
\begin{equation}\label{odd:T}
 a^{(j)}=\rho+(\underbrace{1,\ldots,1}_{j},0^{r-j}),\qquad
 T_{r,j}^C=\mathcal L_r^C[\operatorname{sp}_{(1^j)}].
\end{equation}
The affine type $C$ Weyl--Kac formula identifies
\eqref{odd:theta-seed-general} at $a=a^{(j)}$ as the
homogeneously graded level-one character. With the conformal
normalization this says
\begin{equation}\label{odd:affine}
 q^{h_j-\gamma_r}T_{r,j}^C
 =\ch L_1(\mathfrak{sp}_{2r};\omega_j).
\end{equation}
This also follows directly by comparing the level-one specialization
of \cite[Section~2, type $C_n^{(1)}$]{BW}: the translation period
is $2(r+2)=L$, the finite shifted weight is $a^{(j)}$, and
the denominator has exponent $d=\dim\mathfrak{sp}_{2r}$.
In particular its leading multiplicity is
$\Xi(a^{(j)})/\Xi(\rho)=\dim V_{\omega_j}$. The normalizations
are checked independently by
\[
 h_j=\frac{\|a^{(j)}\|^2-\|\rho\|^2}{2L},\qquad
 \gamma_r=\frac d{24}-\frac{\|\rho\|^2}{2L}.
\]

\subsection{Uniform seed evaluation and completion of the proof}
\begin{lemma}\label{odd:fold}
If $|\lambda|\le r$, affine straightening of
\eqref{odd:theta-seed-general} either gives zero or gives a
unique label $0\le j\le|\lambda|$ and a sign $\epsilon$ such that
\begin{equation}\label{odd:foldpair}
 \rho_{\rm sym}(\operatorname{sp}_\lambda)=\epsilon X_j(z),\qquad
 \mathcal L_r^C[\operatorname{sp}_\lambda]
       =\epsilon q^{(j-|\lambda|)/2}T_{r,j}^C.
\end{equation}
Here $\rho_{\rm sym}$ is the symmetric function specialization
\eqref{mod:new:rho}, and $X_j=z^j+z^{j-2}+\cdots+z^{-j}$.
In the zero case its first expression is also zero.
\end{lemma}
\begin{proof}
Write $\alpha_i=\lambda_i-i$, so $a_i=r+1+\alpha_i$.
For this degree range $1\le a_i\le2r<L$; no translation
by a full period is needed. In \eqref{odd:alternant} a column
at $a=L/2=r+2$ vanishes, and replacing $a$ by $L-a$ changes
its sign. Thus on the indices $\alpha_i$ the operations are
exactly annihilation at $\alpha=1$ and
$\alpha\mapsto2-\alpha$ with a minus sign.
These are precisely the determinant row operations
$R_1=0$ and $R_{2-\alpha}=-R_\alpha$ proved in
\eqref{mod:new:reflection}. Coincident resulting indices
annihilate both determinants.

Otherwise the reflected, ordered indices are $r$ distinct
elements of $\{-r,\ldots,0\}$, with a single omitted element
$-j$. They are the indices for $(1^j)$, with the same sorting
sign on both sides. The calculation
$\rho_{\rm sym}(\operatorname{sp}_{(1^j)})=X_j$ in
Lemma~\ref{mod:new:fold} therefore proves the first identity.
For each reflected $\alpha_i>1$, the change of theta exponent is
\[
 \frac{(L-a_i)^2-a_i^2}{2L}=L/2-a_i=1-\alpha_i.
\]
The sum of the index changes gives
$|\lambda|-j=2\sum_{\alpha_i>1}(\alpha_i-1)$.
This proves the second identity and its parity assertion.
\end{proof}

\begin{proposition}\label{odd:seed-evaluation}
For every $r\ge2$ and $0\le j\le r$,
\begin{equation}\label{odd:seed-identity}
 F_j=T_{r,j}^C,\qquad
 q^{h_j-\gamma_r}F_j=\ch L_1(\mathfrak{sp}_{2r};\omega_j).
\end{equation}
\end{proposition}
\begin{proof}
The dual Cauchy argument of Lemma~\ref{mod:new:cauchy} is an
identity in the universal symmetric function ring. Thus its
coefficients $c_{b,\lambda}$ in
$Q'_{(1^b)}=\sum_\lambda c_{b,\lambda}\operatorname{sp}_\lambda$
are unchanged here. Equation~\eqref{mod:new:master}, compared
coefficientwise in $t$, says
\[
 \sum_\lambda c_{b,\lambda}(q)q^{-|\lambda|/2}
          \rho_{\rm sym}(\operatorname{sp}_\lambda)
 =q^{-b/2}H_b(z).
\]
For $b\le r$, apply the linear map
$X_j\mapsto q^{j/2}T_{r,j}^C$.
Lemma~\ref{odd:fold} and \eqref{odd:LOb} identify the left side
as $O_b$. The expansion \eqref{mod:new:HermiteX} identifies the
right side as
\begin{equation}\label{odd:bosonic}
 O_b=\sum_{k=0}^{\lfloor b/2\rfloor}C_{b,k}(q)T_{r,b-2k}^C.
\end{equation}

Subtract \eqref{odd:bosonic} from \eqref{odd:fermionic}.
Since $C_{b,0}=1$, the differences $E_b=F_b-T_{r,b}^C$ obey
\[
 E_b=-\sum_{k=1}^{\lfloor b/2\rfloor}C_{b,k}(q)E_{b-2k}.
\]
The equations for $b=0,1$ give $E_0=E_1=0$, and induction
gives every $E_b=0$ through $b=r$. Equation~\eqref{odd:affine}
then proves the character statement.
\end{proof}

\begin{proof}[Proof of Theorem~\ref{odd:main}]
Insert Proposition~\ref{odd:seed-evaluation} and
\eqref{odd:branch-normal} into the exact reduction
\eqref{odd:branches}. The arithmetic identity
\[
 \gamma_r+\beta_r
 =\frac{r(2r+1)}{24(r+2)}
   \left(1+\frac5{4r+3}\right)
 =\frac{r(2r+1)}{6(4r+3)}
\]
gives \eqref{odd:factorization}.
Each branch is modular by Proposition~\ref{odd:branch-modular}.
The normalized seed is a level-one integrable affine character;
its congruence modularity also follows from its explicit theta
alternant \eqref{odd:theta-seed-general} divided by $\eta^d$,
as in Proposition~\ref{mod:seed:modular} (see also
\cite{KW,DLN}). All these factors are holomorphic on $\mathbb H$
and meromorphic at the cusps. Choose a common principal congruence
subgroup for their finitely many multipliers. The finite sum of
their products has the same properties.
\end{proof}

\subsection{Diagonal Heisenberg cosets and the odd-rank branching modules}
\label{odd:sec:coset}
The theta numerator at $L=2r+4$ is an affine
$\mathfrak{sl}_2$ Weyl numerator. Multiplying the universal kernel
by its denominator gives a difference of two lattice theta series.
Extracting the prescribed charge proves
Theorem~\ref{odd:coset:main}.

Throughout this subsection, $M=4r+3$ and $\kappa=-r-1$ as in
\eqref{odd:parameters}. The vector $\beta$ denotes the new lattice
vector of square length six. We write $\alpha$ for the Cartan
lattice vector of $L_r(\mathfrak{sl}_2)$, so that $H=\alpha$,
$\alpha^2=2r$, and $(\alpha,\beta)=0$.

\paragraph{The coset and its fixed-charge modules.}
The two currents are orthogonal, hence
\begin{equation}\label{odd:coset:JJ}
 J_r(z)J_r(w)\sim\frac{M/2}{(z-w)^2},\qquad
 \omega_{\mathcal H_{J_r}}=\frac1M(J_r)_{-1}^2\one.
\end{equation}
We equip $\mathcal D_r$ with the difference of the ambient conformal
vector and $\omega_{\mathcal H_{J_r}}$. Consequently
\begin{equation}\label{odd:coset:c}
 c_{\mathcal D_r}=\frac{3r}{r+2}+1-1=\frac{3r}{r+2}.
\end{equation}
All ambient fields are even, so this is an ordinary vertex algebra.
Both lattice shifts $\pm\beta/3$ lie in $(\Z\beta)^*$, and therefore
the tensor products in \eqref{odd:coset:Fock:intro} are ordinary
modules for the ambient algebra. More explicitly, define
\begin{equation}\label{odd:coset:highest}
 \mathcal M^\varepsilon_{r;\ell,s}
 =\{v:(J_r)_0v=sv,\ (J_r)_av=0\ (a>0)\}
 \subset L_r(\mathfrak{sl}_2;\ell\omega_1)
             \otimes V_{\Z\beta+\varepsilon\beta/3}.
\end{equation}
Every mode of the commutant preserves this space. Its conformal
grading is the ambient grading minus $s^2/M$.

To justify the Fock decomposition and positivity directly, recall
the parafermion decomposition \cite[Section~2]{ALY} (also
\eqref{real:parafermion}) in the present lattice notation:
\begin{equation}\label{odd:coset:para}
 L_r(\mathfrak{sl}_2;\ell\omega_1)
 \cong\bigoplus_{\substack{m\bmod 2r\\m\equiv\ell\ (2)}}
 K_{\ell,m}\otimes V_{\Z\alpha+m\alpha/(2r)}.
\end{equation}
Here $K_r=K(\mathfrak{sl}_2,r)$, $K_{\ell,m+2r}=K_{\ell,m}$,
and $K_{\ell,m}\cong K_{r-\ell,m+r}$. The tensor product of the
two rank-one lattice oscillator spaces splits orthogonally into
the $J_r$ direction and the direction
\begin{equation}\label{odd:coset:gamma}
 \gamma=3\alpha-2r\beta,\qquad
 (\gamma,J_r)=0,\qquad \gamma^2=6rM.
\end{equation}

\begin{proposition}\label{odd:coset:finite}
There is a conformal inclusion
$K_r\otimes V_{\Z\gamma}\subset\mathcal D_r$, and
\begin{equation}\label{odd:coset:extension}
 \mathcal D_r\big|_{K_r\otimes V_{\Z\gamma}}
 \cong\bigoplus_{t=0}^{r-1}
       K_{0,6t}\otimes V_{\Z\gamma+t\gamma/r}.
\end{equation}
For $\varepsilon\in\{+1,-1\}$ and $s\in\Z$, choose any integer
$a_0$ satisfying $a_0\equiv s-\ell-\varepsilon\pmod2$, and set
\begin{equation}\label{odd:coset:lambda}
 m_0=s-3a_0-\varepsilon,\qquad
 \lambda_0=\frac{3s-M(3a_0+\varepsilon)}{6rM}\gamma.
\end{equation}
Then
\begin{equation}\label{odd:coset:finite:modules}
 \mathcal M^\varepsilon_{r;\ell,s}
       \big|_{K_r\otimes V_{\Z\gamma}}
 \cong\bigoplus_{t=0}^{r-1}
 K_{\ell,m_0-6t}\otimes
 V_{\Z\gamma+\lambda_0-t\gamma/r}.
\end{equation}
In particular these are positive-energy modules with
finite-dimensional homogeneous subspaces, and the decomposition
\eqref{odd:coset:Fock:intro} holds.
\end{proposition}
\begin{proof}
Let $m$ be the actual affine Cartan charge and let
$(a+\varepsilon/3)\beta$, $a\in\Z$, be the second lattice momentum.
The total charge condition and the parity of affine charges are
\[
 m+3a+\varepsilon=s,\qquad m\equiv\ell\pmod2.
\]
Thus $a=a_0+2t$ and $m=m_0-6t$, with $t\in\Z$.
The full momentum has the orthogonal decomposition
\begin{equation}\label{odd:coset:momentum}
 \frac{m}{2r}\alpha+(a+\varepsilon/3)\beta
 =\frac{2s}{M}J_r+
   \frac{3s-M(3a+\varepsilon)}{6rM}\gamma
 =\frac{2s}{M}J_r+\lambda_0-\frac tr\gamma.
\end{equation}
Replacing $t$ by $t+r$ leaves the parafermion module unchanged and
subtracts $\gamma$ from the perpendicular momentum. Grouping the
integers $t$ modulo $r$ gives \eqref{odd:coset:finite:modules},
together with one copy of the Fock module $\mathcal F_s^{J_r}$.
The lattice shifts are valid module shifts, since
\[
 (\lambda_0-t\gamma/r,\gamma)
   =3s-M(3a_0+\varepsilon)-6Mt\in\Z.
\]
Each summand is a tensor product of an ordinary parafermion module
and a positive definite lattice module. This proves the energy and
finite dimensionality assertions.

For the vacuum algebra use the same calculation with lattice shift
zero and $\ell=s=0$. The charge condition is $m=-3a$, with $a$ even.
Writing $a=2t$ gives
$K_{0,-6t}\otimes V_{\Z\gamma-t\gamma/r}$; reindexing $t$ modulo
$r$ yields \eqref{odd:coset:extension}. The $t=0$ summand supplies
the claimed conformal subalgebra. The conformal vectors agree by
orthogonal splitting; their central charges also satisfy
\[
 c_{K_r}+1=\frac{2(r-1)}{r+2}+1=\frac{3r}{r+2}.
\]
\end{proof}

The summands in \eqref{odd:coset:extension} are distinct simple
currents, with fusion given by addition modulo $r$. The ambient
product makes $\mathcal D_r$ a finite local extension of
$K_r\otimes V_{\Z\gamma}$ \cite{ALY,CKL}.

\paragraph{The character identity behind the construction.}
Write $x=e^{2\pi iz}$ and let
\[
 X_{r,\ell}(x;q)
 =\operatorname{tr}_{L_r(\mathfrak{sl}_2;\ell\omega_1)}
       x^{H_0}q^{L_0-\frac1{24}\frac{3r}{r+2}}.
\]
Define the affine Weyl denominator and the signed lattice series by
\begin{align}
 D(x;q)&=q^{1/8}(x-x^{-1})(q;q)_\infty
                 (qx^2,q/x^2;q)_\infty,
                 \label{odd:coset:denominator}\\
 \mathscr R(x;q)&=\sum_{a\in\Z}(-1)^a
  \left(q^{(3a+1)^2/3}x^{3a+1}
       -q^{(3a-1)^2/3}x^{3a-1}\right).
                 \label{odd:coset:R}
\end{align}

\begin{lemma}\label{odd:coset:kernel}
The universal kernel of \eqref{mod:jac:product} satisfies
\begin{equation}\label{odd:coset:quintuple}
 q^{5/24}\K(x;q)D(x;q)=\mathscr R(x;q).
\end{equation}
Consequently, for $0\le j\le r$,
\begin{equation}\label{odd:coset:Jacobi}
 \J_{j+1,2r+4}(z;\tau)
       =-X_{r,r-j}(x;q)\mathscr R(x;q).
\end{equation}
\end{lemma}
\begin{proof}
The product formula for $\K$ simplifies the left-hand side of
\eqref{odd:coset:quintuple} to
\begin{equation}\label{odd:coset:product}
 q^{1/3}(x-x^{-1})(q^2;q^2)_\infty
       \frac{(q^2x^2,q^2/x^2;q^2)_\infty}
            {(qx,q/x;q^2)_\infty}.
\end{equation}
Use the quintuple product identity, in the convention recalled in
\cite[Section~2.3]{FMW},
\[
 \sum_{a\in\Z}q^{a(3a-1)}u^{3a}(1-uq^{2a})
 =(q^2,u,q^2/u;q^2)_\infty(q^2u^2,q^2/u^2;q^4)_\infty.
\]
Substitute $u=-qx$ and multiply by $q^{1/3}x$.
The sum becomes \eqref{odd:coset:R}, after replacing $a$ by $a-1$
in its second term. On the product side, the identities
$(-v;q^2)_\infty=(v^2;q^4)_\infty/(v;q^2)_\infty$ and
$(x^{-2};q^2)_\infty=(1-x^{-2})(q^2/x^2;q^2)_\infty$
give \eqref{odd:coset:product}. This proves the first assertion.
These manipulations initially hold in the annulus used for $\K$;
the resulting identities extend wherever either side is holomorphic.

For the second assertion put $\ell=r-j$. The normalized
Weyl--Kac formula in our $H_0$-charge convention is
\[
 D(x;q)X_{r,\ell}(x;q)
 =\sum_{a\in\Z}\left(
 q^{(2(r+2)a+\ell+1)^2/(4(r+2))}x^{2(r+2)a+\ell+1}
 -q^{(2(r+2)a-\ell-1)^2/(4(r+2))}x^{2(r+2)a-\ell-1}
 \right).
\]
The powers $j+1-(2r+4)/2=-\ell-1$ in
\eqref{mod:jac:thetaL} show that this is
$-N_{j+1,2r+4}$. Finally
$\J_{j+1,2r+4}=q^{5/24}\K N_{j+1,2r+4}$, so
\eqref{odd:coset:quintuple} proves \eqref{odd:coset:Jacobi}.
\end{proof}

\begin{proof}[Proof of Theorem~\ref{odd:coset:main}]
Introduce the unsigned lattice numerators
\[
 \theta_\varepsilon(x;q)
 =\sum_{a\in\Z}q^{(3a+\varepsilon)^2/3}x^{3a+\varepsilon},
 \qquad \varepsilon\in\{+1,-1\}.
\]
The normalized character of
$V_{\Z\beta+\varepsilon\beta/3}$, with $x$ recording its
$\beta/2$-charge, is $\theta_\varepsilon/\eta$.
On the other hand, \eqref{odd:coset:JJ} gives
$\ch\mathcal F_s^{J_r}=q^{s^2/M}/\eta$.
Taking characters in \eqref{odd:coset:Fock:intro} and cancelling
the two factors $\eta^{-1}$ therefore gives
\begin{equation}\label{odd:coset:coefficient}
 \ch\mathcal M^\varepsilon_{r;\ell,s}
 =q^{-s^2/M}[x^s]\bigl(X_{r,\ell}(x;q)
                                     \theta_\varepsilon(x;q)\bigr).
\end{equation}

In \eqref{odd:coset:Jacobi} take $\ell=r-j$ and extract charge
$\kappa=-r-1$. A term of lattice charge $3a+\varepsilon$ can
contribute only if
\[
 \kappa-(3a+\varepsilon)\equiv\ell\pmod2,
 \quad\text{equivalently}\quad a\equiv j\pmod2.
\]
Thus the factor $(-1)^a$ in \eqref{odd:coset:R} is the constant
$(-1)^j$ on every contributing term, for both choices of
$\varepsilon$. Using \eqref{odd:theta-decomposition} and
\eqref{odd:branch-normal}, we obtain
\begin{align*}
 \Phi^{\mathrm o}_{r,j}
 &=q^{-\kappa^2/M}[x^\kappa]\J_{j+1,2r+4}\\
 &=(-1)^{j+1}q^{-\kappa^2/M}[x^\kappa]
             X_{r,r-j}(\theta_+-\theta_-).
\end{align*}
Equation~\eqref{odd:coset:coefficient} now proves
\eqref{odd:coset:branch}. 

The spaces in \eqref{odd:coset:B} have supercharacters
$\Phi^{\mathrm o}_{r,j}$ by the definition of parity reversal.
Their lower bound and finite-dimensional graded pieces follow
from Proposition~\ref{odd:coset:finite}. Applying the character
factorization \eqref{odd:factorization} proves the supercharacter
identity for $\mathcal N_r$. Finally,
\[
 c_{L_1(\mathfrak{sp}_{2r})}+c_{\mathcal D_r}
 =\frac{r(2r+1)}{r+2}+\frac{3r}{r+2}=2r,
\]
which proves the central charge assertion.
\end{proof}

Since $b_{r,0}=1+O(q)$, the first nonzero term of the supertrace
in the $j=0$ branch has coset weight
\begin{equation}\label{odd:coset:firstweight}
 \frac{c_{\mathcal D_r}}{24}-\beta_r=\frac{r}{12(4r+3)}.
\end{equation}
Thus the branching normalization does not select the vacuum
character. Opposite parity contributions may cancel; the theorem
does not identify each branch with one irreducible ordinary module.

The same decomposition gives another proof of Proposition~\ref{odd:branch-modular}.
By \eqref{odd:coset:finite:modules} and
\eqref{odd:coset:branch}, every branch is a finite signed sum of
products of parafermion and lattice characters. The rational
parafermion theory \cite{ALY,DR} and the congruence property
\cite{DLN} give congruence modularity for the first factors;
the second factors are classical theta quotients. Restricting to
a common congruence subgroup proves weight-zero modularity,
holomorphy on $\mathbb H$, and meromorphy at the cusps. This
argument does not require the selected $r+1$ branches to be
closed under the full modular group.

\subsection{A common theta formula for type \texorpdfstring{$D$}{D}}\label{compareD:sec}

Throughout this subsection $n\geq4$, $H_{D_n}=H_{D_n,1}$, and
$S(m)=m_1+\cdots+m_n$. The common bosonic expression is
\begin{equation}\label{compareD:eq:Dtheta}
 H_{D_n}(q)=\frac{1}{(q;q)_\infty^n}\sum_{m\in\Z^n}(-1)^{S(m)}
 q^{\frac12\norm{m}^2+S(m)^2+\frac12 S(m)}.
\end{equation}
Its exponent is integral, since $\sum_i m_i^2\equiv S(m)\pmod2$.
The quadratic part has matrix $I+2\mathbf1\mathbf1^{\mathsf T}$,
with eigenvalues $1$ and $2n+1$, and is positive definite.

We derive this common expression from the seed decompositions
proved above. Its independent affine twining interpretation is
established in Part~II \cite[Section~5]{Twining}. For the determinant calculation put
\[
 \Delta(v^2)=\prod_{i<j}(v_j^2-v_i^2),\qquad
 \Xi(v)=\left(\prod_i v_i\right)\Delta(v^2).
\]

\subsubsection{The principal subspace seed decomposition}

Put $r=\lfloor n/2\rfloor$, $L=n+3$, $a=(n+1)/2$, and
$b_j=a-j$ for $0\leq j\leq r$. Define
\begin{align*}
 N_j(x;q)&=\sum_{v\in\Z}
 \left(q^{(Lv-b_j)^2/(2L)}x^{Lv-b_j}
       -q^{(Lv+b_j)^2/(2L)}x^{Lv+b_j}\right),\\
 K(x;q)&=\frac{(-q;q)_\infty}
 {(qx,q/x,qx^2,q/x^2;q^2)_\infty}.
\end{align*}
The seed and branching calculation of Sections~\ref{sec:modularity}--\ref{sec:odd-modularity}
has the following common form for both parities:
\begin{equation}\label{compareD:eq:Dinput}
 H_{D_n}(q)=[x^{-a}]K(x;q)
 \sum_{j=0}^r F_j(q)q^{-b_j^2/(2L)}N_j(x;q).
\end{equation}
Indeed $K=\K$ by \eqref{mod:jac:product}, $N_j=N_{j+1,L}$ by
\eqref{mod:jac:thetaL}--\eqref{mod:jac:N}, and $-a=1-L/2$.
Thus the coefficient extraction in the proofs of
Propositions~\ref{mod:jac:identify} and~\ref{odd:branch-modular} reads
\[
 [x^{-a}]K(x;q)q^{-b_j^2/(2L)}N_j(x;q)
 =\begin{cases}
 B_{r,j}(q),&n=2r,\\
 b_{r,j}(q),&n=2r+1.
 \end{cases}
\]
This gives \eqref{compareD:eq:Dinput} by \eqref{mod:overview:factor}
and \eqref{odd:branches}. For even $n$ we take the coefficient in
the Laurent series in $x^{1/2}$. We recall the seed formulas of
Theorem~\ref{mod:seed:all} and Proposition~\ref{odd:seed-evaluation}
with the coordinates in increasing order.

For $n=2r$, let $\rho=(\frac12,\frac32,\ldots,r-\frac12)$,
$d=r(2r-1)$, and let $a^{(j)}$ be the increasing vector obtained by
deleting $b_j$ from
$(\frac12,\frac32,\ldots,r+\frac12)$. Then
\begin{equation}\label{compareD:eq:Devenseeds}
 F_j(q)=\frac{1}{(q;q)_\infty^d}\sum_{u\in\Z^r}(-1)^{\sum_i u_i}
 \frac{\Delta((Lu+a^{(j)})^2)}{\Delta(\rho^2)}
 q^{(\norm{Lu+a^{(j)}}^2-\norm{a^{(j)}}^2)/(2L)}.
\end{equation}
For $n=2r+1$, put $\rho=(1,\ldots,r)$, $d=r(2r+1)$, and
delete $b_j$ from $(1,\ldots,r+1)$ to form $a^{(j)}$. In this case
\begin{equation}\label{compareD:eq:Doddseeds}
 F_j(q)=\frac{1}{(q;q)_\infty^d}\sum_{u\in\Z^r}
 \frac{\Xi(Lu+a^{(j)})}{\Xi(\rho)}
 q^{(\norm{Lu+a^{(j)}}^2-\norm{a^{(j)}}^2)/(2L)}.
\end{equation}
These are the level-one orthosymplectic supercharacter seeds and
symplectic character seeds, respectively. Their constant terms need
not be one; the finite Weyl dimension factors are retained.

\subsubsection{Putting the seeds into one determinant}

\begin{lemma}\label{compareD:lem:cofactor}
With the preceding definitions,
\begin{align}\label{compareD:eq:cofactor}
 &\sum_{j=0}^rF_j(q)q^{-b_j^2/(2L)}N_j(x;q)\notag\\
 &\quad=x^{-a}(1-x)(1+x)^n (q;q)_\infty
 (qx^2,q/x^2;q)_\infty(-qx,-q/x;q)_\infty^{n-1}.
\end{align}
\end{lemma}
\begin{proof}
Each seed is obtained by deleting one entry from the same list.
We will realize the seeds as minors of a single theta determinant
and expand it along its last row.

Put $m=r+1$, $\epsilon=n-2r$, and $c_h=h-(1-\epsilon)/2$ for
$1\le h\le m$. Then $c_{m-j}=b_j$ and $\rho=(c_1,\ldots,c_r)$.
For $b$ in this list set
\begin{align*}
 t_b(y)&=y^b+(-1)^\epsilon y^{-b},\\
 T_b(y)&=\sum_{v\in\Z}(-1)^{Lv}q^{Lv^2/2+bv}
           \bigl(y^{Lv+b}+(-1)^\epsilon y^{-Lv-b}\bigr).
\end{align*}
The constant term of $T_b$ in $q$ is $t_b$. For $s=r,m$ put
\[
 D_s(y_1,\ldots,y_s)=\det_{1\le i,h\le s}t_{c_h}(y_i)
 =\prod_{i=1}^s t_{c_1}(y_i)
   \prod_{1\le i<j\le s}(y_j+y_j^{-1}-y_i-y_i^{-1}).
\]
Indeed $t_{c_h}(y)/t_{c_1}(y)$ is monic of degree $h-1$ in
$y+y^{-1}$, by the recurrence $t_{b+1}=(y+y^{-1})t_b-t_{b-1}$.

The $BC_m$ and $C_m$ determinant identities of Rosengren and
Schlosser \cite[Proposition~6.1, p.~955]{RS} give, for
$\epsilon=0$ and $1$ respectively,
\begin{equation}\label{compareD:eq:affinedet}
 \det_{1\le i,h\le m} T_{c_h}(y_i)=D_m(y_1,\ldots,y_m)\,\Pi(y),
\end{equation}
where
\begin{align*}
 \Pi(y)={}&(q;q)_\infty^m\prod_{i=1}^m
 \frac{(qy_i^2,q/y_i^2;q)_\infty}
      {(qy_i,q/y_i;q)_\infty^{1-\epsilon}}\\
 &{}\times\prod_{1\le i<j\le m}
 (qy_iy_j,qy_i/y_j,qy_j/y_i,q/(y_iy_j);q)_\infty.
\end{align*}
To check the normalization, write
$\theta(z;p)=(z,p/z;p)_\infty$. In the cited identities take
$p=q$ and use variables $X_i=-y_i$ for $BC_m$ and $X_i=y_i$
for $C_m$. Multiply each column by $(q^L;q^L)_\infty$ and use
\[
 (q^L;q^L)_\infty\theta(-q^h X^L;q^L)
 =\sum_{v\in\Z}q^{Lv(v-1)/2+hv}X^{Lv}.
\]
With $b=L/2-h=c_{m+1-h}$ the resulting entry in column $h$ is
$(-1)^{h-m}y_i^{1/2}T_b(y_i)$ for $BC_m$ and $-T_b(y_i)$
for $C_m$. Reverse the columns and divide the identity by its
value at $q=0$ for generic $y_i$. The row and column factors
cancel. On the product side the single-variable factor for $BC_m$
simplifies by
\[
 (-qy,-q/y;q)_\infty(qy^2,q/y^2;q^2)_\infty
 =\frac{(qy^2,q/y^2;q)_\infty}{(qy,q/y;q)_\infty}.
\]
This proves \eqref{compareD:eq:affinedet} with the stated factors.

Now divide \eqref{compareD:eq:affinedet} by $D_r(y_1,\ldots,y_r)$,
put $y_m=-x$, and let $y_i=e^{z_i}\to1$ for $i\le r$.
Let $M_j$ denote the minor obtained by deleting the last row
and column $m-j$. We claim that
\[
 \lim_{z_1,\ldots,z_r\to0}
 \frac{M_j}{D_r(y_1,\ldots,y_r)}=(q;q)_\infty^d F_j(q).
\]
Expand the minor by multilinearity in its columns. For a fixed
$u\in\Z^r$ the frequencies are $w=Lu+a^{(j)}$. The Taylor expansion
\[
 e^{w_h z}+(-1)^\epsilon e^{-w_h z}
 =2\sum_{s\ge0}\frac{(w_h z)^{2s+\epsilon}}{(2s+\epsilon)!}
\]
shows that the determinant is divisible by
$\prod_i z_i^\epsilon\Delta(z^2)$. After division, its value at
zero comes from $s=0,\ldots,r-1$. The same calculation for $D_r$
uses $w=\rho$, so the Taylor factors cancel and the quotient is
\[
 \frac{\prod_i w_i^\epsilon\,\Delta(w^2)}
      {\prod_i \rho_i^\epsilon\,\Delta(\rho^2)}.
\]
The remaining scalar is
$(-1)^{L\sum_i u_i}q^{(\norm{w}^2-\norm{a^{(j)}}^2)/(2L)}$.
Summation gives \eqref{compareD:eq:Devenseeds} or
\eqref{compareD:eq:Doddseeds}. This computation is valid coefficient
by coefficient in $q$, since only finitely many $u$ occur at each
degree.

The cofactor sign of column $m-j$ is $(-1)^j$. With
$(-x)^b=e^{\pi i b}x^b$ and $\zeta=-e^{\pi i a}$, reindexing
$v\mapsto-v$ in the term with exponent $-Lv-b_j$ gives
\[
 (-1)^j T_{b_j}(-x)=\zeta q^{-b_j^2/(2L)}N_j(x;q).
\]
Here $(-1)^{Lv}$ cancels the sign from $(-x)^{Lv}$, and
$b_j=a-j$ makes the phase independent of $j$. On the right of
\eqref{compareD:eq:affinedet} the finite quotient tends to
\[
 t_{c_1}(-x)(-x-x^{-1}-2)^r
 =\zeta x^{-a}(1-x)(1+x)^n.
\]
Finally, each of the $r$ pairs involving $-x$ contributes two
copies of $(-qx,-q/x;q)_\infty$. The single-variable denominator
removes $1-\epsilon$ copies. The remaining Euler factors have total exponent
$m+4\binom r2+2r\epsilon=d+1$. Hence
\[
 \Pi(1,\ldots,1,-x)=(q;q)_\infty^{d+1}
 (qx^2,q/x^2;q)_\infty(-qx,-q/x;q)_\infty^{n-1}.
\]
Cancelling $\zeta(q;q)_\infty^d$ gives \eqref{compareD:eq:cofactor}.
\end{proof}

\subsubsection{Constant term and theta evaluation}

Substitute \eqref{compareD:eq:cofactor} into \eqref{compareD:eq:Dinput} and cancel
the products. We give the cancellations because they also fix the
nome of the final theta function. First,
$(q;q)_\infty(-q;q)_\infty=(q^2;q^2)_\infty$. Next,
\[
 \frac{(qx^2,q/x^2;q)_\infty}{(qx^2,q/x^2;q^2)_\infty}
 =(q^2x^2,q^2/x^2;q^2)_\infty,
\]
and factoring $1-z^2=(1-z)(1+z)$ gives
\[
 \frac{(q^2x^2,q^2/x^2;q^2)_\infty}
 {(qx,q/x;q^2)_\infty}
 =(q^2x,q^2/x;q^2)_\infty(-qx,-q/x;q)_\infty.
\]
Absorbing $1-x$ and $(1+x)^n$ into their products now yields
\begin{equation}\label{compareD:eq:Dct}
 H_{D_n}(q)=\CT_x (q^2;q^2)_\infty(x,q^2/x;q^2)_\infty
                   (-x,-q/x;q)_\infty^n.
\end{equation}
The two Jacobi triple products are
\begin{align*}
 (q^2;q^2)_\infty(x,q^2/x;q^2)_\infty
 &=\sum_{l\in\Z}(-1)^l q^{l(l-1)}x^l,\\
 (q;q)_\infty(-x,-q/x;q)_\infty
 &=\sum_{m\in\Z}q^{m(m-1)/2}x^m.
\end{align*}
In the constant term $l=-S(m)$. The total exponent is
\[
 S(m)(S(m)+1)+\frac12\sum_i(m_i^2-m_i)
 =\frac12\norm m^2+S(m)^2+\frac12S(m),
\]
and the sign is $(-1)^{S(m)}$. This proves \eqref{compareD:eq:Dtheta}
from the seed decomposition.

\section{Modular shifts in type \texorpdfstring{$D_n$}{Dn}}
\label{sec:modular-shifts}\label{sec:D4-vector-valued}

\subsection{A conjecture on rational \texorpdfstring{$B$}{B}-vectors}
For the Cartan matrix $C_{D_n}$, define
\begin{equation}\label{shifts:general}
 H_{n,B}(q)=\sum_{\mathbf m\in\mathbb Z_{\ge0}^n}
 \frac{q^{\frac12\mathbf m^{\mathsf t}C_{D_n}\mathbf m+
                 B^{\mathsf t}\mathbf m}}
      {\prod_i(q)_{m_i}},\qquad
 f_{n;B,C}(\tau)=q^C H_{n,B}(q).
\end{equation}
Let $\mathscr M_n$ consist of rational pairs $(B,C)$ for which
$f_{n;B,C}$ is a modular form on a congruence subgroup, with
finite-order multiplier, holomorphic on $\mathbb H$ and
meromorphic at the cusps. Theorems~\ref{mod:main} and
\ref{odd:main} give
$(0,-n(n-1)/(12(2n+1)))\in\mathscr M_n$.

Write the logarithmic asymptotic expansion of \cite{VZ} as
\begin{equation}\label{shifts:asymptotic}
 \log H_{n,B}(e^{-\epsilon})\sim
 \frac{\mathcal L_n}{\epsilon}+\log K_{n,B}
                  +\sum_{k\ge1}u_{n,k}(B)\epsilon^k.
\end{equation}
Here $K_{n,B}>0$, and there is no logarithmic term.
The Fourier expansion at the cusp $0$ therefore forces the
weight to be zero and gives the necessary conditions
\begin{equation}\label{shifts:obstructions}
 u_{n,1}(B)=C,\qquad u_{n,k}(B)=0\quad(k\ge2).
\end{equation}
Let $\mathscr A_n\subset\mathbb Q^n\times\mathbb Q$ be the
set defined by these conditions. Thus
$\mathscr M_n\subseteq\mathscr A_n$.

\begin{conjecture}\label{shifts:conjecture}
For every $n\ge4$, one has $\mathscr M_n=\mathscr A_n$.
This set is finite, and every pair in it has $B\in\mathbb Z^n$.
Moreover, the space
\[
 \mathcal V_n=\operatorname{span}_{\mathbb C}
 \{f_{n;B,C}:(B,C)\in\mathscr M_n\}
\]
is invariant under $\mathrm{SL}_2(\mathbb Z)$ and is generated
by the modular translates of
$q^{-n(n-1)/(12(2n+1))}H_{D_n}$.
\end{conjecture}
The action on $\mathcal V_n$ is the weight-zero slash action.
Thus the conjecture asserts that the modular orbit of the
unshifted sum is spanned by finitely many integral shifts of the
same quadratic form. The conditions in \eqref{shifts:obstructions}
are polynomial in $B$ over the number field of the positive Nahm
solution. The conjecture is restricted to the Cartan matrices
of type $D$; no sufficiency assertion is made for general Nahm
matrices. In type $D_4$, rationality of $u_{4,1}$ and vanishing
of $u_{4,2}$ already determine all the pairs, as proved below.

Integral shifts also have direct algebraic interpretations.
Set $\mu=\sum_i B_i\omega_i$ in the dual root lattice. The
shifted principal subspace generated by $e^\mu$ has character
$q^{(\mu,\mu)/2}H_{n,B}$, by the translation argument given
below in type $D_4$. On the quiver side,
\eqref{eq:full} gives
\begin{equation}\label{shifts:quiver}
 H_{n,B}(q)=\sum_{\mathbf m\ge0}
 \frac{q^{E_n(\mathbf m)+
           B^{\mathsf t}\sum_\beta m_\beta\beta}}
      {\prod_\beta(q)_{m_\beta}}.
\end{equation}
The added statistic is the linear function $B^{\mathsf t}\dim U$
of the dimension vector of the represented quiver module.

\subsection{The four-dimensional modular representation}
Let $\chi_j=\ch L_5(\mathfrak{sl}_2;j\omega_1)$, $0\le j\le5$.
Using the minimal-model characters $\ch\Vir_{7,18}^{r,s}$, put
\begin{align*}
 A_1&=\chi_0\chi_3-\chi_2\chi_5,&
 A_2&=\chi_0\chi_1-\chi_4\chi_5,&
 A_3&=\chi_1\chi_2-\chi_3\chi_4,\\
 \Psi_{r,s}&=\ch\Vir_{7,18}^{r,s}+\ch\Vir_{7,18}^{r,18-s},&
 G_s&=\frac12\sum_{r=1}^3 A_r\Psi_{r,s}
 &&(s=1,3,5,7,9).
\end{align*}
Here $\Psi_{r,9}=2\ch\Vir_{7,18}^{r,9}$, and the field
identification $(r,s)\sim(7-r,18-s)$ identifies $\Psi_{r,5}$
with $\ch\Vir_{7,18}^{r,5}+\ch\Vir_{7,18}^{7-r,5}$.
The rank four specialization of the factorization in
Theorem~\ref{mod:main} gives
\begin{equation}\label{mod:D4:eq:full}
 q^{-1/9}H_{D_4}=G_5.
\end{equation}
This follows by the same theta evaluation of the initial and
branching functions as in Section~\ref{sec:modularity}.
Define
\begin{equation}\label{D4vv:vector}
 \mathbf V=(V_0,V_1,V_2,V_3)^{\mathsf t}
 =\bigl(G_5,G_7,(G_3+G_9)/3,G_1\bigr)^{\mathsf t}.
\end{equation}

\begin{theorem}\label{D4vv:modular}
The vector $\mathbf V$ is a weight-zero vector-valued modular
function, holomorphic on $\mathbb H$ and meromorphic at the cusps.
With
\[
 a=\frac23\cos\frac{4\pi}{9},\qquad
 b=\frac23\cos\frac{2\pi}{9},\qquad
 c=\frac23\cos\frac{\pi}{9},\qquad
 \zeta=e^{2\pi i/9},
\]
its transformations are
\begin{equation}\label{D4vv:ST}
 \mathbf V(-1/\tau)=\mathsf S\mathbf V(\tau),\qquad
 \mathbf V(\tau+1)=\mathsf T\mathbf V(\tau),
\end{equation}
where
\[
 \mathsf S=
 \begin{pmatrix}
 b&c&1&a\\
 c&a&-1&-b\\
 1/3&-1/3&0&1/3\\
 a&-b&1&-c
 \end{pmatrix},\qquad
 \mathsf T=\operatorname{diag}(\zeta^8,\zeta^2,\zeta^3,\zeta^5).
\]
This representation factors through $\mathrm{SL}_2(\mathbb Z/9\mathbb Z)$.
Moreover, $V_0=q^{-1/9}H_{D_4}$, and the span of its modular
translates has dimension exactly four.
\end{theorem}

\begin{proof}
Use the independent Virasoro labels $1\le r\le3$, $1\le s\le17$.
The character $S$-matrices are
\begin{align*}
 S^{\mathrm{aff}}_{ij}
 &=\sqrt{\frac27}\sin\frac{\pi(i+1)(j+1)}7,\\
 S^{\mathrm{Vir}}_{(r,s),(r',s')}
 &=\frac{2}{3\sqrt7}(-1)^{1+sr'+rs'}
   \sin\frac{18\pi rr'}7\sin\frac{7\pi ss'}{18}.
\end{align*}
Their $T$-exponents, taken modulo $\mathbb Z$, are respectively
\[
 \frac{2j(j+2)-5}{56},\qquad
 \frac{(18r-7s)^2-21}{504}.
\]
Substitution in \eqref{D4vv:vector} gives
\begin{align*}
 G_5\big|S&=bG_5+cG_7+\tfrac13(G_3+G_9)+aG_1,\\
 G_7\big|S&=cG_5+aG_7-\tfrac13(G_3+G_9)-bG_1,\\
 (G_3+G_9)\big|S&=G_5-G_7+G_1,\\
 G_1\big|S&=aG_5-bG_7+\tfrac13(G_3+G_9)-cG_1.
\end{align*}
These are finite trigonometric identities: expand each sine as
$(e^{iu}-e^{-iu})/(2i)$ and collect coefficients of
$\chi_i\chi_j\ch\Vir_{7,18}^{r,s}$. The displayed character
matrices give every coefficient, including the doubled $s=9$ term.
The $T$-formula follows by adding the three exponents in each product.
This proves \eqref{D4vv:ST}.

The affine and Virasoro character representations have
$T$-orders $56$ and $504$, respectively. Their tensor product
therefore factors through $\mathrm{SL}_2(\mathbb Z/504\mathbb Z)$
by \cite[Theorem~I]{DLN}. Its restriction to this four-dimensional
space has $\mathsf T^9=1$. Under the Chinese remainder decomposition
with moduli $8,9,7$, the normal closure of $T^9$ contains the factors
with moduli $8$ and $7$: its powers $T^{63}$ and $T^{72}$ give a
unit upper unipotent in the respective factor and the identity in
the other two. Conjugation by $S$ supplies the lower unipotents;
these generate $\mathrm{SL}_2$ over each of these local rings.
The restricted representation therefore factors through modulus $9$.
The holomorphy and cusp statements follow from those of the characters.

For completeness, their first coefficients are
\begin{align}\label{D4vv:expansions}
 V_0&=q^{-1/9}(1+12q+36q^2+112q^3+275q^4+O(q^5)),\notag\\
 V_1&=q^{2/9}(4+21q+68q^2+184q^3+456q^4+O(q^5)),\notag\\
 V_2&=q^{1/3}(3+12q+42q^2+108q^3+267q^4+O(q^5)),\\
 V_3&=q^{5/9}(2+4q+21q^2+44q^3+112q^4+O(q^5)).\notag
\end{align}
Thus the four functions are nonzero and have distinct $T$-eigenvalues.
They are linearly independent. The first row of $\mathsf S$ has no
zero entries, so applying the four polynomial spectral projections
of $\mathsf T$ to $V_0|S$ recovers all four components. Finally,
$V_0=q^{-1/9}H_{D_4}$ is \eqref{mod:D4:eq:full}.
\end{proof}

\subsection{Companion Nahm sums and extremal vector modules}
Let the central vertex be $2$, and write
\[
 C_D=\begin{pmatrix}
 2&-1&0&0\\-1&2&-1&-1\\0&-1&2&0\\0&-1&0&2
 \end{pmatrix},\qquad
 H_B(q)=\sum_{\mathbf n\in\mathbb Z_{\ge0}^4}
 \frac{q^{\frac12\mathbf n^{\mathsf t}C_D\mathbf n+
 B^{\mathsf t}\mathbf n}}{\prod_{i=1}^4(q)_{n_i}}.
\]
The following four triples are distinguished by the asymptotic theorem
below. The column $\nu_j$ is the least exponent of $q$ in $H_{B^{(j)}}$.
\begin{equation}\label{D4vv:triples}
\begin{array}{c|c|c|c|c}
 j&B^{(j)}&C_j&\nu_j&\text{modular component}\\\hline
 0&(0,0,0,0)&-1/9&0&V_0\\
 1&(0,-2,1,2)&11/9&-1&V_1\\
 2&(0,-1,1,1)&1/3&0&V_2\\
 3&(1,-1,1,1)&5/9&0&V_3
\end{array}
\end{equation}
Put $N_j=q^{C_j}H_{B^{(j)}}$.

\begin{proposition}\label{D4vv:companions}
The four normalized Nahm sums satisfy
\begin{equation}\label{D4vv:identities}
 N_j=V_j\qquad(0\le j\le3).
\end{equation}
\end{proposition}
The case $j=0$ is \eqref{mod:D4:eq:full}. For the other three
identities one applies the shifted $A_3$ recurrences and theta
evaluation of Section~\ref{sec:modularity}. We omit the repeated
calculation. As an independent check, direct expansion agrees in
degrees $0$ through $42$ after removal of the respective leading
powers $q^{C_j+\nu_j}$.

There is also a principal subspace interpretation
of every $N_j$. Let $Q_D$ be the $D_4$ root lattice and use
\[
 \alpha_1=\varepsilon_1-\varepsilon_2,\quad
 \alpha_2=\varepsilon_2-\varepsilon_3,\quad
 \alpha_3=\varepsilon_3-\varepsilon_4,\quad
 \alpha_4=\varepsilon_3+\varepsilon_4.
\]
For $\mu\in Q_D^*$ define
\[
 W(\mu)=U\bigl(\mathfrak n_+\otimes\mathbb C[t,t^{-1}]\bigr)e^\mu
 \ \subseteq\ V_{Q_D+\mu}.
\]
It is a module for the principal vertex algebra $W(\Lambda_0)=W(0)$.
Full loop modes are used here, since the chosen $\mu$ need not be
 dominant. Write $\ch_q$ for the trace of $q^{L_0}$ without a
central charge normalization.

\begin{proposition}\label{D4vv:modules}
For $B_i(\mu)=(\alpha_i,\mu)$ one has
\begin{equation}\label{D4vv:module-character}
 \ch_q W(\mu)=q^{(\mu,\mu)/2}H_{B(\mu)}(q).
\end{equation}
In particular the four Nahm sums in \eqref{D4vv:triples} are normalized
characters of the modules generated by the following explicit extremal
vectors:
\[
\begin{array}{c|c|c|c}
 j&\mu_j&(\mu_j,\mu_j)&V_{Q_D+\mu_j}\\\hline
 0&0&0&L(\Lambda_0)\\
 1&-\alpha_1/2-\alpha_2+\alpha_4/2&3&L(\Lambda_3)\\
 2&(\alpha_3+\alpha_4)/2&1&L(\Lambda_1)\\
 3&\alpha_1+\alpha_2+\alpha_3+\alpha_4&2&L(\Lambda_0)
\end{array}
\]
More precisely,
$N_j=q^{C_j-(\mu_j,\mu_j)/2}\ch_q W(\mu_j)$.
\end{proposition}

\begin{proof}
Group algebra translation by $e^\mu$ is an invertible linear map
$V_{Q_D}\to V_{Q_D+\mu}$. Conjugating a root mode by this translation
shifts its mode index by $(\alpha,\mu)$, up to a nonzero cocycle
scalar. Consequently it maps $W(0)$ onto $W(\mu)$; this is a linear
identification, not an assertion that translation intertwines the
vertex algebra action. On the charge-$\lambda$ subspace, where
$\lambda=\sum_i n_i\alpha_i$, the conformal energy increases by
$(\lambda,\mu)+(\mu,\mu)/2$. Applying this to the multigraded
principal subspace character proves \eqref{D4vv:module-character}.
Direct pairing with the four simple roots gives the vectors
$B^{(j)}$ in \eqref{D4vv:triples}. The lattice cosets give the stated
level-one ambient modules, and the pure lattice vectors $e^{\mu_j}$
are their affine extremal vectors.
\end{proof}

The four normalizing exponents relative to $\ch_q W(\mu_j)$ are
$-1/9,-5/18,-1/6,-4/9$, respectively. They are not a common
Sugawara factor. Together with \eqref{D4vv:identities}, these realizations identify
the four components as normalized characters of shifted principal
subspaces.

\subsection{Exhaustion by the first asymptotic obstructions}
\begin{theorem}\label{D4vv:exhaustion}
Let $B\in\mathbb Q^4$ and $C\in\mathbb Q$. If $q^C H_B(q)$ is a
modular form of some weight for a congruence subgroup, with finite order
multiplier and meromorphic behavior at the cusps, then its weight is
zero and $(B,C)$ is one of \eqref{D4vv:triples}, up to permutation
of coordinates $1,3,4$. Conversely, every pair in this list is modular. Thus there are
exactly four triality orbits, or eleven labeled rational triples,
and Conjecture~\ref{shifts:conjecture} holds for $n=4$.
\end{theorem}

\begin{proof}
We use the asymptotic expansion of Vlasenko--Zwegers \cite{VZ}.
Write
\begin{equation}\label{D4vv:log-asymptotic}
 \log H_B(e^{-\epsilon})
 =\frac{\mathcal L}{\epsilon}+\log K_B+
   u_1(B)\epsilon+u_2(B)\epsilon^2+O(\epsilon^3).
\end{equation}
Here $K_B>0$ and there is no $\log\epsilon$ term. The Fourier
expansion at the cusp $0$ of a modular form has, along this ray,
a single leading exponential times a power of $\epsilon$, with
exponentially small relative corrections. Comparison forces weight
zero and
\begin{equation}\label{D4vv:necessary}
 u_1(B)=C\in\mathbb Q,\qquad u_2(B)=0.
\end{equation}
In the usual multiplicative asymptotic notation, the second condition
is $c_2-\tfrac12c_1^2=0$; it is unchanged by the factor $q^C$.

We give the exact polynomial calculation, so the exhaustion is over
$\mathbb Q$ and does not rely on a bounded search. Let $x$ be the root
of $x^3-3x+1=0$ in $(0,1)$. The positive solution of the Nahm equations
has outer coordinates $x$ and central coordinate $x^2/(1-x)$.
Consequently its saddle parameters are
\[
 \xi_1=\xi_3=\xi_4=\frac{x}{1-x},\qquad
 \xi_2=x(1-x).
\]
Use the elementary symmetric functions of the outer entries of $B$:
\[
 b=B_2,\quad s=B_1+B_3+B_4,\quad
 p=B_1B_3+B_1B_4+B_3B_4,\quad r=B_1B_3B_4.
\]
Evaluation of the first logarithmic coefficient gives
\begin{align}\label{D4vv:u1}
 18u_1={}&7s^2-12p+8bs+s+9b^2+3b-2\notag\\
 &-x\bigl(5s^2-12p+(2b+1)s+6b\bigr)\\
 &-x^2\bigl(3s^2-6p+(4b+1)s+3b^2+3b\bigr).\notag
\end{align}
Since $1,x,x^2$ are linearly independent over $\mathbb Q$, rationality
of $u_1$ is equivalent to
\begin{equation}\label{D4vv:Qconditions}
 Q_1=12p-5s^2-(2b+1)s-6b=0,\qquad
 Q_2=6p-3s^2-(4b+1)s-3b^2-3b=0.
\end{equation}
The next logarithmic coefficient is
\[
 324u_2=2P_0+xP_1+x^2P_2,
\]
where
\begin{align*}
 P_0={}&60ps+(54b+72)p-108r-18s^3-(28b+25)s^2\\
       &-(18b^2+8b+11)s-12b^3-12b^2-36b,\\
 P_1={}&-246ps-(216b+342)p+486r+64s^3+(74b+126)s^2\\
       &+(6b^2+58b+64)s+6b^3+69b^2+189b,\\
 P_2={}&-168ps-(144b+216)p+324r+46s^3+(58b+75)s^2\\
       &+(18b^2+26b+45)s+12b^3+36b^2+126b.
\end{align*}
These formulas can be obtained directly from the Gaussian expansion
in \cite{VZ}: the covariance is
$\Sigma=(C_D+\operatorname{diag}\xi)^{-1}$ and all moments are evaluated
by Wick contraction. More explicitly, if $M(\mathbf e)$ denotes the
centered Gaussian moment with exponent vector $\mathbf e$, then
$M(0)=1$, odd moments vanish, and, for $e_i>0$,
\[
 M(\mathbf e)=\sum_j(e_j-\delta_{ij})\Sigma_{ij}
 M(\mathbf e-\mathbf e_i-\mathbf e_j),
\]
where terms with zero coefficient are omitted. Expand through
$\epsilon^2$, take the logarithm, and reduce by $x^3=3x-1$.
This yields \eqref{D4vv:u1} and the three polynomials just displayed.

Thus \eqref{D4vv:necessary} implies
$Q_1=Q_2=P_0=P_1=P_2=0$. Polynomial elimination over $\mathbb Q$
gives the following equality of ideals in $\mathbb Q[r,p,s,b]$:
\begin{align}\label{D4vv:ideal}
 (Q_1,Q_2,P_0,P_1,P_2)=\big(&2r-2s-b^2-5b,\notag\\
 &p-2s-b^2-4b,\notag\\
 &s^2-5s-3b^2-9b,\\
 &(2s+3b)(b+1),\ b(b+1)(b+2)\big).\notag
\end{align}
For example, the right hand generators, with their leading
coefficients divided out, are the reduced lexicographic Gr\"obner
basis for the order $r>p>s>b$; ordinary polynomial division verifies
\eqref{D4vv:ideal}. In particular $b=0,-1,-2$. The remaining equations
give exactly
\[
 (r,p,s,b)=(0,0,0,0),\ (0,1,2,-1),\
 (1,3,3,-1),\ (0,2,3,-2).
\]
The three outer entries of $B$ are the roots, with multiplicities, of
$t^3-st^2+pt-r$. Their multisets are therefore
\[
 \{0,0,0\},\quad\{0,1,1\},\quad\{1,1,1\},\quad\{0,1,2\}.
\]
Finally the rational part of \eqref{D4vv:u1} determines $C$ uniquely
and gives \eqref{D4vv:triples}. The respective orbit sizes are
$1,3,1,6$, whose sum is eleven. Sufficiency follows from \eqref{D4vv:identities} and
Theorem~\ref{D4vv:modular}. Since every modular pair satisfies
all the asymptotic conditions, the same calculation gives
$\mathscr A_4=\mathscr M_4$. The integral representatives in
\eqref{D4vv:triples} prove the integrality assertion, and
Theorem~\ref{D4vv:modular} proves the modular orbit assertion.
\end{proof}

\section{Character identities for types \texorpdfstring{$E_6$ and $E_8$}{E6 and E8}}
\label{sec:exceptional}

For $X=E_6,E_8$, let
\[
 H_X(q)=\sum_{\mathbf m\in\N^{\operatorname{rank}X}}
 \frac{q^{\frac12\mathbf m^{\mathsf T}C_X\mathbf m}}
      {\prod_i(q)_{m_i}},
 \qquad \Theta_L(q)=\sum_{\lambda\in L}q^{(\lambda,\lambda)/2}.
\]
We prove the two character identities directly from the Nahm sums.
The $E_6$ proof uses explicit Durfee expansions. For $E_8$, a Durfee
reduction and a refined Hall--Littlewood identity evaluate the two
parity sectors separately. These identities supply the character
inputs for the independent twining comparisons in \cite{Twining}.

\subsection{The type \texorpdfstring{$E_6$}{E6} character and realizing module}
\label{E6:character}
Set
\[
C_j^{(3)}=\ch L_1(\mathfrak{sp}_6;\omega_j).
\]
The relevant Virasoro algebra is the $(3,5)$ minimal model.
The minimal $\mathcal W$-algebra
\[
\mathcal W=\mathcal W_{-3/2}(F_4,f_{\min})
\]
has central charge $18/5$ and the conformal decomposition
\[
\mathcal W\cong
\bigl(L_1(\mathfrak{sp}_6)\otimes \Vir_{3,5}^{1,1}\bigr)
\oplus
\bigl(L_1(\mathfrak{sp}_6;\omega_3)
      \otimes \Vir_{3,5}^{1,4}\bigr);
\]
see \cite{Kaw}. The second summand has lowest conformal weight
$3/2$. Let $\sigma$ be the automorphism acting by $+1$ and $-1$
on these two summands, respectively.

The simple current interchanges the two summands below, whose
lowest weights differ by one. Since its own weight is $3/2$,
the monodromy on the inducing summand is $-1$. Simple current
induction therefore gives a $\sigma$-twisted, or Ramond, module
$\mathcal R$ with decomposition \cite{CKL,McRae}
\[
\mathcal R\cong
\bigl(L_1(\mathfrak{sp}_6)\otimes \Vir_{3,5}^{1,2}\bigr)
\oplus
\bigl(L_1(\mathfrak{sp}_6;\omega_3)
      \otimes \Vir_{3,5}^{1,3}\bigr).
\]
Its lowest conformal weight is $-1/20$, and its character is
\[
\operatorname{ch}\mathcal R
=C_0^{(3)}\ch\Vir_{3,5}^{1,2}+C_3^{(3)}\ch\Vir_{3,5}^{1,3}.
\]
Thus we take $\mathcal M_{E_6}:=\mathcal R$, as a twisted module
for $\mathcal W_{-3/2}(F_4,f_{\min})$.

\begin{theorem}\label{thm:exceptional-E6}
One has
\begin{equation}\label{E6:character-identity}
q^{-1/5}H_{E_6}(q)
=\operatorname{ch}\mathcal R
=C_0^{(3)}\ch\Vir_{3,5}^{1,2}+C_3^{(3)}\ch\Vir_{3,5}^{1,3}.
\end{equation}
In particular, $q^{-1/5}H_{E_6}$ is a modular function on a
congruence subgroup.
\end{theorem}

The normalization agrees with
\[
-\frac1{20}-\frac{18/5}{24}=-\frac15.
\]
Both sides begin
\[
q^{-1/5}
\bigl(1+36q+240q^2+1144q^3+4275q^4+\cdots\bigr).
\]
We prove the identity in the next subsection.

\subsection{An explicit Durfee proof in type \texorpdfstring{$E_6$}{E6}}
\label{E6:durfee-proof}
We prove Theorem~\ref{thm:exceptional-E6} by passing from the
$E_6$ sum to an auxiliary seven-variable sum. Three finite
Durfee expansions of the former and two of the latter give a
common nine-variable sum. A translation identity for shifted
$A_6$ sums then gives the required parity decomposition.

Set
\begin{align*}
 Q_E(a,b,c,d,e,f)&=a^2+b^2+c^2+d^2+e^2+f^2-ab-bc-cd-de-cf,\\
 Q_A(\mathbf n)&=\sum_{i=1}^6n_i^2-\sum_{i=1}^5n_in_{i+1},\\
 s&=(1,-1,1,-1,1,-1),\qquad \ell(\mathbf n)=s\cdot\mathbf n,\\
 A_m(q)&=\sum_{\mathbf n\in\N^6}
       \frac{q^{Q_A(\mathbf n)+m\ell(\mathbf n)}}{\prod_{i=1}^6(q)_{n_i}}.
\end{align*}
Thus $Q_E$ labels the diagram as the chain $a-b-c-d-e$ with the extra
edge $c-f$. In particular,
\[
 H_{E_6}(q)=\sum_{a,b,c,d,e,f\ge0}
 \frac{q^{Q_E(a,b,c,d,e,f)}}{(q)_a(q)_b(q)_c(q)_d(q)_e(q)_f}.
\]

\begin{lemma}\label{E6:durfee-reduction}
With the notation above,
\begin{equation}\label{E6:eq:key}
 H_{E_6}(q)=\sum_{m\ge0}\frac{q^{m^2}}{(q)_m}A_m(q).
\end{equation}
\end{lemma}
\begin{proof}
We use the finite Durfee identity \eqref{arc:eq:durfee} in the form
\begin{equation}\label{E6:eq:durfee}
 \frac1{(q)_M(q)_N}
 =\sum_{k=0}^{\min(M,N)}
 \frac{q^{(M-k)(N-k)}}{(q)_{M-k}(q)_{N-k}(q)_k},
 \qquad M,N\ge0.
\end{equation}
When $M,N$ are themselves
summed over $\N$, the substitution $M=x+k$, $N=y+k$ turns all three new
variables into independent nonnegative integers. The quadratic exponent
acquires the additional term $xy$.

Introduce the auxiliary sum
\begin{equation}\label{E6:eq:aux}
 Z(q)=\sum_{m\ge0}\sum_{\mathbf n\in\N^6}
 \frac{q^{Q_A(\mathbf n)+m\ell(\mathbf n)+m^2}}
 {(q)_m\prod_{i=1}^6(q)_{n_i}}.
\end{equation}
We first prove $H_{E_6}=Z$ by expanding both sides into the same
nine-variable sum.

First we expand $H_{E_6}$.
Apply \eqref{E6:eq:durfee} successively to the following pairs of current
variables:
\[
 (b,f),\qquad (c,\text{first new variable}),\qquad
 (d,\text{second new variable}).
\]
More explicitly, after the three operations, the original six variables are
\begin{equation}\label{E6:eq:Esub}
 (a,\ b+u+v+w,\ c+v+w,\ d+w,\ e,\ f+u+v+w),
\end{equation}
where $a,b,c,d,e,f,u,v,w\ge0$ are now independent. The three Durfee factors
add $bf+cu+dv$ to the exponent. Hence
\begin{equation}\label{E6:eq:Eexpanded}
 H_{E_6}(q)=\sum_{a,b,c,d,e,f,u,v,w\ge0}
 \frac{q^{P_E}}{(q)_a(q)_b(q)_c(q)_d(q)_e(q)_f(q)_u(q)_v(q)_w},
\end{equation}
where
\[
 P_E=Q_E(a,b+u+v+w,c+v+w,d+w,e,f+u+v+w)+bf+cu+dv.
\]

Next we expand $Z$.
Apply \eqref{E6:eq:durfee} first to $(n_1,n_3)$, and then to $n_2$ and
the new variable introduced by the first operation. Relabel the final
nine variables so that the original variables are
\begin{equation}\label{E6:eq:Asub}
 \mathbf n=(f+u+v,\ a+f,\ b+f+u,\ c,\ d,\ e),
 \qquad m=w.
\end{equation}
For clarity, the first operation writes $n_1=v+\kappa$,
$n_3=b+\kappa$; the second writes $n_2=a+f$, $\kappa=u+f$.
The added Durfee terms are $bv$ and $au$, respectively. Therefore
\begin{equation}\label{E6:eq:Zexpanded}
 Z(q)=\sum_{a,b,c,d,e,f,u,v,w\ge0}
 \frac{q^{P_Z}}{(q)_a(q)_b(q)_c(q)_d(q)_e(q)_f(q)_u(q)_v(q)_w},
\end{equation}
where, with $\mathbf n$ as in \eqref{E6:eq:Asub},
\[
 P_Z=Q_A(\mathbf n)+w\ell(\mathbf n)+w^2+bv+au.
\]
Direct expansion gives the polynomial identity
\begin{equation}\label{E6:eq:poly}
 \begin{split}
 &Q_E(a,b+u+v+w,c+v+w,d+w,e,f+u+v+w)+bf+cu+dv\\
 &\quad=Q_A(f+u+v,a+f,b+f+u,c,d,e)\\
 &\qquad\quad+w\bigl((f+u+v)-(a+f)+(b+f+u)-c+d-e\bigr)
 +w^2+bv+au.
 \end{split}
\end{equation}
Thus \eqref{E6:eq:Eexpanded} and \eqref{E6:eq:Zexpanded} coincide term by term.

This proves \eqref{E6:eq:key}. All rearrangements are justified
coefficientwise, since each application of the finite Durfee
identity has only finitely many terms for fixed original indices.
Analytically, the auxiliary quadratic form has Gram matrix
$\left(\begin{smallmatrix}C&s\\s^{\mathsf T}&2\end{smallmatrix}\right)$,
where $C=C_{A_6}$, and is positive definite because
$s^{\mathsf T}C^{-1}s=12/7<2$. Thus the sums converge absolutely
for $0<|q|<1$.
\end{proof}

\subsubsection*{A translation identity for paired variables}
We give the argument for an arbitrary even path, since we also
need it for $E_8$. In the notation of Subsection~\ref{mod:sec:deletion}
put
\[
 B_r(z_1,\ldots,z_r)
 =\A_{2r}(z_1,z_1^{-1},\ldots,z_r,z_r^{-1}).
\]
\begin{lemma}\label{E8:translation}
For $r\ge1$ and $\ell\in\Z$ one has
\begin{align}
 B_r(q^{2\ell}z_1,\ldots,q^{2\ell}z_r)
 &=q^{-r\ell^2}(z_1\cdots z_r)^{-\ell}B_r(z_1,\ldots,z_r),
 \label{E8:translate}\\
 B_r(z_1,\ldots,z_r)&=B_r(z_r^{-1},\ldots,z_1^{-1}).
 \label{E8:reverse}
\end{align}
\end{lemma}
\begin{proof}
Put $e_0=e_{2r+1}=0$ and
$F_a=\A_{2r}(q^{a_1}z_1,q^{a_2}z_1^{-1},\ldots,
q^{a_{2r-1}}z_r,q^{a_{2r}}z_r^{-1})$.
For $0\le j\le r$ set
\[
 u_j=2\sum_{h=1}^j(e_{2h-1}-e_{2h}),\qquad
 X_j=F_{u_j+e_{2j}}+F_{u_j+e_{2j+1}}
        -F_{u_j+e_{2j}+e_{2j+1}}.
\]
In particular $X_0=F_0$ and $X_r=F_{u_r}$. At the adjacent
vertices $2j-1,2j$, equation \eqref{mod:shift} with the factors
$z_j,z_j^{-1}$ retained gives
\begin{align*}
 F_{u_{j-1}+e_{2j-2}}-F_{u_{j-1}+e_{2j-2}+e_{2j-1}}
   &=qz_j F_{u_j+e_{2j}},\\
 F_{u_j+e_{2j+1}}-F_{u_j+e_{2j}+e_{2j+1}}
   &=(qz_j)^{-1}F_{u_{j-1}+e_{2j-1}}.
\end{align*}
Thus $X_{j-1}=qz_jX_j$. Multiplying the factors proves
\eqref{E8:translate} for $\ell=1$. Iterating in either direction
gives the general formula, and reversing the path gives
\eqref{E8:reverse}.
\end{proof}

Here $A_m=B_3(q^m,q^m,q^m)$. In particular
$A_{m+2}=q^{-3(m+1)}A_m$, so for $j\ge0$ we have
\begin{equation}\label{E6:eq:parities}
 A_{2j}=q^{-3j^2}A_0,\qquad
 A_{2j+1}=q^{-3j(j+1)}A_1.
\end{equation}

\begin{proof}[Proof of Theorem~\ref{thm:exceptional-E6}]
Substitute \eqref{E6:eq:parities} into \eqref{E6:eq:key}. For $m=2j$,
\[
 q^{m^2}A_m=q^{4j^2}q^{-3j^2}A_0=q^{j^2}A_0.
\]
For $m=2j+1$,
\[
 q^{m^2}A_m=q^{4j^2+4j+1}q^{-3j(j+1)}A_1
 =q^{j(j+1)+1}A_1.
\]
Consequently,
\begin{equation}\label{E6:eq:main}
 H_{E_6}(q)
 =A_0(q)\sum_{j\ge0}\frac{q^{j^2}}{(q)_{2j}}
  +qA_1(q)\sum_{j\ge0}\frac{q^{j(j+1)}}{(q)_{2j+1}}.
\end{equation}
Denote the first and second terms by $S_{\mathrm{even}}$ and
$S_{\mathrm{odd}}$, respectively.

With $C_j^{(3)}$ as above, the known type $A$ identities give
\[
 A_0=q^{7/40}C_0^{(3)},\qquad
 A_1=q^{-23/40}C_3^{(3)};
\]
see \cite[Theorems 2.1 and 2.3]{WZ}, with reversal of the six coordinates
if the opposite alternating sign convention is used.
The $(3,5)$ fermionic formulas are
\[
 \sum_{j\ge0}\frac{q^{j^2}}{(q)_{2j}}
 =q^{1/40}\ch\Vir_{3,5}^{1,2},\qquad
 \sum_{j\ge0}\frac{q^{j(j+1)}}{(q)_{2j+1}}
 =q^{-9/40}\ch\Vir_{3,5}^{1,3};
\]
see \cite[Eq.~(4.5)]{BFJM}.
Both products in \eqref{E6:eq:main} consequently have the common prefactor
$q^{1/5}$, since
\[
 \frac7{40}+\frac1{40}=\frac15,
 \qquad 1-\frac{23}{40}-\frac9{40}=\frac15.
\]
Thus the two parity sectors satisfy
\begin{equation}\label{E6:sector-characters}
\begin{aligned}
q^{-1/5}S_{\mathrm{even}}
 &=C_0^{(3)}\ch\Vir_{3,5}^{1,2},\\
q^{-1/5}S_{\mathrm{odd}}
 &=C_3^{(3)}\ch\Vir_{3,5}^{1,3}.
\end{aligned}
\end{equation}
Adding these identities proves \eqref{E6:character-identity}.
The two products are characters of modules for the rational,
$C_2$-cofinite tensor product
$L_1(\mathfrak{sp}_6)\otimes\Vir_{3,5}$.
Its character representation has congruence kernel
\cite{DLN}; hence their sum is a modular function on a congruence
subgroup. This proves the modularity assertion as well.

\end{proof}

\subsection{The type \texorpdfstring{$E_8$}{E8} character and realizing modules}\label{E8:character}
Put
\[
\mathcal A=L_1(\mathfrak{osp}(1|8)),
\qquad
V_j=L_1(\mathfrak{sp}_8;\omega_j),
\qquad
\mathcal K=\mathcal W_{-49/11}(\mathfrak{sp}_8),
\]
where $\mathcal K$ is the simple principal $\mathcal W$-algebra.
There is a conformal embedding
\[
V_0\otimes\mathcal K\subset\mathcal A,
\]
with central charges
\[
c(\mathcal A)=\frac{56}{11},
\qquad c(V_0)=6,
\qquad c(\mathcal K)=-\frac{10}{11};
\]
see \cite{CL,CGL}.

In the module parametrization of \cite{CGL}, let
\[
M_j=\mathcal W_{-49/11}(\mathfrak{sp}_8;\omega_j,\mu),
\qquad
\mu=(1,1,1,1)
\]
in orthonormal $B_4$ coordinates; the notation denotes the
simple $\mathcal K$-module with the two labels of \cite{CGL},
not an affine highest weight module. Their lowest conformal weights are
\[
\begin{array}{c|ccccc}
j&0&1&2&3&4\\ \hline
h(M_j)&10/11&47/88&8/33&3/88&-1/11.
\end{array}
\]
Write $C_j^{(4)}=\operatorname{ch}V_j$ and
$\phi_j=\operatorname{ch}M_j$.

Let $\mathcal U$ be the untwisted $\mathcal A$-module with label
$\mu$, and let $\mathcal R$ be its parity-twisted spectral flow,
with spinorial label $(1/2,1/2,1/2,1/2)$. Their decompositions are
\[
\mathcal U\cong\bigoplus_{j=0}^4V_j\otimes M_j,
\qquad
\mathcal R\cong\bigoplus_{j=0}^4V_j\otimes M_{4-j}.
\]
Choose parity so that the summand indexed by $j$ has parity
$j\bmod2$. Then $\mathcal R^+$ and $\mathcal U^-$ are modules
for the even subalgebra $\mathcal A^+$. Set
\[
 \mathcal M_{E_8}:=\mathcal R^+\oplus\mathcal U^-.
\]
The realization uses its ordinary character.

\begin{theorem}\label{thm:exceptional-E8}
One has
\[
\begin{aligned}
q^{-10/33}H_{E_8}
&=\operatorname{ch}\mathcal R^+
  +\operatorname{ch}\mathcal U^-\\
&=C_0^{(4)}\phi_4+C_1^{(4)}\phi_1
  +C_2^{(4)}\phi_2+C_3^{(4)}\phi_3+C_4^{(4)}\phi_0.
\end{aligned}
\]
In particular, $q^{-10/33}H_{E_8}$ is a modular function on a congruence
subgroup.
\end{theorem}

Equivalently, the character is
\[
\frac12\left(
\operatorname{ch}\mathcal R+\operatorname{sch}\mathcal R
+\operatorname{ch}\mathcal U-\operatorname{sch}\mathcal U
\right).
\]
The lowest conformal weight of $\mathcal R^+\oplus\mathcal U^-$
is $-1/11$, so
\[
-\frac1{11}-\frac{56/11}{24}=-\frac{10}{33}.
\]
The two contributions begin
\[
\begin{aligned}
\operatorname{ch}\mathcal R^+
&=q^{-10/33}
  (1+64q+884q^2+6400q^3+\cdots),\\
\operatorname{ch}\mathcal U^-
&=q^{-10/33}
  (56q+776q^2+5920q^3+\cdots).
\end{aligned}
\]
Their sum is
\[
q^{-10/33}H_{E_8}
=q^{-10/33}
 (1+120q+1660q^2+12320q^3+\cdots).
\]
The proof below identifies the two parity sectors separately.
No vertex algebra extension structure on
$\mathcal R^+\oplus\mathcal U^-$ is asserted.

\subsection{The Durfee reduction in type \texorpdfstring{$E_8$}{E8}}
\label{E8:durfee-proof}
Label the $E_8$ diagram by the chain $a-b-c-d-e-g-h$ and the
additional edge $c-f$, and put
\[
 Q_E=a^2+b^2+c^2+d^2+e^2+f^2+g^2+h^2-ab-bc-cd-de-eg-gh-cf.
\]
Set $s=(1,-1,1,-1,1,-1,0,0)$ and
\[
 A_m=\sum_{\mathbf n\in\N^8}
 \frac{q^{Q_8(\mathbf n)+m s\cdot\mathbf n}}{\prod_i(q)_{n_i}}
 =B_4(q^m,q^m,q^m,1).
\]
\begin{proposition}
One has the exact identity
\begin{equation}\label{E8:durfee:reduction}
 H_{E_8}(q)=\sum_{m\ge0}\frac{q^{m^2}}{(q)_m}A_m(q).
\end{equation}
\end{proposition}
\begin{proof}
Fix $g,h$ in the two sums. In \eqref{E6:eq:Esub} and
\eqref{E6:eq:Asub} the variable $e=n_6$ is unchanged by all
five Durfee expansions. Hence the proof of
Lemma~\ref{E6:durfee-reduction} still applies after multiplying
both summands by
\[
 \frac{q^{g^2+h^2-eg-gh}}{(q)_g(q)_h}.
\]
Summing over $g,h$ gives \eqref{E8:durfee:reduction}.

For coefficientwise finiteness, let $C=C_{A_8}$. Direct calculation gives
\[
 C^{-1}s=\tfrac13(1,-1,0,-2,-1,-3,-2,-1)^T,
 \qquad s^TC^{-1}s=2.
\]
Consequently the auxiliary exponent is
\[
 m^2+Q_8(\mathbf n)+ms\cdot\mathbf n
 =\tfrac12(\mathbf n+mC^{-1}s)^TC(\mathbf n+mC^{-1}s).
\]
Since $(C^{-1})_{11}=8/9$ and $n_1\ge0$, this is at least
$9(n_1+m/3)^2/16\ge m^2/16$. Every bounded energy therefore
allows only finitely many $m$, and then finitely many $\mathbf n$.
\end{proof}

Define the two parity sectors
\[
 Z_\varepsilon(q)=\sum_{\substack{m\ge0\\m\equiv\varepsilon\ (2)}}
 \frac{q^{m^2}}{(q)_m}A_m(q),\qquad H_{E_8}=Z_0+Z_1.
\]

\subsection{The type \texorpdfstring{$E_8$}{E8} Hall--Littlewood evaluation}\label{E8:HL-proof}
For an alphabet $X$ define
\[
 O_m(X)=\sum_{a\ge0}\frac{q^a}{(q)_a}Q'_{(2^a,1^m)}(X;q),\qquad
 X_r(x)=(x,x^{-1},\ldots,x,x^{-1}),
\]
with $r$ pairs. Here $Q'_\lambda$ denotes the modified
Hall--Littlewood polynomial.

\begin{lemma}\label{E8:insertion}
For every $m\ge0$,
\begin{equation}\label{E8:refined-insertion}
 O_m(X_r(x))=
 q^{\binom m2}x^m B_r(q^m x^2,x^2,\ldots,x^2).
\end{equation}
\end{lemma}
\begin{proof}
In the proof of Lemma~\ref{mod:seed:HLnahm} take $N=2r$ and
$b=m$. Before specializing the alphabet at $1$, the $i$th skew
factor has the additional monomial
$X_i^{|\mu^{(i-1)}|-|\mu^{(i)}|}=X_i^{2r_i-k_{i-1}-k_i}$.
For $X=X_r(x)$ the product of these monomials is
\[
 X_1^{-m}\prod_i X_i^{2r_i}
 =x^{-m+2\sum_i(-1)^{i-1}r_i},
\]
since $X_iX_{i+1}=1$. It is independent of the internal $k_i$,
so the finite Durfee sums are unchanged. Setting $r_1=n_1+m$
and $r_i=n_i$ for $i>1$ leaves the factor
$x^{m+2\sum_i(-1)^{i-1}n_i}$, giving
\eqref{E8:refined-insertion}.
\end{proof}

\begin{proposition}\label{E8:sector-reduction}
For $\epsilon\in\{0,1\}$,
\begin{equation}\label{E8:sector-HL}
 Z_\epsilon=q^\epsilon
 \sum_{\substack{m\ge0\\m\equiv\epsilon\pmod2}}
 \frac{q^{m/2}}{(q)_m}O_m(X_4(q^{\epsilon/2})).
\end{equation}
\end{proposition}
\begin{proof}
Equation~\eqref{E8:reverse} gives $A_m=B_4(1,q^{-m},q^{-m},q^{-m})$.
If $m\equiv\epsilon\pmod2$, apply \eqref{E8:translate} with
$2\ell=m+\epsilon$. Then
\[
 B_4(q^{m+\epsilon},q^\epsilon,q^\epsilon,q^\epsilon)
 =q^{(m^2-\epsilon m-2\epsilon)/2}A_m.
\]
Formula \eqref{E8:refined-insertion} at $x=q^{\epsilon/2}$ now gives
the exact identity
\begin{equation}\label{E8:individual}
 q^{m^2}A_m=q^{m/2+\epsilon}O_m(X_4(q^{\epsilon/2})).
\end{equation}
Summation proves \eqref{E8:sector-HL}.
\end{proof}

\subsubsection*{Evaluation of the two specializations}
For generic $\mathbf x=(x_1,\ldots,x_4)$ let
$X=(x_1,x_1^{-1},\ldots,x_4,x_4^{-1})$ and put
\[
 K_\eta(\mathbf x)=
 \sum_{a,m\ge0}\frac{\eta^m q^{a+m/2}}{(q)_a(q)_m}
                  Q'_{(2^a,1^m)}(X;q),\qquad \eta\in\{1,-1\}.
\]
Write $K_\eta(x)$ when all $x_i=x$. Proposition
\ref{E8:sector-reduction} says
\begin{equation}\label{E8:K-sectors}
 Z_0=\frac{K_1(1)+K_{-1}(1)}2,\qquad
 Z_1=\frac q2\bigl(K_1(q^{1/2})-K_{-1}(q^{1/2})\bigr).
\end{equation}

We record the character evaluation, including the normalizations.
Write $C_j=C_j^{(4)}$. Let $C_j(\mathbf x)$ be the affine character with weight monomials
$\mathbf x^\nu$, and write $C_j(x)$ for its diagonal specialization.
\begin{lemma}\label{E8:K-character}
One has
\begin{equation}\label{E8:K-branch}
 K_\eta(x)=q^{10/33}\sum_{j=0}^4\eta^j C_j(x)\phi_{4-j}.
\end{equation}
Moreover,
\begin{equation}\label{E8:spectralflow}
 q\,C_j(q^{1/2})=C_{4-j}(1).
\end{equation}
\end{lemma}
\begin{proof}
For the first assertion put
\begin{align*}
 \Pi(\mathbf x)&=(q)_\infty^4
   \prod_i(qx_i^2,qx_i^{-2};q)_\infty
   \prod_{i<j}(qx_ix_j,qx_i/x_j,qx_j/x_i,q/(x_ix_j);q)_\infty,\\
 \Delta_C(\mathbf x)&=\prod_i(1-x_i^2)
                  \prod_{i<j}(x_i-x_j)(x_ix_j-1).
\end{align*}
Bartlett--Warnaar's identity \cite[Theorem~5.2, (5.6a)--(5.7)]{BW},
with their $m=1$, one parameter tending to infinity and the other
equal to $-\eta q^{1/2}$, gives
\begin{equation}\label{E8:weyl}
 K_\eta(\mathbf x)=
 \frac{\prod_i(-\eta q^{1/2}x_i,-\eta q^{1/2}/x_i;q)_\infty}
 {\Pi(\mathbf x)}
 \sum_{u\in\mathbb Z^4}\eta^{\sum_i u_i}
 q^{\frac{11}{2}\|u\|^2-4\sum_i u_i}
 \prod_i x_i^{11u_i}
 \frac{\Delta_C(\mathbf xq^u)}{\Delta_C(\mathbf x)}.
\end{equation}
For $\eta=1$ this is also \cite[Theorem~1.1, (1.4b)]{BW} for
$A_8^{(2)}$ and highest weight $2\Lambda_0$. The formula for
$\eta=-1$ follows by $\mathbf x\mapsto-\mathbf x$, since
$|(2^a,1^m)|\equiv m\pmod2$.

Expression \eqref{E8:weyl} is the normalized Weyl character of the
parity-twisted $L_1(\mathfrak{osp}(1|8))$-module $\mathcal R$.
Here are the parameter and denominator checks that specify this
identification. Its translation period is
$2(1+h^\vee_{\mathfrak{osp}(1|8)})=11$, and its shifted weight is
$\rho_C=(4,3,2,1)$. Its even denominator is $\Pi$, and its odd
creation operators have degrees $n+1/2$ and weights $\pm e_i$,
giving the eight numerator products in \eqref{E8:weyl}.
Equivalently, start with the ordinary module $\mathcal U$ of
highest weight $\mu=(1,1,1,1)$: its shifted weight is
\[
 \rho_B+\mu=(9/2,7/2,5/2,3/2).
\]
The substitution $x_i=q^{1/2}y_{5-i}^{-1}$ in the two equivalent
Weyl formulas of \cite[Lemmas~2.2--2.3]{BW} exchanges this weight
with $\rho_C$, since
\[
 \tfrac{11}{2}(1,1,1,1)-(1,2,3,4)=(9/2,7/2,5/2,3/2).
\]
The ordinary orthosymplectic denominator agrees with the $B$ form
of that formula by
\[
 \frac{(-qy;q)_\infty}{(qy^2;q)_\infty}
 =\frac1{(qy;q)_\infty(qy^2;q^2)_\infty},
\]
and the twisted denominator agrees with the $C$ form by
\[
 \frac{(-q^{1/2}x;q)_\infty}{(qx^2;q)_\infty}
 =\frac1{(q^{1/2}x;q)_\infty(q^2x^2;q^2)_\infty}.
\]
Inserting $\eta=-1$ gives the
supercharacter; its highest vector is even.

The ordinary module branching theorem of \cite[Theorem~4.2]{CGL}
gives $\mathcal U=\bigoplus_j V_j\otimes M_j$.
Spectral flow fixes the coset algebra and sends $V_j$ to $V_{4-j}$,
giving the displayed decomposition of $\mathcal R$. The central
charge is $56/11$, while
\[
 h(\mathcal U)=10/11,\qquad h(\mathcal R)=-1/11,\qquad
 h(\mathcal R)-\frac{56/11}{24}=-\frac{10}{33}.
\]
This fixes the prefactor in \eqref{E8:K-branch}. The central element
$-I$ acts on $V_j$ as $(-1)^j$, fixing the parity in that formula.

Finally, in the normalization $(e_i,e_i)=1/2$, the coweight
$H=e_1+e_2+e_3+e_4$ has squared norm $2$. The spectral flow
formula is $L_0\mapsto L_0+H_0+\|H\|^2/2=L_0+H_0+1$ at level
one. The induced symmetry of $C_4^{(1)}$ sends $j$ to $4-j$.
Taking traces gives \eqref{E8:spectralflow}. This also explains why
the factor $q$ in the second equation of \eqref{E8:K-sectors} is
necessary. Removable specializations are understood by analytic
continuation, or directly as characters after spectral flow.
\end{proof}

\begin{theorem}\label{E8:sector-identities}
The parity sectors in the Durfee reduction satisfy
\begin{align}
 q^{-10/33}Z_0&=C_0\phi_4+C_2\phi_2+C_4\phi_0
                  =\ch\mathcal R^+,\label{E8:even}\\
 q^{-10/33}Z_1&=C_1\phi_1+C_3\phi_3
                  =\ch\mathcal U^-.\label{E8:odd}
\end{align}
\end{theorem}
\begin{proof}
Use \eqref{E8:K-branch} in the first equation of \eqref{E8:K-sectors}.
The average retains precisely $j=0,2,4$, proving \eqref{E8:even}.
For the second equation, \eqref{E8:spectralflow} gives
\[
 q^{-10/33}Z_1=
 \sum_{\substack{0\le j\le4\\j\text{ odd}}}
 C_{4-j}\phi_{4-j}=C_1\phi_1+C_3\phi_3.
\]
This proves \eqref{E8:odd}. Every step is an identity of convergent
series, and hence an identity of their formal expansions.
\end{proof}

The first terms are
\[
 \begin{aligned}
 Z_0&=1+64q+884q^2+6400q^3+35130q^4+158464q^5+\cdots,\\
 Z_1&=56q+776q^2+5920q^3+33080q^4+151616q^5+\cdots.
 \end{aligned}
\]
Adding \eqref{E8:even} and \eqref{E8:odd} proves the character identity in
Theorem~\ref{thm:exceptional-E8}. Each product is a module character for
the rational, $C_2$-cofinite algebra
$L_1(\mathfrak{sp}_8)\otimes\mathcal W_{-49/11}(\mathfrak{sp}_8)$;
see \cite{CGL}. The congruence property of its character representation
\cite{DLN} proves the asserted modularity.

\section{Principal subspace characters in types \texorpdfstring{$B_n$ and $C_n$}{Bn and Cn}}
\label{Bn:sec}
For a non-simply laced simple Lie algebra $\mathfrak g_X$, write
$H_X(q)=\operatorname{Tr}_{W_X}q^{L_0}$ for the unnormalized character
of its level-one vacuum principal subspace. The grading is inherited
from $L_1(\mathfrak g_X)$. All affine and Virasoro module characters
below include their usual $q^{-c/24}$ factors.

\subsection{The fermionic sum and a theta series conjecture}
Number the roots of $B_n$ so that the last root is short. Butorac's
quasiparticle formula \cite[Theorem~4]{ButoracBC} specializes to
\begin{equation}\label{Bn:nahm}
 H_{B_n}(q)=
 \sum_{\substack{m_1,\ldots,m_{n-1}\ge0\\u\ge v\ge0}}
 \frac{q^{\sum_{i=1}^{n-1}m_i^2-
       \sum_{i=1}^{n-2}m_im_{i+1}+u^2+v^2-m_{n-1}(u+v)}}
 {\prod_{i=1}^{n-1}(q)_{m_i}\,(q)_{u-v}(q)_v}.
\end{equation}
In particular, $H_{B_n}=1+n^2q+O(q^2)$. Separating $u,v$ gives
\begin{equation}\label{Bn:reduction}
 H_{B_n}(q)=\sum_{u\ge v\ge0}
 \frac{q^{u^2+v^2}}{(q)_{u-v}(q)_v}
 \mathcal A_{n-1}(1,\ldots,1,q^{-u-v};q).
\end{equation}
Thus endpoint shifts of the type $A$ principal subspace character
provide a possible approach to the identities below.

Set $d_n=3n+4$ and $\delta^B_n=n(3n+1)/(24d_n)$. Consider the even
positive definite lattice
\[
 \Gamma_n=\{(\mathbf k,t)\in\mathbb Z^n\oplus\mathbb Z:
                       k_1+\cdots+k_n+4t=0\},\qquad
 ((\mathbf k,t),(\mathbf k',t'))=\mathbf k\cdot\mathbf k'+12tt'.
\]
It has rank $n$ and determinant $4d_n$. The vectors
\[
 \lambda_n=(-1/d_n,\ldots,-1/d_n;n/(4d_n)),\qquad
 \mu_n=\lambda_n+(2e_1;-1/2)
\]
belong to $\Gamma_n^*$. Put
$\Theta_{\Gamma_n+\lambda}=\sum_{x\in\Gamma_n+\lambda}q^{(x,x)/2}$.

\begin{conjecture}\label{Bn:theta-conj}
For every $n\ge2$,
\begin{equation}\label{Bn:theta}
 q^{-\delta^B_n}H_{B_n}(q)=
 \frac{\Theta_{\Gamma_n+\lambda_n}(\tau)
              -\Theta_{\Gamma_n+\mu_n}(\tau)}{\eta(\tau)^n}.
\end{equation}
\end{conjecture}
The right-hand side is a weight-zero congruence modular function.
An equivalent, unnormalized form of the conjecture is
\begin{equation}\label{Bn:coefficient}
 H_{B_n}(q)=[z^1]F(z;q)^nN(z;q),
\end{equation}
where
\[
 F(z;q)=(-z^{-1};q)_\infty(-zq;q)_\infty
       =\frac{\sum_{k\in\mathbb Z}z^kq^{k(k+1)/2}}{(q)_\infty},
 \quad
 N(z;q)=\sum_{t\in\mathbb Z}
   \bigl(z^{4t+1}q^{6t^2+3t}-z^{4t-1}q^{6t^2-3t}\bigr).
\]
Indeed, the two coefficient constraints are
$\sum k_i+4t=0$ and $\sum k_i+4t=2$; completing the square gives
\eqref{Bn:theta}. The coefficients of \eqref{Bn:nahm} and
\eqref{Bn:coefficient} agree through degrees
$25,40,20,30,15,25,15,12$ for $n=2,3,\ldots,9$, respectively.

\subsection{Diagonal cosets and the branching modules}
Write
\[
 \mathcal C_{r,j}=L_1(\mathfrak{sp}_{2r};\omega_j),\qquad
 C_j^{(r)}=\ch\mathcal C_{r,j}\quad(0\le j\le r),\qquad\omega_0=0.
\]
The relevant diagonal coset is
\begin{equation}\label{Bn:coset}
 \mathcal K^B_r=\operatorname{Com}\!\left(
 L_{r-4/3}(\mathfrak{sl}_2),
 L_r(\mathfrak{sl}_2)\otimes L_{-4/3}(\mathfrak{sl}_2)\right),
 \qquad c(\mathcal K^B_r)=-6+\frac{24}{(r+2)(3r+2)}.
\end{equation}
The simple diagonal affine algebra embeds at these levels
\cite[Theorem~6.1]{CFL}. Define its multiplicity spaces by
\begin{equation}\label{Bn:branching}
 L_r(\mathfrak{sl}_2;a\omega_1)\otimes L_{-4/3}(\mathfrak{sl}_2)
 =\bigoplus_{\substack{0\le b\le3r\\b\equiv a\ (2)}}
 L_{r-4/3}(\mathfrak{sl}_2;b\omega_1)\otimes\mathcal B^{(r)}_{a,b}.
\end{equation}
Here $0\le a\le r$; $\mathcal B^{(r)}_{a,b}$ denotes the full
multiplicity space, without an assertion of irreducibility over
$\mathcal K^B_r$. The ordinary admissible range is $0\le b\le3r$,
since $r-4/3=-2+(3r+2)/3$; complete reducibility of the diagonal
restriction follows from admissible category-$\mathcal O$
rationality \cite{ArakawaO}.

The character form of Conjecture~\ref{Bn:theta-conj} is as follows.
\begin{conjecture}
\label{Bn:char-conj}
For $r\ge1$, the even-rank identity is
\begin{equation}\label{Bn:even}
 q^{-\delta^B_{2r}}H_{B_{2r}}=
 \sum_{\substack{0\le j\le r\\j\equiv0\ (2)}}
 C_j^{(r)}\,\ch\mathcal B^{(r)}_{r-j,r}.
\end{equation}
For odd rank, put
\[
 \mathcal X_{r,j}=
 \bigoplus_{\substack{0\le b\le3r\\b\equiv r-j\ (2)}}
 \mathcal B^{(r)}_{r-j,b}\otimes
 \Vir_{3r+2,\,6r+7}^{b+1,\,2r+3}.
\]
Then
\begin{equation}\label{Bn:odd}
 q^{-\delta^B_{2r+1}}H_{B_{2r+1}}
       =\sum_{j=0}^r C_j^{(r)}\,\ch\mathcal X_{r,j}.
\end{equation}
Each indexed tensor product has multiplicity one.
\end{conjecture}
In the uniform notation, the realizing modules are
\[
 \mathcal M_{B_{2r}}
 =\bigoplus_{\substack{0\le j\le r\\j\equiv0\ (2)}}
   \mathcal C_{r,j}\otimes\mathcal B^{(r)}_{r-j,r},
 \qquad
 \mathcal M_{B_{2r+1}}
 =\bigoplus_{j=0}^r\mathcal C_{r,j}\otimes\mathcal X_{r,j}.
\]
These are ordinary modules over
$L_1(\mathfrak{sp}_{2r})\otimes\mathcal K^B_r$ in even rank, and
over its tensor product with $\Vir_{3r+2,6r+7}$ in odd
rank. The distinguished lowest spaces have dimension one. The
actual central charges and lowest weights are
\begin{equation}\label{Bn:charges}
 \begin{array}{c|cc}
 &c&h_{\min}\\\hline
 B_{2r}&2r-9+\dfrac{18}{3r+2}&-\dfrac{r}{3r+2}\\[4pt]
 B_{2r+1}&2r-11+\dfrac9{6r+7}&-\dfrac{11r+12}{4(6r+7)}.
 \end{array}
\end{equation}
In both cases $c-24h_{\min}=24\delta^B_n=n(3n+1)/(3n+4)$.
The conjecture concerns the characters of these modules.

We explain how the two branching formulas reduce to
\eqref{Bn:coefficient}. Write $\chi_{k,a}(z;q)$ for the normalized
affine $\mathfrak{sl}_2$ character with highest weight $a\omega_1$
and Cartan variable $z$. The spin branching rule \cite{Hasegawa}
reads
\[
 z^rF(z;q)^{2r}
   =q^{-r/6}\sum_{j=0}^r C_j^{(r)}(q)\chi_{r,r-j}(z;q).
\]
Indeed the two conformal weights in each product sum to $r/4$,
and the two central charges sum to $2r$. Set $p=3r+2$ and put
\[
 N_{p,3;b}(z;q)=\sum_{t\in\mathbb Z}
 \bigl(z^{2pt+b+1}q^{3pt^2+3(b+1)t}
       -z^{2pt-b-1}q^{3pt^2-3(b+1)t}\bigr).
\]
The admissible character formula \cite{KWAdmissible} gives
\[
 \frac{\chi_{r-4/3,b}}{\chi_{-4/3,0}}
 =q^{3(b+1)^2/(4p)-3/8}\frac{N_{p,3;b}}{N},
 \qquad N=N_{2,3;0}.
\]
Here the common affine denominator cancels. Applying
\eqref{Bn:branching} to the spin identity yields
\[
 z^rF^{2r}N
 =\sum_{j=0}^r\sum_{\substack{0\le b\le3r\\ b\equiv r-j\ (2)}}
 q^{e_b} C_j^{(r)}\,\ch\mathcal B^{(r)}_{r-j,b}\,N_{p,3;b},
 \qquad e_b=\frac{3(b+1)^2}{4p}-\frac38-\frac r6.
\]
The coefficient of $z^{r+1}$ selects $b=r$, hence even $j$, and
$e_r=\delta^B_{2r}$. In odd rank the additional factor $F$
gives the Rocha--Caridi numerator. Substituting the bilateral
expansion of $F$ and completing the square gives
\[
 [z^{r+1}] F N_{p,3;b}
  =q^{\delta^B_{2r+1}-e_b}\ch\Vir_{p,\,2p+3}^{b+1,\,2r+3}.
\]
This proves the equivalence with \eqref{Bn:coefficient} in both
parities. The constant coefficient in $q$ on the right of
\eqref{Bn:coefficient} is $[z^1](1+z^{-1})^n(z-z^{-1})=1$,
which also verifies the lowest multiplicities in the proposed modules.
For $r=1$, \eqref{Bn:even} is the known identity
$q^{-7/120}H_{B_2}=C_0^{(1)}\ch\Vir_{2,5}^{1,2}$
\cite[Section~6.3]{LiMilas}.

\subsection{A uniform factorization in type \texorpdfstring{$C_n$}{Cn}}
\label{Cn:sec}
Throughout this subsection $H_{C_n}=H_{C_n,1}$ and $H_{A_j}=H_{A_j,1}$
denote unshifted characters. We prove the following extension of
the rank-two identity of Li and the author
\cite[Section~6.3, equation~(34)]{LiMilas}.

\begin{theorem}\label{Cn:factorization}
For every $n\geq1$,
\begin{equation}\label{Cn:product}
 H_{C_n}(q)=H_{A_{n-1}}(q)H_{A_n}(q),\qquad H_{A_0}=1.
\end{equation}
For $n\geq2$, the two sides admit identical expansions after
$2n-3$ finite Durfee operations on each side.
\end{theorem}
\begin{proof}
The case $n=1$ is immediate. Suppose $n\geq2$.
The finite Durfee identity \eqref{arc:eq:durfee} gives the operation
\begin{equation}\label{Cn:durfee-operation}
 \sum_{U,V\geq0}\frac{q^{F(U,V)}}{(q)_U(q)_V}
 =\sum_{u,v,s\geq0}
   \frac{q^{F(u+s,v+s)+uv}}{(q)_u(q)_v(q)_s},
\end{equation}
with any additional summation indices held fixed. Denote this
operation by $\mathcal D(U,V;s)$: the new index is $s$, and the
residual indices replace $U,V$. We specify ordered sequences on
both sides of \eqref{Cn:product}.

Set $r=n-1$. The short simple roots are indexed by $1,\ldots,r$;
let $u_i,v_i$ be their charge one and charge two multiplicities,
and let $z$ be the charge one multiplicity of the long simple root.
The vacuum quasiparticle formula gives
\begin{equation}
H_{C_{r+1}}(q)
=\sum_{\mathbf u,\mathbf v,z\geq0}
\frac{q^{Q_C(\mathbf u,\mathbf v,z)}}
{(q)_z\prod_{i=1}^{r}(q)_{u_i}(q)_{v_i}},
\label{Cn:fermionic}
\end{equation}
where
\begin{align}
Q_C(\mathbf u,\mathbf v,z)
={}&\sum_{i=1}^{r}(u_i^2+2u_iv_i+2v_i^2)+z^2-z(u_r+2v_r)
\notag\\
&-\sum_{i=1}^{r-1}
\bigl(u_i u_{i+1}+u_i v_{i+1}+v_i u_{i+1}+2v_i v_{i+1}\bigr).
\label{Cn:quadratic}
\end{align}
This is the level-one formula of
\cite[Theorem~9]{ButoracBC}, written in independent charge
multiplicities; see also \cite[Section~1.4]{BKP}.
With $w_i=u_i+v_i$, this exponent is the $A_{2r+1}$ Cartan
quadratic form divided by two in the ordered variables
$(w_1,\ldots,w_r,z,v_r,\ldots,v_1)$, so it is positive definite.

For $\boldsymbol\alpha=(\alpha_1,\ldots,\alpha_r)$ and
$\boldsymbol\gamma=(\gamma_1,\ldots,\gamma_{r+1})$, put
\begin{equation}
Q_Z(\boldsymbol\alpha,\boldsymbol\gamma)
=\sum_{i=1}^{r}\alpha_i^2+\sum_{j=1}^{r+1}\gamma_j^2
-\sum_{i=1}^{r}\alpha_i\gamma_{i+1}
-\sum_{i=2}^{r}\alpha_i\gamma_{i-1}.
\label{Cn:zigzag}
\end{equation}
Its edges form the two disjoint paths
\[
\gamma_1,\alpha_2,\gamma_3,\alpha_4,\ldots
\qquad\text{and}\qquad
\alpha_1,\gamma_2,\alpha_3,\gamma_4,\ldots,
\]
with indices restricted to the displayed ranges of $\alpha$ and
$\gamma$. The path lengths in vertices are $r$ and $r+1$.
Consequently
\begin{equation}
\sum_{\boldsymbol\alpha,\boldsymbol\gamma\geq0}
\frac{q^{Q_Z(\boldsymbol\alpha,\boldsymbol\gamma)}}
{\prod_{i=1}^{r}(q)_{\alpha_i}\prod_{j=1}^{r+1}(q)_{\gamma_j}}
=H_{A_r}(q)H_{A_{r+1}}(q).
\label{Cn:zigzag-product}
\end{equation}

First apply
\[
\mathcal D(u_i,u_{i+1};p_i),\qquad i=r-1,r-2,\ldots,1.
\]
Call the residual $u$-indices $a_1,\ldots,a_r$ and set
$p_0=p_r=0$. Next apply
\[
\mathcal D(v_r,z;h_r),\quad
\mathcal D(v_{r-1},h_r;h_{r-1}),\quad\ldots,\quad
\mathcal D(v_1,h_2;h_1).
\]
For $r=1$ this list consists only of $\mathcal D(v_1,z;h_1)$.
Call the residual $v_i$ indices $b_i$, the residual $h_i$ indices
$c_i$ for $i\geq2$, set $c_1=h_1$, and call the residual $z$
index $c_{r+1}$. In terms of the final indices, the original ones
are
\begin{equation}
U_i=a_i+p_{i-1}+p_i,\qquad
V_i=b_i+\sum_{j=1}^{i}c_j,\qquad
Z=\sum_{j=1}^{r+1}c_j.
\label{Cn:C-substitution}
\end{equation}
The correction to the exponent introduced by the expansions is
\begin{equation}
R_C=\sum_{i=1}^{r-1}(a_i+p_{i-1})a_{i+1}
+\sum_{i=1}^{r}b_i c_{i+1}.
\label{Cn:C-correction}
\end{equation}
The first list contributes $r-1$ expansions and the second $r$.

Starting with \eqref{Cn:zigzag-product}, proceed in increasing order
$i=1,\ldots,r$. For $i\geq2$, first apply
$\mathcal D(\alpha_i,\gamma_{i-1};p_{i-1})$; then, for every
$i$, apply $\mathcal D(\alpha_i,\gamma_i;b_i)$.
Call the final residual indices $a_i,c_j$. The original product
indices are
\begin{equation}
A_i=a_i+b_i+p_{i-1},\qquad
G_i=c_i+b_i+p_i\quad(1\leq i\leq r),\qquad
G_{r+1}=c_{r+1},
\label{Cn:A-substitution}
\end{equation}
and the exponent correction is
\begin{equation}
R_Z=\sum_{i=1}^{r}a_i(c_i+p_i)
+\sum_{i=2}^{r}(a_i+b_i)c_{i-1}.
\label{Cn:A-correction}
\end{equation}
Again there are $r+(r-1)=2n-3$ expansions.

Lastly, we establish equality of the expanded sums.
Both expansions have the same unrestricted nonnegative indices
$a_i,b_i$ ($1\leq i\leq r$), $c_j$ ($1\leq j\leq r+1$),
and $p_i$ ($1\leq i\leq r-1$), and the same denominator
\begin{equation}
\Delta=
\prod_{i=1}^{r}(q)_{a_i}(q)_{b_i}
\prod_{j=1}^{r+1}(q)_{c_j}
\prod_{i=1}^{r-1}(q)_{p_i}.
\end{equation}
Their exponents agree by the following polynomial identity:
\begin{equation}
Q_C(\mathbf U,\mathbf V,Z)+R_C
=Q_Z(\mathbf A,\mathbf G)+R_Z.
\label{Cn:common-exponent}
\end{equation}
Here every quantity on both sides is given explicitly in
\eqref{Cn:quadratic}, \eqref{Cn:zigzag}, and
\eqref{Cn:C-substitution}--\eqref{Cn:A-correction}.
Thus \eqref{Cn:common-exponent} can be verified just by
expanding and collecting coefficients, for arbitrary $r$.
For a telescoping verification, put $S_0=0$ and
$S_i=\sum_{j=1}^{i}c_j$. The terms involving $S_i$ reduce using
\[
2S_i-S_{i-1}-S_{i+1}=c_i-c_{i+1}
\]
and
\[
2\sum_{i=1}^{r}S_i^2
-2\sum_{i=1}^{r-1}S_iS_{i+1}
+S_{r+1}^2-2S_rS_{r+1}
=\sum_{j=1}^{r+1}c_j^2.
\]
Substituting $U_i=a_i+p_{i-1}+p_i$ and $p_0=p_r=0$
then gives the right-hand side of
\eqref{Cn:common-exponent}.
It follows that both characters equal
\[
\sum_{\mathbf a,\mathbf b,\mathbf c,\mathbf p\geq0}
\frac{q^{Q_C(\mathbf U,\mathbf V,Z)+R_C}}{\Delta},
\]
proving \eqref{Cn:product}. All rearrangements
are coefficientwise legitimate: each step is a finite Durfee
expansion for fixed original indices, and the original quadratic
forms are positive definite.

\end{proof}

\subsubsection{Supercharacters and modularity}
Set $r=\lfloor n/2\rfloor$, $s=\lceil n/2\rceil$ and
\begin{equation}\label{Cn:VOA}
 \mathcal V^C_n=L_1(\mathfrak{sp}_{2r})\otimes
                    L_1(\mathfrak{osp}(1|2s)),\qquad
 c^C_n=\frac{n(n-1)}{n+3}+\frac{n(n+1)}{n+4},
\end{equation}
with a rank zero factor understood as $\mathbb C$.
Put $\mathcal M_{C_n}=\mathcal V^C_n$, its vacuum module.

\begin{corollary}\label{Cn:modularity}
For every $n\geq1$,
\begin{equation}\label{Cn:supercharacter}
 q^{-c^C_n/24}H_{C_n}(q)=\operatorname{sch}\mathcal V^C_n(\tau).
\end{equation}
In particular, this normalization of $H_{C_n}$ is a weight-zero
modular function on a congruence subgroup, holomorphic on the
upper half-plane and meromorphic at the cusps.
\end{corollary}
\begin{proof}
Apply the known identities \eqref{intro:Aeven} and
\eqref{intro:Aodd} to the two consecutive ranks $n-1,n$ in
Theorem~\ref{Cn:factorization}. Their central charges add to
$c^C_n$, and their product is the vacuum supercharacter in
\eqref{Cn:supercharacter}. The type $A$ modularity results
\cite{Stoyanovsky,WZ,CG} imply the assertion on the intersection
of the congruence subgroups for the two factors.
\end{proof}

Both factors are vacuum modules, and their degree-one
superdimension is $r(2r+1)+s(2s-1)=n^2$, as required by the
number of positive roots of $C_n$. For example,
\[
 H_{C_3}=1+9q+34q^2+95q^3+244q^4+O(q^5),\qquad
 H_{C_4}=1+16q+102q^2+413q^3+1412q^4+O(q^5).
\]
Equation~\eqref{Cn:supercharacter} is a trace identity.
It does not identify the principal subspace with the displayed
affine vertex superalgebra or imply classical freeness.

\subsection{Evidence for classical freeness in type \texorpdfstring{$C_n$}{Cn}}
\label{Cn:classical}
Let $W_n=W_{C_n}(\Lambda_0)$ be the full principal subspace and
$R_n=W_n/C_2(W_n)$. By Theorem~\ref{Cn:factorization}, the
canonical surjection
\begin{equation}\label{Cn:arc-map}
 \psi_n:J_\infty(R_n)\twoheadrightarrow\gr^{\rm Li}W_n
\end{equation}
is an isomorphism precisely when
$\Hilb_q J_\infty(R_n)=H_{A_{n-1}}H_{A_n}$.
The following results give evidence for this equality.
Give each jet $x_{ij}^{(a)}$ polynomial degree one and conformal
weight $a+1$; on the associated graded principal subspace,
polynomial degree is conformal weight minus Li degree.

\begin{proposition}\label{Cn:quadratic-injectivity}
For every $n\geq1$, the map $\psi_n$ is injective in polynomial
degrees zero, one, and two, in every conformal weight. With
$M=n^2$ and $s_n=n(n+1)^2(n+2)/12$, the degree-two Hilbert series is
\begin{equation}\label{Cn:quadratic-series}
 \Hilb_q(J_\infty(R_n))_{[2]}
 =\frac{q^2}{2}\left(\frac{M^2}{(1-q)^2}
                    +\frac{M}{1-q^2}\right)
  -\frac{s_nq^2}{1-q}.
\end{equation}
\end{proposition}
\begin{proof}
Use a symplectic basis in which $i$ is paired with $2n+1-i$.
Under $\mathfrak{sp}_{2n}\cong\operatorname{Sym}^2\mathbb C^{2n}$,
the positive root currents have labels $x_{ij}=x_{ji}$ with
$i\le j$ and $i+j\le2n$. In the free fermion realization their
symbols are $u_i v_j+u_j v_i$, where $u_i,v_i$ are exterior
generators. The inclusion into the full affine algebra induces a
map on Li associated gradeds. To bound the kernel of $\psi_n$ we
may compose with this map.

For the full set of symmetric generators the quadratic relations
are spanned by
\begin{equation}\label{Cn:quad-rel}
 x_{ij}x_{kl}+x_{ik}x_{jl}+x_{il}x_{jk},
 \qquad i\le j\le k\le l,
\end{equation}
and their jet coefficients. Indeed at jet order zero the kernel
is the $\operatorname{Sym}^4$ summand of
$\operatorname{Sym}^2(\operatorname{Sym}^2\mathbb C^{2n})$.
The exterior symbols annihilate this summand and are nonzero
on the other irreducible summand of shape $(2,2)$, as seen from
$x_{11}x_{22}$. The assertion for jets follows from
\cite[Theorem~3.1(2) and Corollary~6.2]{LinshawSong}.

For a fixed index multiset and jet order there is just one
relation in this list. If $k+l>2n$, the term involving $x_{kl}$
prevents it from belonging to the positive root polynomial ring.
If $k+l\le2n$, no two of the four indices are symplectically
paired. Hence the corresponding normally ordered relation holds
already in $W_n$, since there are no fermion contractions.
Its jet coefficients therefore vanish in $J_\infty(R_n)$.
This proves injectivity in degree two. Degrees zero and one are
immediate from the same realization. There are
$\sum_{k=1}^n\binom{k+1}{2}(2n-2k+1)=s_n$ such multisets.
Each contributes one relation in each weight at least two,
giving \eqref{Cn:quadratic-series}.
\end{proof}

\begin{proposition}\label{Cn:C3-certificate}
For $n=3$,
\begin{equation}\label{Cn:C3-presentation}
 \Hilb_t R_3=1+9t+25t^2+25t^3+9t^4+t^5,
\end{equation}
and $\psi_3$ is an isomorphism in conformal weights at most eleven.
\end{proposition}
\begin{proof}
We give the relations and the finite rank calculation. Let $I$
be generated by the twenty quadrics \eqref{Cn:quad-rel} with
$k+l\le6$, the eight monomials
\[
 x_{13}x_{15}^2,\quad x_{14}^3,\quad x_{14}^2x_{15},\quad
 x_{14}^2x_{24},\quad x_{14}x_{15}^2,\quad
 x_{14}x_{24}^2,\quad x_{15}^3,\quad x_{24}^3,
\]
and the six cubics
\[
\begin{gathered}
 x_{12}x_{15}^2,\quad x_{13}x_{14}^2,\quad
 x_{13}x_{14}x_{15},\quad x_{23}x_{24}^2,\\
 x_{14}^2x_{23}+2x_{13}x_{14}x_{24},\qquad
 x_{13}x_{24}^2+2x_{14}x_{23}x_{24}.
\end{gathered}
\]
Each of the eight monomials contains an index three times and
has no symplectically paired indices, so its normally ordered
product vanishes by exterior multiplication. The six remaining
relations follow by applying the zero mode of $x_{22}$ to
$x_{15}^3$, and that of $x_{33}$ to
$x_{14}^3,x_{14}^2x_{15},x_{24}^3,x_{14}^2x_{24},x_{14}x_{24}^2$,
respectively. Up to nonzero scalars these modes replace the index
$5$ by $2$ and $4$ by $3$, acting by derivations. Consequently,
with $A=\mathbb C[x_{ij}:i\le j,\ i+j\le6]/I$, we have surjections
\[
 J_\infty(A)\longrightarrow J_\infty(R_3)
              \xrightarrow{\ \psi_3\ }\gr^{\rm Li} W_3.
\]

For reproducibility, the following are upper bounds on the first
space, obtained by row reduction modulo $1009$. The last row
counts monomials of jet order zero among the surviving columns.
\[
\begin{array}{c|rrrrrrrrrrrr}
 h&0&1&2&3&4&5&6&7&8&9&10&11\\ \hline
 \text{weight }h&1&9&34&95&244&572&1238&2549&5027&9552&17613&31617\\
 \text{order zero}&1&9&25&25&9&1&0&0&0&0&0&0
\end{array}
\]
Here is an algorithm for the table. Starting with the basis
$\{1\}$, form in weight $h$ the distinct columns $Xb$ for every
jet variable $X$ and every retained monomial $b$ of weight
$h-\mathrm{wt}(X)$. Impose the rows
\[
 X\,\mathrm{red}(Yb)-Y\,\mathrm{red}(Xb),\qquad
 [t^{h-\deg f}]\, f\bigl(x_{ij}(t)\bigr)
\]
for all pairs of jet variables and retained $b$ of the required
weight in the first expression, and all listed generators $f$
in the second. Here $\mathrm{red}$ uses the previously computed
reductions, $x_{ij}(t)=\sum_{a\ge0}x_{ij}^{(a)}t^a$, and in the
second expression one reduces each partial product before
multiplying by the next variable. Row reduce and retain the
nonpivot columns. For example, in weight eleven, ordering sorted
tuples of $(a,i,j)$ lexicographically with largest pivot first
gives $163235$ columns and rank $131618$.

These rows hold in the quotient, and the columns span by induction.
The calculation gives upper bounds in characteristic zero because
the original jet relations have integral coefficients and reduction
modulo a prime cannot increase their rank. The first row agrees
with $H_{A_2}H_{A_3}$ through $q^{11}$. Hence both surjections
are isomorphisms in these weights, also in each jet order.
The order zero part of $J_\infty(R_3)$ is $R_3$, which is
generated in degree one. Its vanishing in degree six therefore
proves \eqref{Cn:C3-presentation}.
\end{proof}

The cases $n=1,2$ are classically free by the type $A$ result and
\cite[Corollary~6.4]{LiMilas}, respectively.

\begin{conjecture}\label{Cn:classical-conjecture}
For every $n\geq1$, the level-one principal subspace
$W_{C_n}(\Lambda_0)$ is classically free. Equivalently,
\[
 \Hilb_q J_\infty(R_n)=H_{A_{n-1}}(q)H_{A_n}(q).
\]
\end{conjecture}

\section{Principal subspace character identities for types \texorpdfstring{$F_4$ and $G_2$}{F4 and G2}}
\label{FGT:sec}

\subsection{A character identity for \texorpdfstring{$F_4$}{F4}}
For $F_4$, number the first two roots long and the last two short.
The level-one formula of \cite{ButoracKozic} is
\begin{equation}\label{F4:fermionic}
 H_{F_4}(q)=
 \sum_{\substack{a,b\ge0\\u\ge v\ge0\\w\ge x\ge0}}
 \frac{q^{a^2+b^2+u^2+v^2+w^2+x^2-ab-b(u+v)-uw-vx}}
 {(q)_a(q)_b(q)_{u-v}(q)_v(q)_{w-x}(q)_x}.
\end{equation}
It begins
\[
 H_{F_4}=1+24q+128q^2+533q^3+1752q^4+5207q^5+O(q^6).
\]
Let $A_0=\ch L_1(\mathfrak{sl}_2)$ and
$A_1=\ch L_1(\mathfrak{sl}_2;\omega_1)$, and retain
$C_j^{(2)}=\ch L_1(\mathfrak{sp}_4;\omega_j)$.

\begin{theorem}\label{thm:main}
Define
\[
 \theta_0=\sum_{k\in\mathbb Z}q^{k^2},\qquad
 \theta_1=\sum_{k\in\mathbb Z}q^{k(k+1)},
\]
\[
 V_e=\sum_{h\ge0}\frac{q^{h^2}}{(q;q)_{2h}},\qquad
 V_o=\sum_{h\ge0}\frac{q^{h(h+1)}}{(q;q)_{2h+1}}.
\]
Then
\begin{align}\label{eq:main}
 H_{F_4}
 &=\frac{(-q^{1/2};q)_\infty^5+(q^{1/2};q)_\infty^5}
 {2(q;q)_\infty}\theta_0V_e\notag\\
 &\quad+\frac{q^{1/2}\bigl((-q^{1/2};q)_\infty^5-(q^{1/2};q)_\infty^5\bigr)}
 {2(q;q)_\infty}\theta_1V_o.
\end{align}
Equivalently, if $\mathcal E$ retains the integral powers of $q$ and
\[
 H_{T_3}(q)=\sum_{a,b,c\ge0}
 \frac{q^{a^2+b^2+c^2/2-ab-bc}}{(q;q)_a(q;q)_b(q;q)_c},
\]
then
\begin{equation}\label{eq:tadpole}
 H_{F_4}=\mathcal E\bigl({(-q^{1/2};q)_\infty^4}H_{T_3}\bigr).
\end{equation}
\end{theorem}

\subsection{The level-two \texorpdfstring{$A_2$}{A2} difference equation}

Set
\begin{equation}\label{eq:Gdef}
 \G(z,w)=\sum_{u\ge v\ge0,\,a\ge c\ge0}
 \frac{z^{u+v}w^{a+c}q^{u^2+v^2+a^2+c^2-ua-vc}}
 {(q;q)_{u-v}(q;q)_v(q;q)_{a-c}(q;q)_c}.
\end{equation}
This is the charge-graded principal subspace character of the vacuum module for
$\widehat{\mathfrak{sl}}_3$ at level two.

\begin{lemma}\label{lem:qd}
One has
\begin{align}\label{eq:qd}
 \G(z,w)={}&(1-zw)\G(qz,w)
 -\frac{q^2z}{w}(1-zw)\G(q^2z,w/q)
 +\frac{q^2z}{w}\G(q^2z,w/q^2).
\end{align}
The apparent negative powers of $w$ cancel.
\end{lemma}
\begin{proof}
Let $\G_1$ and $\G_2$ denote the normalized principal subspace
characters of highest weights $\Lambda_0+\Lambda_1$ and
$\Lambda_0+\Lambda_2$, respectively. Calinescu's level-two recursions
\cite[Theorem 4.2, equations (4.55)--(4.60)]{Calinescu} give the following
relations. The presentation results used in that paper, initially
conjectural there, were subsequently proved by Sadowski
\cite{Sadowski}; thus these recursions are unconditional.
\begin{align*}
 \G(z,w)-\G_1(z,w)&=q^2z^2\G(q^2z,w/q),\\
 \G(z,w)-\G_2(z,w)&=q^2w^2\G(z/q,q^2w),\\
 \G_1(z,w)-\G(qz,w)
 &=\frac{q^2z}{w}\bigl(\G_2(q^2z,w/q^2)-\G(q^2z,w/q)\bigr).
\end{align*}
The fermionic formula (4.69) there identifies the vacuum character with
\eqref{eq:Gdef}. Substitute the second displayed relation into the third,
and eliminate $\G_1$ using the first. The resulting identity is
\eqref{eq:qd}.
\end{proof}

\subsection{A finite expansion of the shifted coefficients}

For $m\ge0$ and $d\in\mathbb Z$ put
\[
 f_{m,d}=[z^d]\G(z,q^{-m}/z).
\]
Here coefficient extraction refers to the Laurent expansion on
$\mathbb C^\times$. For fixed $0<q<1$ all the defining sums converge.

\begin{lemma}\label{lem:finite}
For $m\ge0$ and $d\in\mathbb Z$,
\begin{align}\label{eq:finite}
 f_{m,d}
 ={}&\frac{(q;q)_m}{{(q;q)_\infty}}
 \sum_{\substack{i,j,s,x\ge0\\i+j+s+2x=m}}
 \frac{q^{\{d^2-m^2+i^2+j^2+s^2+(m+i-j)d\}/2}}
 {(q;q)_i(q;q)_j(q;q)_s(q;q)_x}
 \sum_{\substack{r\ge0\\r+s\equiv d\ (2)}}
 \frac{q^{(r^2-rs)/2}}{(q;q)_r}.
\end{align}
The last sum is an even or odd part of Euler's product. In particular,
all sums except this explicitly evaluable Euler sum are finite.
\end{lemma}

\begin{proof}
We give the generating function argument, including the point that makes
the expansion finite. For $\eps\in\{0,1\}$ define
\begin{align}\label{eq:Phi}
 \Phi_{m,\eps}(X)
 =\frac1{(q;q)_\infty}\sum_{\substack{r,s,x\ge0\\r+s\equiv\eps\ (2)}}
 &\frac{X^{s+2x}q^{\{(s+2x)^2+r^2+s^2-rs\}/2-m(s+2x)}}
 {(q;q)_r(q;q)_s(q;q)_x}\\[-2pt]
 &\hspace{-8mm}\cdot(Xq^{(s+2x-r)/2+1};q)_\infty.\notag
\end{align}
This is analytic near $X=0$, indeed entire. To see the convergence,
write $M=s+2x$. On a bounded set of $X$ the last product grows at most
like $q^{-(r-M)_+^2/8-O(r+M+1)}$; the remaining quadratic exponent,
after this subtraction, is bounded below by a positive constant times
$r^2+s^2+M^2$, up to linear terms. This gives local uniform
convergence. Its coefficient of $X^j$ involves only $s+2x\le j$,
followed by an absolutely convergent Gaussian sum over $r$.

In \eqref{eq:Gdef} set $a+c=s+2x$, $a-c=s$, $c=x$, and
$u-v=r$. The condition $(u+v)-(a+c)=d$ gives
$v=(d+s+2x-r)/2$. The identity
\[
 \frac1{(q;q)_v}=\frac{(q^{v+1};q)_\infty}{{(q;q)_\infty}}
\]
also encodes the restriction $v\ge0$, since the numerator vanishes for
negative integral $v$. Consequently,
\begin{equation}\label{eq:coeffPhi}
 f_{m,d}=q^{d^2/2}\Phi_{m,\eps}(q^{d/2}),\qquad d\equiv\eps\pmod2.
\end{equation}

Apply \eqref{eq:qd} on $zw=q^{-m}$ and extract $z^d$. After
\eqref{eq:coeffPhi} this yields
\begin{align}\label{eq:Phirec}
 \Phi_{m,\eps}(X)-q^m\Phi_{m,\eps}(X/q)
 =(1-q^{-m})\bigl(X^2\Phi_{m-1,\eps}(X)
             -q^m\Phi_{m-1,\eps}(X/q)\bigr).
\end{align}
For $m=0$ the right side is zero. Initially the equation holds at
$X=q^{d/2}$ for all sufficiently large $d\equiv\eps\pmod2$; analyticity
at zero proves the displayed analytic identity.
Writing $\Phi_{m,\eps}(X)=\sum_{j\ge0}c_{m,\eps,j}X^j$ gives
\begin{equation}\label{eq:crec}
 (1-q^{m-j})c_{m,\eps,j}
 =(1-q^{-m})\bigl(c_{m-1,\eps,j-2}-q^{m-j}c_{m-1,\eps,j}\bigr).
\end{equation}
Thus $\Phi_{0,\eps}$ is constant, and induction gives
$\deg\Phi_{m,\eps}\le2m$: for $j>2m$ both coefficients on the
right vanish and $1-q^{m-j}\ne0$. Notice that the equation at $j=m$
is not used to determine a coefficient; no initial condition is being
assumed at this singular index.

Introduce
\[
 \mathcal F_\eps(t,X)=
 \sum_{m\ge0}\frac{q^{m^2/2}t^m}{(q;q)_m}X^{-m}\Phi_{m,\eps}(X).
\]
Multiplying \eqref{eq:Phirec} by $q^{m^2/2}t^mX^{-m}/(q;q)_m$
and summing gives
\[
 (1+tXq^{-1/2})\mathcal F_\eps(t,X)
 =(1+tX^{-1}q^{1/2})\mathcal F_\eps(t,X/q).
\]
It follows that
\begin{equation}\label{eq:generating}
 \mathcal F_\eps(t,X)=C_\eps(t)
                (-tXq^{1/2},-tX^{-1}q^{1/2};q)_\infty.
\end{equation}
Indeed, after division by the displayed product each coefficient of
$t$ is a Laurent polynomial invariant under $X\mapsto X/q$,
and hence is constant.

To determine $C_\eps$, substitute \eqref{eq:Phi} in $\mathcal F_\eps$,
write $M=s+2x$, and sum over $m$ by Euler's identity. Use
\[
 \frac{(-tq^{1/2-M}/X;q)_\infty}{(-tq^{1/2}/X;q)_\infty}
 =\left(\frac tX\right)^M q^{-M^2/2}(-Xq^{1/2}/t;q)_M.
\]
After canceling $(-tq^{1/2}/X;q)_\infty$ in
\eqref{eq:generating}, we obtain
\begin{align*}
 C_\eps(t)(-tXq^{1/2};q)_\infty
 =\frac1{(q;q)_\infty}\sum_{\substack{r,s,x\ge0\\r+s\equiv\eps\ (2)}}
 \frac{t^{s+2x}q^{(r^2+s^2-rs)/2}}{(q;q)_r(q;q)_s(q;q)_x}
 (-Xq^{1/2}/t;q)_{s+2x}
 (Xq^{(s+2x-r)/2+1};q)_\infty.
\end{align*}
This equality admits coefficientwise specialization at $X=0$.
For clarity, $t^M(-Xq^{1/2}/t;q)_M$ is a polynomial in $t,X$;
a fixed coefficient of $t^aX^b$ in the right side involves only
$M\le a+b$. Therefore
\begin{equation}\label{eq:C}
 C_\eps(t)=\frac1{{(q;q)_\infty}(t^2;q)_\infty}
 \sum_{\substack{r,s\ge0\\r+s\equiv\eps\ (2)}}
 \frac{t^s q^{(r^2+s^2-rs)/2}}{(q;q)_r(q;q)_s}.
\end{equation}
Expanding the two Euler products in \eqref{eq:generating} and
$(t^2;q)_\infty^{-1}$ in \eqref{eq:C}, and comparing $t^m$, gives
\eqref{eq:finite} through \eqref{eq:coeffPhi}.
\end{proof}

\subsection{A Durfee summation and parity separation}

Define three bilateral series
\begin{align}\label{eq:ABC}
 A&=\sum_{\ell\in\mathbb Z}q^{\ell^2}
                  (-q^{1/2-\ell};q)_\infty,\notag\\
 B&=\sum_{\ell\in\mathbb Z}q^{\ell^2}
                  (q^{1/2-\ell};q)_\infty,\\
 C&=\sum_{\ell\in\mathbb Z}q^{\ell(\ell+1)}
                  (-q^{-\ell};q)_\infty.\notag
\end{align}
We will prove first that
\begin{align}\label{eq:intermediate}
 H_{F_4}
 ={}&\frac{(-q^{1/2};q)_\infty+(q^{1/2};q)_\infty}{4(q;q)_\infty}
 \bigl((-q^{1/2};q)_\infty^4A+(q^{1/2};q)_\infty^4B\bigr)\notag\\
 &+\frac{q^{1/2}(-q;q)_\infty^4}{(q;q)_\infty}
 \bigl((-q^{1/2};q)_\infty-(q^{1/2};q)_\infty\bigr)C.
\end{align}

By symmetry of $\G$,
\[
 H_{F_4}=
 \sum_{a,b\ge0}\frac{q^{a^2+b^2-ab}}{(q;q)_a(q;q)_b}
                 \G(1,q^{-b})
 =\sum_{a,b\ge0}\sum_{d\in\mathbb Z}
        \frac{q^{a^2+b^2-ab}}{(q;q)_a(q;q)_b}f_{b,d}.
\]
Insert \eqref{eq:finite}, set $b=i+j+s+2x$, and put
\[
 N=s+2x,\qquad k=d+i,\qquad c=a-j.
\]
The exponent becomes
\[
 j(j+c)+c^2-c(i+N)+\frac{i^2+Ni+N^2+k^2+Nk+r^2+s^2-rs}{2}.
\]
The condition on $r$ becomes $i+r\equiv k+s\pmod2$.
The only remaining dependence on $j$ is
\[
 \sum_{j\ge\max(0,-c)}
       \frac{q^{j(j+c)}}{(q;q)_j(q;q)_{j+c}}=\frac1{(q;q)_\infty},
\]
the Durfee rectangle identity. Consequently
\begin{align}\label{eq:afterDurfee}
 H_{F_4}=\frac1{(q;q)_\infty^2}\sum_{s,x\ge0}
 \frac{q^{N^2/2+s^2/2}}{(q;q)_s(q;q)_x}
 \sum_{c,k\in\mathbb Z}q^{c^2-cN+k^2/2+Nk/2}\notag\\
 \times\sum_{\substack{i,r\ge0\\i+r\equiv k+s\ (2)}}
 \frac{q^{i^2/2+(N/2-c)i+r^2/2-sr/2}}{(q;q)_i(q;q)_r}.
\end{align}
The last sum, by Euler's identity and parity projection, is
\begin{align}\label{eq:parityEuler}
 \frac12\Bigl[
 &(-q^{(N+1)/2-c};q)_\infty(-q^{(1-s)/2};q)_\infty\notag\\
 &+(-1)^{k+s}(q^{(N+1)/2-c};q)_\infty
                       (q^{(1-s)/2};q)_\infty\Bigr].
\end{align}

We record the two parity calculations to keep all powers of $q$
and factors of two explicit. If $s=2h$, put $M=h+x$,
$c=M+\ell$, and $k=t-M$. Use
\[
 (-q^{1/2-h};q)_\infty={(-q^{1/2};q)_\infty}q^{-h^2/2}(-q^{1/2};q)_h,
\]
\[
 (q^{1/2-h};q)_\infty=(-1)^h{(q^{1/2};q)_\infty}q^{-h^2/2}(q^{1/2};q)_h.
\]
The remaining $h,x$ exponent is $2h^2+hx+x^2/2$.
Summing $x$ cancels the finite products, since
\[
 \sum_{x\ge0}\frac{q^{x^2/2+hx}}{(q;q)_x}
 =\frac{{(-q^{1/2};q)_\infty}}{(-q^{1/2};q)_h},\qquad
 \sum_{x\ge0}\frac{(-1)^xq^{x^2/2+hx}}{(q;q)_x}
 =\frac{{(q^{1/2};q)_\infty}}{(q^{1/2};q)_h}.
\]
Thus the even-$s$ contribution to \eqref{eq:afterDurfee} is
\[
 \frac1{2(q;q)_\infty^2}\sum_{h\ge0}\frac{q^{2h^2}}{(q;q)_{2h}}
 \left((-q^{1/2};q)_\infty^2A\sum_tq^{t^2/2}
       +(q^{1/2};q)_\infty^2B\sum_t(-1)^tq^{t^2/2}\right).
\]
Euler's identity and Jacobi's triple product give
\begin{align*}
 \sum_{h\ge0}\frac{q^{2h^2}}{(q;q)_{2h}}
 &=\frac{(-q^{1/2};q)_\infty+(q^{1/2};q)_\infty}{2},\\
 \sum_{t\in\mathbb Z}q^{t^2/2}
 &=(q;q)_\infty(-q^{1/2};q)_\infty^2,\\
 \sum_{t\in\mathbb Z}(-1)^tq^{t^2/2}
 &=(q;q)_\infty(q^{1/2};q)_\infty^2.
\end{align*}
The even-$s$ contribution is therefore
\[
 \frac{(-q^{1/2};q)_\infty+(q^{1/2};q)_\infty}{4(q;q)_\infty}
 \bigl((-q^{1/2};q)_\infty^4A+(q^{1/2};q)_\infty^4B\bigr).
\]

If $s=2h+1$, the second term of \eqref{eq:parityEuler} is zero.
Put $M=h+x$, $c=M+1+\ell$, and $k=t-M$, and use
\[
 (-q^{-h};q)_\infty=2{(-q;q)_\infty}q^{-h(h+1)/2}(-q;q)_h.
\]
The remaining $h,x$ exponent is
$2h(h+1)+hx+x(x+1)/2+1$. The sum over $x$ is
${(-q;q)_\infty}/(-q;q)_h$. The odd-$s$ contribution is consequently
\[
 \frac{q(-q;q)_\infty^2}{(q;q)_\infty^2}C
 \left(\sum_tq^{t(t+1)/2}\right)
 \left(\sum_{h\ge0}\frac{q^{2h(h+1)}}{(q;q)_{2h+1}}\right).
\]
Since
\[
 \sum_tq^{t(t+1)/2}=2{(q;q)_\infty}(-q;q)_\infty^2,\qquad
 \sum_{h\ge0}\frac{q^{2h(h+1)}}{(q;q)_{2h+1}}
 =\frac{{(-q^{1/2};q)_\infty}-{(q^{1/2};q)_\infty}}{2q^{1/2}},
\]
this is $q^{1/2}({(-q^{1/2};q)_\infty}-{(q^{1/2};q)_\infty})(-q;q)_\infty^4C/{(q;q)_\infty}$. This proves
\eqref{eq:intermediate}.

All rearrangements up to \eqref{eq:afterDurfee} are rearrangements of
nonnegative terms for $0<q<1$, and the original positive definite
fermionic sum converges. The subsequent parity projected Euler sums
are absolutely dominated by their unsigned counterparts. Thus the
summations are justified; equality for complex $|q|<1$ follows by
analytic continuation, or by comparison of the convergent expansions
in $q^{1/2}$.

\subsection{Theta duplication completes the proof}

Euler expansion in \eqref{eq:ABC}, followed by a shift of the bilateral
index and separation of the even and odd Euler indices, gives
\begin{equation}\label{eq:ABCtheta}
 A=\theta_0V_e+q^{1/2}\theta_1V_o,\qquad
 B=\theta_0V_e-q^{1/2}\theta_1V_o,\qquad
 C=\theta_1V_e+\theta_0V_o.
\end{equation}
In the expression for $C$, the even and odd Euler indices
contribute, respectively,
\[
 \frac{q^{h^2}\theta_1}{(q;q)_{2h}}
 \qquad\text{and}\qquad
 \frac{q^{h(h+1)}\theta_0}{(q;q)_{2h+1}}.
\]

The classical duplication identities, in our normalization, are
\begin{align}\label{eq:duplication}
 (-q^{1/2};q)_\infty^4+(q^{1/2};q)_\infty^4
 &=\frac{2\theta_0^2}{(q;q)_\infty^2},\notag\\
 (-q^{1/2};q)_\infty^4-(q^{1/2};q)_\infty^4
 &=\frac{2q^{1/2}\theta_1^2}{(q;q)_\infty^2},\\
 2(-q;q)_\infty^4&=\frac{\theta_0\theta_1}{(q;q)_\infty^2}.\notag
\end{align}
They follow directly from Jacobi's triple product and separation of
the two-dimensional theta sums into the two parity classes. Equations
\eqref{eq:ABCtheta}--\eqref{eq:duplication} imply
\begin{equation}\label{eq:last}
 {(-q^{1/2};q)_\infty^4}A-{(q^{1/2};q)_\infty^4}B=4q^{1/2}{(-q;q)_\infty^4} C.
\end{equation}
Substitution in \eqref{eq:intermediate}, followed by expansion and
cancellation of the two cross terms, gives
\[
 H_{F_4}=\frac{(-q^{1/2};q)_\infty^5A+(q^{1/2};q)_\infty^5B}
 {2(q;q)_\infty}.
\]
Using \eqref{eq:ABCtheta} proves \eqref{eq:main}.

It remains to justify the equivalent form \eqref{eq:tadpole}.
Summing over $c$ in $H_{T_3}$ by Euler's identity gives
\[
 H_{T_3}=(-q^{1/2};q)_\infty
 \sum_{a,b\ge0}\frac{q^{a^2-ab+b^2/2}(-q^{1/2};q)_b}
                        {(q;q)_a(q;q)_b}.
\]
Expand the finite product by the $q$-binomial theorem, writing
$b=k+j$ for the term with exponent $k^2/2$. Put $\ell=a-k$.
The new exponent is $k(k+\ell)+\ell^2-\ell j+j^2/2$. The sum over
$k\ge\max(0,-\ell)$ is the same Durfee rectangle sum used in
\eqref{eq:afterDurfee}. Euler's identity for the remaining $j$-sum
now gives
\begin{equation}\label{F4:T3}
 H_{T_3}=\frac{(-q^{1/2};q)_\infty}{(q;q)_\infty}
 \sum_{\ell\in\Z}q^{\ell^2}(-q^{1/2-\ell};q)_\infty
 =\frac{(-q^{1/2};q)_\infty}{(q;q)_\infty}A.
\end{equation}
The substitution $q^{1/2}\mapsto-q^{1/2}$ interchanges $A$ and
$B$. Averaging the two signs in $(-q^{1/2};q)_\infty^4 H_{T_3}$
proves \eqref{eq:tadpole}.

\subsection{VOA interpretation of \texorpdfstring{$F_4$}{F4}}

Define the module
\begin{equation}\label{F4:module}
\begin{aligned}
 \mathcal M_{F_4}:={}&
 \bigl(L_1(\mathfrak{sp}_4)\otimes L_1(\mathfrak{sl}_2)
                         \otimes\Vir_{3,5}^{1,2}\bigr)\\
 &\oplus
 \bigl(L_1(\mathfrak{sp}_4;\omega_2)
       \otimes L_1(\mathfrak{sl}_2;\omega_1)
                         \otimes\Vir_{3,5}^{1,3}\bigr)
\end{aligned}
\end{equation}
over $L_1(\mathfrak{sp}_4)\otimes L_1(\mathfrak{sl}_2)
\otimes\Vir_{3,5}$. The acting central charge is
$5/2+1-3/5=29/10$, and the lowest conformal weight is $-1/20$.
Thus $h_{\min}-c/24=-41/240$.

\begin{corollary}\label{cor:characters}
With normalized affine and Virasoro characters, write
$A_i=\ch L_1(\mathfrak{sl}_2;\omega_i)$ and
$C_i^{(2)}=\ch L_1(\mathfrak{sp}_4;\omega_i)$, with $\omega_0=0$.
Then
\begin{equation}\label{F4:identity}
 q^{-41/240}H_{F_4}=\ch\mathcal M_{F_4}
 =C_0^{(2)}A_0\ch\Vir_{3,5}^{1,2}
  +C_2^{(2)}A_1\ch\Vir_{3,5}^{1,3}.
\end{equation}
In particular the normalized sum is a weight-zero modular function
for a congruence subgroup.
\end{corollary}
\begin{proof}
The standard character formulas in the normalization of the theorem are
\begin{align*}
 A_0&=q^{-1/24}\frac{\theta_0}{(q;q)_\infty},&
 A_1&=q^{5/24}\frac{\theta_1}{(q;q)_\infty},\\
 \ch\operatorname{Vir}_{3,5}^{1,2}&=q^{-1/40}V_e,&
 \ch\operatorname{Vir}_{3,5}^{1,3}&=q^{9/40}V_o,
\end{align*}
\begin{align*}
 C_0^{(2)}&=q^{-5/48}\frac{(-q^{1/2};q)_\infty^5+(q^{1/2};q)_\infty^5}{2},\\
 C_2^{(2)}&=q^{19/48}\frac{(-q^{1/2};q)_\infty^5-(q^{1/2};q)_\infty^5}{2q^{1/2}}.
\end{align*}
The affine formulas come from the rank-one lattice and five free
fermions. The Virasoro formulas are \cite[(4.5)]{BFJM}. Substitute them in \eqref{eq:main}.
The two products have leading powers $q^{-41/240}$ and
$q^{199/240}$, respectively. Their known congruence modularity proves
the last assertion.
\end{proof}

The same module has a parity realization. Let
$\mathcal F(5)$ be the algebra of five real free fermions and let
$\mathcal R_1$ be the parity-twisted $L_1(\mathfrak{osp}(1|2))$-module
whose one-dimensional lowest space is even. By \cite{CFK},
\[
 \mathcal R_1^{\bar0}=L_1(\mathfrak{sl}_2)\otimes\Vir_{3,5}^{1,2},
 \qquad
 \mathcal R_1^{\bar1}=L_1(\mathfrak{sl}_2;\omega_1)
                                \otimes\Vir_{3,5}^{1,3}.
\]
Since $\mathcal F(5)^{\bar0}=L_1(\mathfrak{sp}_4)$ and
$\mathcal F(5)^{\bar1}=L_1(\mathfrak{sp}_4;\omega_2)$,
\[
 \mathcal M_{F_4}=(\mathcal F(5)\otimes\mathcal R_1)^{\bar0}.
\]
It is a module twisted by the involution induced by the second
factor's parity for
$(\mathcal F(5)\otimes L_1(\mathfrak{osp}(1|2)))^{\bar0}$.
This even conformal vertex algebra has half-integral conformal
grading; \eqref{F4:identity} is an ordinary module character,
not its vacuum character.

\subsection{The character identity for \texorpdfstring{$G_2$}{G2}}
With the first simple root long, the level-one quasiparticle
formula \cite{ButoracG2} reads
\begin{equation}\label{G2:fermionic}
 H_{G_2}(q)=\sum_{\substack{m\ge0\\u\ge v\ge w\ge0}}
 \frac{q^{m^2+u^2+v^2+w^2-m(u+v+w)}}
 {(q)_m(q)_{u-v}(q)_{v-w}(q)_w}.
\end{equation}
We recall the character identity from \cite{Milas}, where the
author also proves classical freeness of the principal subspace.
\begin{theorem}\label{G2:theorem}
The character of the level-one $G_2$ principal subspace satisfies
\begin{equation}\label{G2:identity}
 q^{-5/66}H_{G_2}(q)=
 A_0\ch\Vir_{3,11}^{1,4}+A_1\ch\Vir_{3,11}^{1,7}.
\end{equation}
Equivalently, it is the normalized ordinary character of
\[
 \mathcal M_{G_2}=
 \bigl(L_1(\mathfrak{sl}_2)\otimes\Vir_{3,11}^{1,4}\bigr)
 \oplus
 \bigl(L_1(\mathfrak{sl}_2;\omega_1)
                       \otimes\Vir_{3,11}^{1,7}\bigr).
\]
In particular, the left-hand side is a weight-zero modular function
for a congruence subgroup.
\end{theorem}

Here $c(\Vir_{3,11})=-117/11$, so the tensor product
central charge is $-106/11$. The lowest weights of the summands are
\[
 h^{3,11}_{1,4}=-21/44,\qquad
 1/4+h^{3,11}_{1,7}=23/44.
\]
Their difference is one and $c-24h_{\min}=20/11$.

\section{Tadpole sums and their module realizations}
\label{T:sec}

\subsection{Twisted principal subspaces and tadpole Wronskians}
\label{T:subsection}
Let $C_{T_n}$ be the symmetric matrix with diagonal
$(2,\ldots,2,1)$, adjacent entries $-1$, and all other entries zero.
Set
\begin{equation}\label{T:Nahm}
 H_{T_n}(q)=\sum_{\mathbf m\in\mathbb Z_{\ge0}^n}
 \frac{q^{\frac12\mathbf m^{\mathsf T}C_{T_n}\mathbf m}}
      {\prod_{i=1}^n(q)_{m_i}},\qquad
 \delta^T_n=\frac{n(2n+1)}{48(n+2)}.
\end{equation}
This is the specialized character of the principal subspace of the
basic level-one $A_{2n}^{(2)}$-module, in the character convention of
Calinescu--Penn and the author \cite{CMP}. In particular it is a series in
$q^{1/2}$; the twisted affine type is $A_{2n}^{(2)}$.

Write $D=q\frac{d}{dq}$ and let $\widetilde W_D$ denote the
Wronskian $\det(D^{i-1}g_j)$ divided by its leading coefficient,
without removing its leading power of $q$. Define
\[
 \mathfrak f(\tau)=q^{-1/48}(-q^{1/2};q)_\infty,\qquad
 \vartheta^{\epsilon,\nu}_{a,M}(\tau)
   =\sum_{t\in\mathbb Z}\epsilon^t(Mt+a)^\nu
                     q^{(Mt+a)^2/(2M)}.
\]
The function $\mathfrak f$ is the ordinary vacuum character of one
real free fermion.

We recall the Wronskian identity conjectured in \cite{MW} and
proved in \cite{CTW}.
\begin{theorem}\label{T:Wronskian}
For $n\ge1$, let $r=\lfloor n/2\rfloor$,
$\nu=n-2r$, and $\epsilon=(-1)^{n+1}$. Then
\begin{equation}\label{T:Wronskian-formula}
 q^{-\delta^T_n}H_{T_n}(q)=
 \frac{\mathfrak f(\tau)^n}{\eta(\tau)^{n(n-1)/2}}
 \widetilde W_D\!\left(
  \vartheta^{\epsilon,\nu}_{(n+1)/2-i,\,n+2}
                  :1\le i\le r\right).
\end{equation}
The normalized character is a weight-zero congruence modular function.
\end{theorem}
This is the principal specialization of \cite[Theorem~1.4]{CTW},
obtained there from the Hall--Littlewood identities of \cite{BW}.
It proves the Wronskian conjecture of Wang and the author 
\cite[Conjecture~4.5]{MW}; the latter paper also proves the rank three
case and determines companion modular functions.
For even rank $n=2r$, the numerator uses $r$ theta series of weight
$1/2$, with modulus $2r+2$ and alternating signs. For odd rank
$n=2r+1$, it uses $r$ theta derivatives of weight $3/2$, with modulus
$2r+3$. The Wronskian weights cancel the eta denominator in each
case.

\subsection{Ramond modules for odd tadpoles}\label{T:subsection:Ramond}
The level-one orthosymplectic comparison is naturally associated
with the \emph{odd} tadpoles $T_{2r+1}$. Let $\mathcal R_r$ denote
the irreducible parity-twisted $L_1(\mathfrak{osp}(1|2r))$-module
with trivial $\mathfrak{sp}_{2r}$ lowest space; choose that
one-dimensional space to be even. We use ``Ramond'' in this
parity-twisted sense, as in \cite{CFK,CGL}. Its expected contribution
has
\[
 c_r=\frac{2r(2r-1)}{2r+3},\qquad
 h(\mathcal R_r)=-\frac{r}{4(2r+3)}.
\]
Set
\begin{equation}\label{T:odd-module}
 \mathcal M_{T_{2r+1}}:=\mathcal F(1)\otimes\mathcal R_r.
\end{equation}
This is a module for
$\mathcal F(1)\otimes L_1(\mathfrak{osp}(1|2r))$, twisted by
the identity on the first factor and parity on the second.
We use its ordinary character. For $T_1$, the empty-Wronskian
case gives $\mathcal M_{T_1}=\mathcal F(1)$ directly.
\begin{conjecture}\label{T:Ramond}
For every $r\ge1$,
\begin{equation}\label{T:Ramond-identity}
 q^{-\delta^T_{2r+1}}H_{T_{2r+1}}(q)
   =\ch\mathcal M_{T_{2r+1}}
   =\mathfrak f(\tau)\,\ch\mathcal R_r(\tau).
\end{equation}
The trace on $\mathcal R_r$ is ordinary, without a parity insertion.
\end{conjecture}
The normalization is consistent because
\[
 h(\mathcal R_r)-\frac{c_r+1/2}{24}
       =-\frac{(2r+1)(4r+3)}{48(2r+3)}
       =-\delta^T_{2r+1}.
\]
More precisely, if $\rho=(1,2,\ldots,r)$ and
$\Delta_C(v)=\prod_i v_i\prod_{i<j}(v_j^2-v_i^2)$, the known
Wronskian formula reduces the conjecture to the explicit
Ramond character evaluation
\begin{equation}\label{T:Ramond-Weyl}
 \ch\mathcal R_r\ \stackrel{?}{=}
 \frac{\mathfrak f^{2r}}{\eta^{r(2r+1)}}
 \sum_{\mathbf t\in\mathbb Z^r}
 \frac{\Delta_C(\rho+(2r+3)\mathbf t)}{\Delta_C(\rho)}
 q^{\|\rho+(2r+3)\mathbf t\|^2/(2(2r+3))}.
\end{equation}
For $r=1$, the character on the left is
$A_0\ch\Vir_{3,5}^{1,2}+A_1\ch\Vir_{3,5}^{1,3}$ by \cite{CFK}.
Equations~\eqref{F4:T3} and \eqref{eq:ABCtheta}, together with
the character formulas in the proof of Corollary~\ref{cor:characters},
give \eqref{T:Ramond-identity} in this case, since
$\delta^T_3=1/48+1/24+1/40=7/80$.
For $T_{2r}$ the modulus $2r+2$ in \eqref{T:Wronskian-formula}
leads to the orthogonal characters considered next.

\subsection{Spinor multiplicity modules for even tadpoles}
\label{subsec:tadpole-spinor-multiplicities}

Let $r\geq 3$, and set
\[
V_r=L_4(\mathfrak{so}_{2r}),\qquad
M_+=L_4(\mathfrak{so}_{2r};\omega_r),\qquad
M_-=L_4(\mathfrak{so}_{2r};3\omega_1+\omega_{r-1}).
\]
We first derive the affine character formula
\begin{equation}\label{eq:tadpole-affine-spinor}
 q^{-\delta^T_{2r}}H_{T_{2r}}(q)
 =\frac{\mathfrak f(\tau)^{2r}}{2^{r-1}}
 \bigl(\operatorname{ch}M_+-\operatorname{ch}M_-\bigr).
\end{equation}
Put $L=2r+2$, $\rho=(r-1,r-2,\ldots,0)$,
$\lambda=\rho+\omega_r$ and
$\Delta_D(x)=\prod_{i<j}(x_i^2-x_j^2)$. Expanding the normalized
Wronskian in \eqref{T:Wronskian-formula} by columns gives
\[
 \sum_{t\in\Z^r}(-1)^{\sum_i t_i}
 \frac{\Delta_D(\lambda+Lt)}{\Delta_D(\lambda)}
 q^{\|\lambda+Lt\|^2/(2L)}.
\]
Indeed, the powers of the exponents in the derivative rows form
a Vandermonde determinant, and $t=0$ gives its leading coefficient.
For the summands with even coordinate sum, $t$ runs through the
root lattice $Q(D_r)$. For odd coordinate sum write $t=u-e_1$
with $u\in Q(D_r)$, where $e_1$ is the first coordinate vector.
Changing the signs of the first and last coordinates preserves
$\Delta_D$ and carries $\lambda-Le_1$ to
$\rho+3\omega_1+\omega_{r-1}$. Thus the two sums, divided by
$\eta^{r(2r-1)}$, are exactly the two specialized Weyl--Kac
characters with common denominator $\Delta_D(\lambda)$ in place
of $\Delta_D(\rho)$. The finite Weyl dimension formula gives
$\Delta_D(\lambda)/\Delta_D(\rho)=2^{r-1}$. This proves
\eqref{eq:tadpole-affine-spinor}.

\begin{proposition}\label{prop:tadpole-spinor-divisibility}
Every conformal weight space of $M_+$ and $M_-$ has dimension
divisible by $2^{r-1}$.
\end{proposition}

\begin{proof}
Use orthonormal coordinates $\varepsilon_1,\ldots,\varepsilon_r$
for the root system $D_r$. Its root lattice and spinor weight are
\[
Q(D_r)=
\left\{(a_1,\ldots,a_r)\in\mathbb Z^r:
\sum_i a_i\in2\mathbb Z\right\},
\qquad
\omega_r=\frac12(\varepsilon_1+\cdots+\varepsilon_r).
\]
The finite weights occurring in $M_+$ belong to
$\omega_r+Q(D_r)$. Moreover,
\[
(3\omega_1+\omega_{r-1})-\omega_r
=3\varepsilon_1-\varepsilon_r\in Q(D_r),
\]
so the finite weights of $M_-$ belong to the same coset.
In particular, every coordinate of every such weight is a
nonzero half-integer.

The Weyl group contains the subgroup of even sign changes
\[
E=
\left\{(\epsilon_1,\ldots,\epsilon_r)\in\{\pm1\}^r:
\epsilon_1\cdots\epsilon_r=1\right\},
\qquad |E|=2^{r-1}.
\]
This subgroup acts freely on
$(\mathbb Z+\tfrac12)^r$.

Each conformal weight space of $M_\pm$ is a finite-dimensional
$\mathfrak{so}_{2r}$-module. Its weight multiplicities are therefore
Weyl invariant. Grouping its weights into $E$-orbits gives
\[
\dim(M_\pm)_h
=
2^{r-1}
\sum_{\mathcal O}
\dim (M_\pm)_h[\mu_{\mathcal O}],
\]
where $\mu_{\mathcal O}$ is one representative of each orbit.
\end{proof}

The divisibility also admits a multiplicity space interpretation.
Choose Clifford generators $e_1,\ldots,e_{2r}$ satisfying
\[
e_i e_j+e_j e_i=2\delta_{ij},
\]
and let
\[
G=\langle e_1e_2,e_1e_3,\ldots,e_1e_{2r}\rangle
\subset\operatorname{Spin}(2r).
\]
This is a finite subgroup. Writing $g_j=e_1e_{j+1}$, its generators
satisfy
\[
g_j^2=-1,\qquad
g_i g_j=(-1)g_j g_i\quad(i\neq j),
\]
where $-1$ denotes the central element of $\operatorname{Spin}(2r)$
covering the identity in $\operatorname{SO}(2r)$.

The horizontal $\mathfrak{so}_{2r}$-action on $M_\pm$ integrates
to $\operatorname{Spin}(2r)$ and preserves conformal weights.
Since these modules are spinorial, the central element $-1$
acts as $-I$. Consequently, the operators representing the $g_j$
satisfy the Clifford relations and define an action of
\[
\mathrm{Cl}_{2r-1}(\mathbb C)
\cong
\operatorname{Mat}_{2^{r-1}}(\mathbb C)
\oplus
\operatorname{Mat}_{2^{r-1}}(\mathbb C).
\]
The two modules have the same finite central character, since
their highest weights differ by an element of $Q(D_r)$.
Hence the same matrix summand acts on both.

Let $S$ be the corresponding irreducible $G$-module, of dimension
$2^{r-1}$, and define the graded multiplicity spaces
\[
U_+=\operatorname{Hom}_G(S,M_+),\qquad
U_-=\operatorname{Hom}_G(S,M_-).
\]
Evaluation gives isomorphisms of graded $G$-modules
\begin{equation}\label{eq:tadpole-spinor-factorization}
M_+\cong S\otimes U_+,\qquad
M_-\cong S\otimes U_-,
\end{equation}
with $S$ placed in degree zero. These tensor factorizations are
taken after restricting the horizontal action to $G$.

The spaces $U_\pm$ carry a natural action of the fixed-point VOA
$V_r^G$. Indeed, for $a\in V_r^G$, every mode of $a$ commutes
with $G$, so
\[
(a_{(n)}f)(s)=a_{(n)}f(s),
\qquad
f\in\operatorname{Hom}_G(S,M_\pm),
\]
defines an action on the multiplicity space. Although $G$ acts
through a quotient on $V_r$, we retain its lift to
$\operatorname{Spin}(2r)$ when acting on $M_\pm$.

The conformal vector is $G$-invariant, and the multiplicity spaces
inherit the conformal grading and central charge
\[
c_r=\frac{4r(2r-1)}{4+h^\vee(D_r)}
=\frac{2r(2r-1)}{r+1}.
\]
Thus, with
\[
\operatorname{ch}U_\pm
=\operatorname{Tr}_{U_\pm}q^{L_0-c_r/24},
\]
equation \eqref{eq:tadpole-spinor-factorization} gives
\[
\operatorname{ch}M_\pm
=2^{r-1}\operatorname{ch}U_\pm.
\]
Substitution into \eqref{eq:tadpole-affine-spinor} yields
\begin{equation}\label{eq:tadpole-orbifold-multiplicities}
q^{-\delta^T_{2r}}H_{T_{2r}}(q)
=
\mathfrak f(\tau)^{2r}
\bigl(\operatorname{ch}U_+-\operatorname{ch}U_-\bigr).
\end{equation}
Hence division by $2^{r-1}$ amounts to passing to finite group
multiplicity spaces. To specify a module realizing the signed
trace, regard the full fermion space $\mathcal F(2r)$ as an
ordinary module for its even subalgebra $\mathcal F(2r)^{\bar0}$,
and place this entire module in even auxiliary parity. Define
\begin{equation}\label{T:even-module}
 \mathcal M_{T_{2r}}
 :=\mathcal F(2r)\otimes(U_+\oplus\Pi U_-),\qquad r\ge3.
\end{equation}
It is a parity-graded module over the ordinary vertex algebra
$\mathcal F(2r)^{\bar0}\otimes V_r^G$. The auxiliary parity acts
only on the two multiplicity summands; it does not insert the
fermion parity. Therefore
\[
 \operatorname{sch}\mathcal M_{T_{2r}}
 =\mathfrak f(\tau)^{2r}
    (\ch U_+-\ch U_-)
 =q^{-\delta^T_{2r}}H_{T_{2r}}(q).
\]
This specifies $\mathcal M_{T_n}$ in the ranges covered by the
two constructions. The Wronskian theorem also covers $T_2$ and
$T_4$; the $D_r$ spinor construction above is stated only for
$r\ge3$, and does not specify their realizing modules.

\section{Further questions in types \texorpdfstring{$B,C,F,G$}{B, C, F, G}}
\label{sec:higher-level-principal}

We conclude with extensions of the character identities above.
The detailed study of higher-level simply laced principal subspaces,
their growth, and their parafermion twining interpretation is given
in the companion paper \cite{Twining}. Here we retain the Nahm
matrices and conjectures for the remaining types.

\subsection{The character matrices}
For a positive integer $k$, let $H_{\mathfrak g,k}$ denote the
homogeneous vacuum character of the full principal subspace in
$L_k(\mathfrak g)$. Normalize long roots to have squared length two,
put $t_i=2/(\alpha_i,\alpha_i)$, and set
$\mathcal I_{\mathfrak g,k}=\{(i,a):1\leq i\leq r,\ 1\leq a\leq kt_i\}$.
The quasiparticle formulas \cite{Georgiev,ButoracBC,ButoracG2,ButoracKozic,BKP}
take the uniform form
\begin{equation}\label{eq:higher-principal-nahm}
 H_{\mathfrak g,k}(q)=\sum_{\mathbf m\in\mathbb Z_{\geq0}^{\mathcal I_{\mathfrak g,k}}}
 \frac{q^{\mathbf m^T A_{\mathfrak g,k}\mathbf m/2}}
 {\prod_{(i,a)\in\mathcal I_{\mathfrak g,k}}(q;q)_{m_{i,a}}},
 \qquad
 A_{(i,a),(j,b)}=(\alpha_i,\alpha_j)\min(t_ja,t_ib).
\end{equation}
This matrix is positive definite: its quadratic form is
\[
 \int_0^k\left\|\sum_{i,a}t_i u_{i,a}\alpha_i
 \mathbf1_{[0,a/t_i]}(s)\right\|^2ds.
\]
Independence of the simple roots, followed by the successive jumps
of the scalar step functions, makes this integral strictly positive
for $\mathbf u\ne0$.

Write $M_j=(\min(a,b))_{a,b=1}^j$ and
$P_k^{(t)}=(\min(ta,b))_{1\leq a\leq k,\,1\leq b\leq tk}$.
Order the colors as follows: the last root of $B_r$ is short, the
last root of $C_r$ is long, the first two roots of $F_4$ are long,
and the first root of $G_2$ is long. With $e$ the last standard
basis vector in $\mathbb R^{r-1}$, the matrices are
\begin{align}
 A_{B_r,k}&=\begin{pmatrix}
 C_{A_{r-1}}\otimes M_k&-e\otimes P_k^{(2)}\\
 -e^T\otimes(P_k^{(2)})^T&2M_{2k}
 \end{pmatrix},\label{eq:higher-matrix-B}\\
 A_{C_r,k}&=\begin{pmatrix}
 C_{A_{r-1}}\otimes M_{2k}&-e\otimes(P_k^{(2)})^T\\
 -e^T\otimes P_k^{(2)}&2M_k
 \end{pmatrix},\label{eq:higher-matrix-C}\\
 A_{F_4,k}&=\begin{pmatrix}
 2M_k&-M_k&0&0\\
 -M_k&2M_k&-P_k^{(2)}&0\\
 0&-(P_k^{(2)})^T&2M_{2k}&-M_{2k}\\
 0&0&-M_{2k}&2M_{2k}
 \end{pmatrix},\label{eq:higher-matrix-F}\\
 A_{G_2,k}&=\begin{pmatrix}
 2M_k&-P_k^{(3)}\\-(P_k^{(3)})^T&2M_{3k}
 \end{pmatrix}.\label{eq:higher-matrix-G}
\end{align}
Their sizes are $(r+1)k$, $(2r-1)k$, $6k$, and $4k$, respectively.
All summation denominators in \eqref{eq:higher-principal-nahm} have
base $q$. At $k=1$, $M_1=(1)$ and
$P_1^{(t)}=(1,2,\ldots,t)$ recover the matrices used above;
exchanging the color blocks identifies $B_2$ and $C_2$.
For comparison, the simply laced matrix is $C_{\mathfrak g}\otimes M_k$;
its analysis is carried out in \cite{Twining}.

\subsection{Growth and factorization conjectures}
Define
\[
 c_{\rm eff}(\mathfrak g,k)=\frac6{\pi^2}
 \lim_{\varepsilon\to0^+}\varepsilon\log H_{\mathfrak g,k}(e^{-\varepsilon}).
\]
The positive definite Nahm sum asymptotics of \cite{VZ} express this
as $6\pi^{-2}\sum_{i,a}L(1-x_{i,a})$, where $L$ is the Rogers
dilogarithm and $\mathbf x\in(0,1)^{\mathcal I_{\mathfrak g,k}}$ solves
$1-x_{i,a}=\prod_{j,b}x_{j,b}^{A_{(i,a),(j,b)}}$.

\begin{conjecture}\label{conj:higher-nonsimply-effective}
For every positive integer $k$,
\begin{equation}\label{eq:higher-nonsimply-effective}
\begin{aligned}
 c_{\rm eff}(B_r,k)&=\frac{k(r^2-1)}{k+r}+\frac{4k}{4k+3r},&&r\geq2,\\
 c_{\rm eff}(C_r,k)&=\frac{kr(r-1)}{2k+r+1}+\frac{kr(r+1)}{2k+r+2},&&r\geq2,\\
 c_{\rm eff}(F_4,k)&=\frac{21k}{k+5}+\frac{3k}{k+4},\\
 c_{\rm eff}(G_2,k)&=\frac{3k}{k+2}+\frac{9k}{3k+8}.
\end{aligned}
\end{equation}
\end{conjecture}

At level one the $C_r$ value follows from
Theorem~\ref{Cn:factorization} and the known type $A$ growth formula;
the $F_4,G_2$ values follow from the character identities in
Section~\ref{FGT:sec}. They are
$r(r-1)/(r+3)+r(r+1)/(r+4)$, $41/10$, and $20/11$,
respectively. The conjectural $B_r$ value is $r(3r+1)/(3r+4)$.
Together with the simply laced value $rh/(h+3)$, these can be
written, with lacing number $t$, as
\[
 \frac{r}{h^\vee+3}
 \left(h+\frac{2(h-h^\vee)}{h^\vee+h/t+5}\right).
\]

Numerical checks at seventy-digit working precision give
agreement to more than fifty decimal places for
$(B_r,k)=(B_2,2),(B_3,2),(B_5,3)$,
$(C_r,k)=(C_3,2),(C_5,3)$, and for $F_4,G_2$ at $k=2,4$.
These checks do not prove the evaluations. The $B_2,C_2$ expressions
both equal $3k/(k+2)+2k/(2k+3)$, and the limits as $k\to\infty$
are $|\Delta_+|=r^2,r^2,24,6$, as required by the universal
principal subspace character $(q;q)_\infty^{-|\Delta_+|}$.

The type $C_r$ expression is the sum of the established type
$A_{r-1}$ and $A_r$ growth constants. The corresponding character
factorization holds at level one by Theorem~\ref{Cn:factorization},
extending \cite[Section 6.3, equation (34)]{LiMilas}. Computations
from \eqref{eq:higher-principal-nahm} verify it through $q^{10}$
for $(r,k)=(2,2),(2,3)$ and through $q^8$ for $(r,k)=(3,2)$.
At higher levels the coupling $-\min(a,2b)$ between short and long
root charges prevents a separate application of the level-one
Durfee argument to each charge pair.

\begin{conjecture}\label{conj:higher-C-factorization}
For $r\geq2$ and $k\geq2$, the full principal subspace characters satisfy
\begin{equation}\label{eq:higher-C-factorization}
 H_{C_r,k}(q)=H_{A_{r-1},k}(q)H_{A_r,k}(q).
\end{equation}
All characters use the conformal grading of their ambient affine
algebras, with root charge variables specialized to one.
\end{conjecture}

\end{document}